\documentclass{amsart}
\usepackage{nicefrac}
\usepackage{amssymb, amsmath,mathtools}
\usepackage{mathrsfs}
\usepackage{amscd}
\usepackage{verbatim}
\usepackage{stmaryrd}
\usepackage[dvipsnames]{xcolor}
\usepackage{a4wide}

 \usepackage{array}
 \usepackage{booktabs}
 \usepackage{tabularx}

\usepackage{enumitem}

\usepackage[colorlinks,linkcolor={blue},citecolor={blue},urlcolor={purple},bookmarks=true,bookmarksdepth=2]{hyperref}

\usepackage[colorinlistoftodos,prependcaption,textsize=tiny]{todonotes}

\usepackage{forest}
\usepackage{tikz}
\tikzset{>=latex}

\usepackage{tabularx}
\newcolumntype{L}{>{\arraybackslash}X}
\usepackage{multirow}

\theoremstyle{plain}
\newtheorem{theorem}{Theorem}[section]
\theoremstyle{remark}
\newtheorem{remark}[theorem]{Remark}
\newtheorem{example}[theorem]{Example}
\theoremstyle{plain}
\newtheorem{corollary}[theorem]{Corollary}
\newtheorem{lemma}[theorem]{Lemma}
\newtheorem{proposition}[theorem]{Proposition}
\newtheorem{definition}[theorem]{Definition}

\newtheorem{assumption}[theorem]{Assumption}

\numberwithin{equation}{section}

\newcommand{\N}{\mathbb{N}}

\newcommand{\R}{\mathbb{R}}

\newcommand{\ceqq}{\coloneqq}
\newcommand{\eqqc}{\eqqcolon}
\newcommand{\col}{\colon}  
\newcommand{\pf}{p_{\kern-.5pt \alpha}}
\newcommand{\ptf}{p_{\kern-.5pt \tilde{\alpha}}}

\newcommand{\eps}{\varepsilon}

\newcommand{\wkqp}{w_{\scriptscriptstyle\kappa q/p}}
\newcommand{\wktqtp}{w_{\scriptscriptstyle\kappa\tilde q/\ptf}}
\newcommand{\ta}{\tilde \alpha}
\newcommand{\tq}{\tilde q}

\newcommand{\wk}{w_{\kappa}}

\newcommand{\Opk}{\mathcal{O}_{p}^\kappa}
\renewcommand{\O}{\Opk}

\makeatletter
\newcommand{\plus}{%
  \DOTSB\mathop{\mathpalette\mattos@bigplus\relax}\slimits@
}
\newcommand\mattos@bigplus[2]{%
  \vcenter{\hbox{%
    \sbox\z@{$#1\sum$}%
    \resizebox{!}{0.9\dimexpr\ht\z@+\dp\z@}{\raisebox{\depth}{$\m@th#1+$}}%
  }}%
  \vphantom{\sum}%
}
\makeatother

\newcommand{\X}{\mathfrak{X}}

\newcommand{\loc}{{loc}}

\newcommand{\calL}{\mathcal{L}}

\newcommand{\Xtr}{X_{1-\frac{1+\kappa}{p},p}}
\newcommand{\Xtrzero}{X_{1-\frac{1}{p},p}}

\newcommand{\dd}{\,\mathrm{d}}

\newcommand{\wt}{\widetilde}

\usepackage{stmaryrd}

\renewcommand{\MR}{\mathrm{MR}}

\newcommand{\supp}{\mathrm{supp}\,}

\newcommand{\norm}[1]{{\left\vert\kern-0.25ex\left\vert\kern-0.25ex\left\vert #1
    \right\vert\kern-0.25ex\right\vert\kern-0.25ex\right\vert}}

\newcommand{\into}{\hookrightarrow}

\def\XXint#1#2#3{{\setbox0=\hbox{$#1{#2#3}{\int}$ }
\vcenter{\hbox{$#2#3$ }}\kern-.6\wd0}}

\allowdisplaybreaks

\begin{document}

\author{Esm\'ee Theewis}
\address[Esm\'ee Theewis]{Delft Institute of Applied Mathematics\\
Delft University of Technology \\ P.O. Box 5031\\ 2600 GA Delft\\The
Netherlands}
\email{e.s.theewis@tudelft.nl}
\author{Mark Veraar}
\address[Mark Veraar]{Delft Institute of Applied Mathematics\\
Delft University of Technology \\ P.O. Box 5031\\ 2600 GA Delft\\The
Netherlands.} \email{m.c.veraar@tudelft.nl}

\date{December 24, 2026}
 
\title[Skeleton Evolution Equations in Critical Spaces]{Skeleton Evolution Equations in Critical Spaces}



\begin{abstract}
We develop a local well-posedness theory in an $L^p$-setting for nonlinear parabolic evolution equations with lower-order terms that are singular in time. The initial value problem takes the form
\[
u'+A(\cdot, u)u + B(\cdot, u)u=F(\cdot, u)+G(\cdot, u)+f, \ \  u(0) = u_0.
\]    
The terms $B$ and $G$ satisfy critical time integrability conditions motivated by deterministic skeleton equations arising in large deviation theory for SPDEs. The nonlinearities $F$ and $G$ may have critical polynomial-type growth, and the initial data may be critical. 
Using maximal $L^p$-regularity theory for singular perturbations, we prove local existence, uniqueness, and regularity. 
We further construct maximal solutions and derive blow-up criteria and temporal regularization. Applications to large deviations are treated in a companion paper. 
\end{abstract}

\maketitle

\setcounter{tocdepth}{1}
\tableofcontents

\section{Introduction} 
In large deviation theory for stochastic evolution equations, a central analytic object is the skeleton equation, which is often also called the control problem. It is a deterministic equation associated with the stochastic evolution equation, in which the noise, when given by a cylindrical Brownian motion on a Hilbert space $U$,  is replaced by a deterministic control $\psi\in L^2(0,T;U)$. 
In the weak convergence approach to large deviations, one has to solve the skeleton equation for every control in $L^2(0,T;U)$ and establish estimates and stability on bounded sets of controls; see \cite{budhidupuis01, BDM08}.  
Such estimates are well understood in several coercive or variational settings and the reader is referred to \cite{chueshovmillet10, liu09, renzhang08}  and references therein. A skeleton theory in the critical variational framework was developed in \cite{TV24}, while an
abstract Hilbert space theory beyond the coercive setting was obtained in \cite{T25L2LDP} and applied to the stochastic primitive equations in
\cite{AgrestiTheewis}. The purpose of the present paper is to develop the corresponding nonlinear theory in a maximal $L^p$-regularity setting and beyond Hilbert spaces. The motivation for such a setting comes from nonlinear SPDEs for which an $L^2$-framework in Hilbert spaces is often not sufficient. 
In particular, the framework is designed to be compatible with the critical space approach to nonlinear SPDEs from \cite{AV22nonlinear1,AV22nonlinear2}; see also the survey \cite{AVsurvey}. In recent years this abstract setting has turned out to have far-reaching consequences for several concrete SPDEs (cf. \cite{AGVoptimal, AgrSau, AVreac24, BCGKW, brandt2026stochastically, BrandtRoy, butori2026stochastic, CKPPS, del2026well, GR26}). 

To explain the structure of the skeleton equation, consider the quasilinear small-noise
equation
\begin{equation}\label{eq:SEE}
\begin{cases}
\dd Y^{\eps}+A(t,Y^{\eps})Y^{\eps}\dd t
 =F(t,Y^{\eps})\dd t
 +\sqrt{\eps}\Sigma(t,Y^{\eps})\dd W,\\
Y^{\eps}(0)=x,
\end{cases}
\end{equation}
where $W$ is a cylindrical Brownian motion on a Hilbert space $U$ and $\Sigma(t,Y^{\varepsilon})$ denotes the noise coefficient.
The associated skeleton equation is
\begin{equation}\label{eq:SEE skeleton}
\begin{cases}
(u^{\psi})'+A(t,u^{\psi})u^{\psi}
 =F(t,u^{\psi})+\Sigma(t,u^{\psi})\psi,\\
u^{\psi}(0)=x,
\end{cases}
\end{equation}
with $\psi\in L^2(0,T;U)$.  
A large deviation principle describes the exponential decay rates of probabilities associated with  $Y^\eps$ as $\eps\downarrow0$ in terms of a rate function $I$. For \eqref{eq:SEE}, the rate function is of the form 
\begin{equation*}
I(z)=\frac{1}{2}\inf\Big\{\textstyle{\int_0^T}\|\psi(s)\|_U^2\dd s : \psi\in L^2(0,T;U), \, z=u^{\psi}\Big\}, 
\end{equation*}
with $I(z)=\infty$ if the set is empty. This representation indicates the central importance of the skeleton equation \eqref{eq:SEE skeleton} in the theory.

Although \eqref{eq:SEE skeleton} is deterministic, the control term  $\Sigma(t,u^{\psi})\psi$ does not fit directly into standard deterministic maximal regularity theory, since the control is only square integrable in time. Even for a fixed control, the critical balance between spatial regularity and time integrability prevents a direct application of the usual perturbation arguments.

The main difficulties and novelties of the current manuscript are: 
\begin{itemize}
\item dealing with the time-singular and critical nonlinearities $B$ and $G$;
\item developing an optimal $L^p$-framework beyond Hilbert spaces to treat well-posedness of skeleton equations;
\item obtaining sharp blow-up criteria in a setting that goes beyond existing results, by allowing more flexible $F$ and $G$.  
\end{itemize} 
These issues require several proofs to be set up in new ways and, in some cases, lead to entirely different proofs.    

\subsection{Setting}
In this paper, we study the more general abstract problem
\begin{equation}
\label{eq:parabolic_nonlinear_intro}
\begin{cases}
u'+(A(t,u)+B(t,u))u=F(t,u)+G(t,u) + f,\\
u(0)=u_0.
\end{cases}
\end{equation}
The connection with \eqref{eq:SEE skeleton} is that 
\[
\Sigma(t,u)\psi = -B(t,u)u+ G(t,u),
\] 
where the singular terms $-B(t,u)u$ and $G(t,u)$ are the higher order and polynomial growing contributions of $\Sigma(t,u)\psi$, respectively. 
These terms all come with further constraints which will be made precise below. We first describe some aspects of the abstract setting and explain how the control    $\psi\in L^2(0,T;U)$ is encoded in these conditions. 

Let $X_1\hookrightarrow X_0$ be a densely embedded Banach couple and write
$X_\theta=[X_0,X_1]_\theta$. Temporal weights allow initial values in the trace space
\[
 \Xtr=(X_0,X_1)_{1-\frac{1+\kappa}{p},p},
 \qquad 0\leq\kappa<p-1,
\]
where  the real interpolation method is used. They also provide a way to introduce criticality. Suppose, for instance, that
$F$ takes values in $X_\alpha$ with $\alpha\in [0,1-\frac{1+\kappa}{p})$ and $F$ satisfies a locally Lipschitz bound of the form
\begin{align*}
\|F(t,u)-F(t,v)\|_{X_{\alpha}}  \lesssim (\|u\|_{X_{\varphi,1}}^\rho + \|v\|_{X_{\varphi,1}}^\rho) \|u-v\|_{X_{\beta,1}}.
\end{align*}
The relevant criticality condition is
\[
 \rho\Big(\varphi-1+\frac{1+\kappa}{p}\Big)+\beta\leq 1+\alpha.
\]
Equality is allowed and gives the critical case. In this way, spatial regularity of the range of a nonlinearity can be traded for its growth $\rho$, while the temporal weight determines the roughness of the admissible initial data.

The distinctive assumption is that  for every $n$ and all $x\in X_1$ with $\|u\|_{X_{1-\frac{1+\kappa}{p},p}}\leq n$,
\begin{align*}
 \|B(t,u)\|_{\calL(X_1,X_\gamma)} &\lesssim_n b(t)  \\
 \|G(t,u)\|_{X_{\tilde \alpha+\gamma}}& \lesssim_n b(t)\,(1+\|u\|_{X_{\tilde \varphi,1}}^{\tilde \rho}\|u\|_{X_{\tilde \beta,1}}),
\end{align*}
with analogous local Lipschitz bounds and criticality condition. Here, $b\in L^{1/\gamma}_{\loc}([0,\infty))$ is allowed to be singular in time  and can be viewed as an abstract encoding of the control $\psi$ (in which case $\gamma=1/2$). 

\begin{example}
In case $A$ is a second order operator and $X_0 = L^r$, typical model examples for  $B$ and $G$ are:
\[
B(t,u)u = \big(\sigma(t,u) \cdot \nabla u\big) \psi(t) \ \ \text{and}  \  \ G(t,u) = g(t,u) \psi(t),  
\]
where $\sigma$ and $g$ are Nemitskii mappings that are locally Lipschitz in the $u$-variable. 
\end{example}

To explain how the time-singular coefficient is handled in the $B$-term, suppose that
$\frac1q=\frac1p+\gamma$.  
Then, $q<p$, and multiplication by $b\in L^{1/\gamma}(0,T)$ maps $L^p(0,T,w_{\kappa};X_{\gamma})$ into $L^q(0,T,w_{\kappa q/p};X_\gamma),$ where $w_{\delta}(t)=t^{\delta}$. Thus, multiplication by $b$ entails a loss of time integrability. The linear theory developed in \cite{TV26} shows that this loss can be compensated by the additional spatial regularity of $X_\gamma$.  
For skeleton equations, one has $\gamma=\frac12$ and $b(t)=\|\psi(t)\|_U$. 
In the unweighted case this requires $p>2$; more generally, for $\gamma=\frac12$, 
this requires $p>2(1+\kappa)$.  
An analogous mechanism applies to the $G$-term. The variational endpoint $p=2$ is therefore not
part of the present framework and is covered instead by \cite{T25L2LDP,TV24}.

Our first main result, Theorem \ref{th: loc well-posedness nonlinear}, gives
local existence and uniqueness for \eqref{eq:parabolic_nonlinear_intro}, as
well as Lipschitz dependence on the initial value in $\Xtr$. We assume
maximal regularity for the operator family frozen at the initial value $u_0$. The precise definitions and assumptions are introduced in Section 2, based on
the linear theory developed in \cite{TV26}. Moreover, we derive several conditions for global well-posedness and prove a temporal regularization result for maximal solutions. These form the other main results of the paper and are established in later sections.

\subsection{Main result in a simplified setting}
 
We illustrate the main results in a simplified form in the semilinear case with autonomous $A$.  That is, $A$ is a fixed linear operator, independent of time. Moreover, we set $f=0$. The terms $B$, $F$ and $G$ may depend on time, with  $B$ and $G$ allowed to be singular in time, and we consider  
\begin{align}\label{eq:semilineareqintro}
\begin{cases}
u'(t)+(A+B(t))u(t)=F(t,u(t))+G(t,u(t)),\\
u(0)=v_0. 
\end{cases}
\end{align} 
The following informal statement
combines Theorems \ref{th: loc well-posedness nonlinear}, \ref{thm: blow up criterion found}, \ref{th:blow-up X1-kappap} and \ref{th:temp reg} in this simplified setting. 
Denote $E_{p,\kappa}(0,T) = L^p(0,T,w_\kappa;X_1)\cap C([0,T];X_{1-\frac{1+\kappa}{p},p})$. Maximal $E_{p,\kappa}$-solutions are understood in the sense of Definition \ref{def: maximal solution}, and the space $\MR_+(0,T)$ is defined in \eqref{eq:def MRplus}. 

\begin{theorem}[Semilinear setting]\label{thm:semilinearsummary}
Suppose that the parameters $(p,\kappa,\gamma,\alpha,\tilde \alpha)$ satisfy Assumption \ref{ass:parameters} and that the nonlinearities $F$ and $G$ satisfy Assumption \ref{ass:nonlinear}\eqref{it2:nonlinear} with $\Opk = \Xtr$ and control $b\in L^{1/\gamma}_{\rm loc}([0,\infty))$. Let $A\in \calL(X_1, X_0)$ have maximal $L^p(0,1)$-regularity. Let $B\col [0,\infty)\to \calL(X_1,X_{\gamma})$ be strongly measurable with $\|B(t)\|_{\calL(X_1, X_{\gamma})}\leq b(t)$. Then:  
\begin{enumerate}
\item\label{it1:semilinearsummary} For every $v_0\in \Xtr$, the problem \eqref{eq:semilineareqintro} has a maximal $E_{p,\kappa}$-solution $(u_{*},T_*)$. 
\item\label{it2:semilinearsummary} 
If,  for some $s\in [0,T_*)$, 
$\displaystyle \|u_*\|_{L^p(s,T_*;X_{1-\frac{\kappa}{p}})}+\sup_{r\in[s,T_*)}\|u_*(r)\|_{\Xtr}<\infty$, then $T_* = \infty$. 
\item\label{it3:semilinearsummary} For all $0<s<T<T_*$, one has $u_{*}\in \MR_+(0,T)$ and
\[u_*\in C_{\text{loc}}^{\theta-\varepsilon}((s,T);X_{1-\theta}), \qquad  \theta\in (0,1-\gamma],\, \varepsilon\in (0,\theta).
\]
\end{enumerate}
\end{theorem}
This result gives two of the main analytic ingredients needed for skeleton equations in large deviation theory: regularity and sharp criteria for global well-posedness. The proofs of the results summarized in Theorem \ref{thm:semilinearsummary} are spread over the three main Sections \ref{sec:localwpn}--\ref{sec:instantreg}. 

Additionally, we show that for initial values in a neighbourhood of $u_0$, a common existence
time $T\in(0,T_0]$, the neighbourhood itself, and the solution and
Lipschitz bounds can be chosen uniformly over all singular coefficients
satisfying
\[
\|b\|_{L^{1/\gamma}(0,T_0)}\leq K,
\]
with the remaining structural bounds fixed. No smallness assumption on $K$ is required. This uniformity is particularly useful for skeleton equations: bounded sets of controls need not become uniformly small on short time intervals, but nevertheless admit a common local existence theory.

In the subcritical case, i.e.\ when \eqref{eq: subcriticalF} and \eqref{eq: subcriticalG} hold with strict inequalities, global existence of $u_*$ can already be obtained from the bound $\sup_{t\in[s, T_*)}\|u_*(t)\|_{\Xtr}<\infty$ (see Theorem \ref{th: blow up criterion sub}). 
Finally, the solution $u$ will also have other regularity properties, such as mixed space--time fractional regularity (see Theorem \ref{th:temp reg} and Remark \ref{rem:HregularityUMD}).

\subsection{Embedding in the literature}
The deterministic maximal regularity approach to quasilinear (and even fully nonlinear) equations goes back to many authors, and we refer to \cite{AmannQ, CleLi,HNVWvolume3,Lun,PSbook,Wilkesurvey} for further background. 

Temporal weights were introduced first into the maximal $C$-regularity framework in \cite{CleSim} and later in the maximal $L^p$-regularity framework in \cite{KPW, PruSim04}, and critical-space versions were developed in \cite{LeCPrWi,PSW,PWadd} in the weighted $L^p(0,T;X_0)$-setting and later in \cite{LeCSim,MatRobWal,MatWal} in the weighted $C(0,T;X)$-setting. A stochastic version of the weighted $L^p$-theory was developed in \cite{AV22nonlinear1,AV22nonlinear2} and surveyed in \cite{AVsurvey}. 

The present paper lies between the critical deterministic theory and the critical stochastic theory: the fixed-point
argument is deterministic, whereas the scale and time integrability of the skeleton terms reflect those arising in stochastic maximal regularity. The linear singular perturbation result of \cite{TV26} is what makes it possible to combine these two features.  

We are aware that some of the results and proofs in this manuscript are highly technical. In the proofs, we use ideas from both the deterministic and stochastic world. At the same time, several additional tools and parts of the theory had to be developed. 

The manuscript has an evolution equation character, and we tried to create a general abstract deterministic theory that is powerful enough for future applications to large deviations. Such applications, both for abstract stochastic evolution equations and concrete SPDEs, will be given in follow-up papers.

\subsubsection*{Organization}
The paper is organized as follows. Section \ref{sec:prel} fixes the notation for interpolation and weighted spaces and recalls the required linear maximal regularity result. 
In Section \ref{sec:localwpn}, we formulate the nonlinear assumptions, derive the critical interpolation and Lipschitz estimates, and prove local well-posedness with uniformity on bounded sets of controls. Section \ref{sec:blowup} constructs maximal solutions and establishes the blow-up criteria. In Section \ref{sec:instantreg}, we introduce a new method to obtain temporal regularization.

\subsubsection*{Acknowledgement}
The authors thank Antonio Agresti for helpful discussions on Subsection \ref{subs:refinedblow}. 

\section{Preliminaries}\label{sec:prel}

This section fixes the interpolation and weighted-space notation and records the linear result used in the nonlinear theory. The main ingredient is a singular perturbation theorem that permits different time integrability and spatial regularity for the
inhomogeneous terms. We also identify a simple solution class in which uniqueness holds.

Throughout this work, we assume that $X_0$ and $X_1$ are Banach spaces such that $X_1\into X_0$ continuously and densely. For $\theta\in(0,1)$ and $p\in[1,\infty]$, we write
\[
X_{\theta}\ceqq [X_0,X_1]_\theta,\qquad X_{\theta,p}\ceqq (X_0,X_1)_{\theta,p}
\]
for the corresponding complex and real interpolation spaces, respectively. 

We write $\R_+=[0,\infty)$. 
For a Banach space $Y$, $p\in(1,\infty)$, $-\infty\leq s<T\leq \infty$ and $w\in L^0(s,T;(0,\infty))$, we define the following weighted Bochner space:  
\begin{align*}
&L^p(s,T,w;Y)\ceqq \{f\in L^0(s,T;Y): \|f\|_{L^p(s,T,w;Y)}<\infty\},\\
& \textstyle{
\|f\|_{L^p(s,T,w;Y)}\ceqq \big(\int_s^T w(t) \|f(t)\|_{Y}^p\dd t\big)^{1/p}=\|w^{1/p}f\|_{L^p(s,T;Y)}.}
\end{align*}

We will mostly work with shifted and unshifted power weights for $\kappa,s\in \R$:
\[
\wk^s(t)\ceqq |t-s|^\kappa,\quad \wk(t)\ceqq |t|^\kappa,\qquad \qquad t\in \R_+.
\]

\subsection{Maximal regularity}
Suppose that $\mathcal{A}:[0,T]\times X_1\to X_0$ is such that for each $u\in L^0(0,T;X_1)$, $t\mapsto \mathcal{A}(t,u(t))$ is measurable as an $X_0$-valued function.

For $0\leq s<T$, $f\in L^1(s,T;X_0)$ and $u_s\in X_0$, we consider the problem
\begin{equation}
\label{eq:parabolic_problem_general}
\begin{cases}
u'(t) + \mathcal{A}(t,u(t))= f(t),\\
u(s)=u_s.
\end{cases}
\end{equation}  

A function $u\in L^0(s,T;X_1)$  is called a {\em strong solution} to \eqref{eq:parabolic_problem_general} if $r\mapsto \mathcal{A}(r, u(r))\in L^1(s,T;X_0)$ and for all $t\in [s,T]$, 
\[u(t) + \int_s^t \mathcal{A}(r,u(r)) dr = u_s+\int_s^t f(r) dr.\]
Note that in this case, $u\in W^{1,1}(s,T;X_0)\cap C([s,T];X_0)$ and we will always use this continuous version of $u$.

In order to define maximal $L^p$-regularity we consider the following special case of \eqref{eq:parabolic_problem_general}: 
For $f\in L^1(s,T;X_0)$ and $A:[0,T]\to \calL(X_1, X_0)$ strongly measurable in the strong operator topology and uniformly bounded in time, we consider the problem
\begin{equation}
\label{eq:parabolic_problem_prel}
\left\{
\begin{aligned}
    u' + A u &= f, \\
    u(s) &= u_s.
\end{aligned}
\right.
\end{equation}

For details on maximal $L^p$-regularity the reader is referred to the monographs \cite{HNVWvolume3,PSbook}. We will need a simple extension of the usual definition to the setting of time-dependent operators. 

\begin{definition}\label{def:MR}
Let $T\in (0,\infty)$. Suppose that $A\col[0,T]\to \calL(X_1, X_0)$ is strongly measurable in the strong operator topology and that 
\[C_A\ceqq \sup_{t\in [0,T]} \|A(t)\|_{\calL(X_1, X_0)}<\infty.\]
Let $p\in (1, \infty)$, $\kappa\in [0,p-1)$. 
The operator family $A$ is said to have \emph{maximal $L^p(s,T,w_{\kappa}^s;X_0)$-regularity} if 
for every $f\in L^p(s,T,w_{\kappa}^s;X_0)$ there exists a unique strong solution $u\in L^p(s,T,w_{\kappa}^s;X_1)$ to \eqref{eq:parabolic_problem_prel} with $u_s=0$, and there is a constant $C$ independent of $f$ such that for any $\tau\in (s,T]$ and any strong solution $v\in L^p(s,T,w_{\kappa}^s;X_1)$ to \eqref{eq:parabolic_problem_prel} with $u_s=0$  one has
\begin{equation}\label{eq:MRest}
\max\{\|v\|_{L^p(s,\tau,w_{\kappa}^s;X_1)}, \|v\|_{W^{1,p}(s,\tau,w_{\kappa}^s;X_0)}\} \leq C\|f\|_{L^p(s,\tau,w_{\kappa}^s;X_0)}. 
\end{equation}
The infimum of all admissible constants $C$ will be denoted by $\mathcal{M}_{p,\kappa,A}(s,T)$ and is called the \emph{maximal $L^p(s,T,w_{\kappa}^s;X_0)$-regularity constant}. 
\end{definition}
The flexibility in $\tau$ in the estimate \eqref{eq:MRest} is in order to ensure uniqueness of the solution on all subintervals $[s,\tau]$ as well. 
 
Due to the trace method and since $u(s) = 0$, the estimate \eqref{eq:MRest} also implies (see \cite[Cor.\ L.4.6]{HNVWvolume3})
\begin{align*}
\|u\|_{C([s,\tau];X_{1-\frac{1+\kappa}{p},p})} + \|u\|_{C_{\kappa/p}((s,\tau];X_{1-\frac1p,p})}\lesssim_{p,\kappa,X_0, X_1} \mathcal{M}_{p,\kappa,A}(s,T) \|f\|_{L^p(s,\tau,w_{\kappa}^s;X_0)}. 
\end{align*}

Some further remarks are in order:
\begin{remark}\label{rem:MRdef}\ 
\begin{enumerate}
\item\label{it1:rem:MRdef} The above definition is a special case of \cite{TV26}, where we do not assume the uniform boundedness  of $\|A(t)\|_{\calL(X_1, X_0)}$. However, in the current manuscript this does not lead to any restrictions. 
\item\label{it2:rem:MRdef} Let $p_0\in (1, \infty)$ and assume $A$ does not depend on time. In this case it suffices to consider $p=p_0$, $\kappa=0$,  $s=0$, $\tau=T$ in Definition \ref{def:MR}. This already implies the case with arbitrary $p\in (1, \infty)$, $\kappa\in (-1,p-1)$, $T>0$, $\tau\in (0,T)$. Moreover, in that case $-A$ generates an analytic $C_0$-semigroup and the strong solution can be represented by a convolution of $f$ with the semigroup. The details on these matters can be found in \cite[\S17.2]{HNVWvolume3}. 
    \end{enumerate}
\end{remark}

\subsection{A singular perturbation theorem}

We specialize the linear theory of \cite{TV26} to the exponents
needed for the terms $B$, $F$, and $G$ later on. These terms share the same
time-space Sobolev index, although their time-integrability and
spatial regularity differ. The resulting solution estimate depends
on the size of the singular coefficient and does not require that
coefficient to be small.

A reference operator supplies maximal regularity on the higher
spatial levels. The leading family $A$ is only required to have
maximal regularity on the original couple $(X_0,X_1)$ and to be
locally uniformly bounded from $X_1$ to $X_0$.

Throughout this paper, we will always consider the parameters $p,\kappa,\gamma,\alpha,\tilde \alpha$ as being fixed. 

\begin{assumption}[Parameters]\label{ass:parameters}
Let  $p,\kappa,\gamma,\alpha,\tilde \alpha$ be such that $p\in (1, \infty)$, $\kappa\in [0,p-1)$,  $\gamma\in (0,1-\frac{1+\kappa}{p})$, 
    $\alpha\in [0,1-\frac{1+\kappa}{p})$, $\tilde\alpha\in [0,1-\frac{1+\kappa}{p}-\gamma)$. Let 
     $\pf, \ptf,q,\tilde q$ be defined by 
\begin{align*}
\frac{1+\kappa}{\pf} &\ceqq \frac{1+\kappa}p + \alpha 
&
\frac{1+\kappa}{\ptf} & \ceqq \frac{1+\kappa}p + \tilde\alpha \\
\frac1q
&\ceqq \frac1p+\gamma,
&
\frac1{\tilde q}
&\ceqq \frac1{\ptf}+\gamma
 =\frac1p+\frac{\tilde\alpha}{1+\kappa}+\gamma.
\end{align*}
\end{assumption}

In the special case $\alpha = \tilde \alpha=0$, one has $\pf = \ptf = p$ and $q=\tilde q$. In applications to large deviations we will take $\gamma=\frac12$.

Recall the following notion of $(p,\kappa)$-admissible triple from \cite{TV26}: 
\begin{definition}[$(p,\kappa)$-admissibility]\label{def:admissible}
Let $p\in (1,\infty)$ and $\kappa\geq 0$. A triple $(r,\nu,\eta)$ is $(p,\kappa)$-admissible if $\eta\in(0,1)\cap(0,1-\frac{1+\kappa}{p})$, $\nu\geq 0$   and 
\begin{align*}
    \nu+1 <r \leq p, \qquad
    \frac{\kappa}{p}\leq \frac{\nu}{r}, \qquad 
  \frac{1+\kappa}{p}<\frac{1+\nu}{r}\leq \frac{1+\kappa}{p}+\eta.    
\end{align*}
The case $(p, \kappa, 0)$ will also be called admissible for simplicity. 
\end{definition}  
The choice $(p, \kappa, 0)$ was left out of the definition of admissibility in \cite{TV26}, but it is included in the linear theory anyway. Therefore, in the current manuscript it is more sensible to call this case admissible as well.

Then the following is straightforward to check:
\begin{lemma}\label{lem:adm appl}
Let $p\in(1,\infty)$ and $\kappa\in[0,\infty)$. Let $\gamma\in(0,1-\frac{1+\kappa}{p})$. Let $\alpha, \tilde \alpha, \pf, \ptf, q, \tilde q$ be as in Assumption \ref{ass:parameters}. Each of the following triples is $(p,\kappa)$ admissible:
\[(q,\frac{\kappa q}{p},\gamma), \qquad  (\pf,\kappa,\alpha),  \qquad  (\tilde q,\frac{\kappa\tilde q}{\ptf},\gamma+\tilde\alpha).\]
\end{lemma}

The above triples are used for $B$, $F$ and $G$ respectively. 

\begin{assumption}[Reference operator]\label{ass:refoperator}
There exists an $\hat A\in \calL(X_{1},X_{0})$ such that $\hat A$ has maximal $L^{p}(0,T;X_0)$-regularity for some (equivalently for all) $T\in (0,\infty)$. Define 
\[X_{1+\eta}\ceqq [X_1,D(\hat A^2)]_{\eta},\qquad  \eta\in(0,1).\]
\end{assumption}

\begin{assumption}[Leading operator family $A$]\label{ass:Atime-dep} 
Let $p\in(1,\infty)$, $\kappa\in[0,p-1)$, and $s\in[0,\infty)$. 
Suppose that  $A\col\R_+\to \calL(X_1, X_0)$ is strongly measurable in the strong operator topology, and 
\[\sup_{t\in [0,T]} \|A(t)\|_{\calL(X_1, X_0)}<\infty, \ \ \ T>0.\] 
Suppose that $A$ has maximal $L^p(s,T,\wk^s;X_0)$-regularity for all $T\in(s,\infty)$ (see Definition \ref{def:MR}). The maximal regularity constant is denoted by $\mathcal{M}_{p,\kappa,A}(s,{T})$.   
\end{assumption} 

We note that Assumption \ref{ass:Atime-dep} is formulated for a fixed $s$. The following further uniformity condition will play a crucial role in Section \ref{sec:blowup}. 

\begin{assumption}[Uniformity of $A$ under time shifts]\label{ass:uniform constants} 
Let $p\in(1,\infty)$ and $\kappa\in[0,p-1)$. Assumption \ref{ass:Atime-dep} holds for all $s\in[0,\infty)$, and we assume that 
\[\sup_{s\in [0,T)}\mathcal{M}_{p,\kappa,A}(s,{T})<\infty, \ \ \  T>0. \]  
\end{assumption}

\begin{lemma}[Extrapolation for the reference operator]\label{lem:time-indep maxreg constants}
Let Assumption \ref{ass:refoperator} hold. Let $(r,\nu,\eta)$ be such that $r\in(1,\infty)$, $0\leq \nu<r-1$, and $\eta\in[0,1)$. 
Then, $\hat A|_{X_{1+\eta}}$ has maximal $L^r(s,T,w_{\nu}^s;X_\eta)$-regularity for all $0\leq s<T<\infty$   
and  
\[
\sup_{s\in[0,T)}\mathcal{M}_{r,\nu,\hat A|_{X_{1+\eta}}}(s,{T})\leq\mathcal{M}_{r,\nu,\hat A|_{X_{1+\eta}}}(0,{T})<\infty.
\] 
\end{lemma}
\begin{proof}
  The maximal $L^r(s,T,w^s_{\nu};X_\eta)$-regularity follows from the proof of \cite[Cor.\ 3.13]{TV26}. The final claim follows from shifting the time-independent operator $\hat A$ and applying \cite[Lem.\ 2.2]{TV26}. 
\end{proof}

The next simple lemma is an analog of \cite[Lem.\ 5.4]{AV22nonlinear2}. 
\begin{lemma}[Shifting and removing weights]\label{lem:kappa implies zero}
If $\bar{A}$ satisfies Assumption \ref{ass:Atime-dep} with $s=0$ for some $\kappa\in[0,p-1)$, then $\bar A$ satisfies Assumption \ref{ass:Atime-dep} with $\kappa=0$ for any $s\in(0,\infty)$. Moreover, for all $T\in(s,\infty)$:
\begin{align*}
\mathcal{M}_{p,0,\bar A}(s,T)&\leq s^{-\nicefrac{\kappa}{p}}T^{\nicefrac{\kappa}{p}}\mathcal{M}_{p, \kappa,\bar A}(0,T). 
\end{align*}
\end{lemma}
\begin{proof}
This follows from the fact that maximal $L^p(0,T,\wk;X_0)$-regularity (see Definition \ref{def:MR}) implies maximal $L^p(s,T,\wk^0;X_0)$-regularity, see \cite[Lem.\ 2.2]{TV26}, combined with the estimates
\begin{align*}
 \|u\|_{L^p(s,T,w_{0} ;X_1)\cap W^{1,p}(s,T,w_{0} ;X_0)}&\leq s^{-\nicefrac{\kappa}{p}}\|u\|_{L^p(s,T,w_{\kappa} ;X_1)\cap W^{1,p}(s,T,w_{\kappa} ;X_0)},\\
 \|f\|_{L^p(s,T,\wk ;X_0)}&\leq T^{\nicefrac{\kappa}{p}}\|f\|_{L^p(s,T,w_{0} ;X_0)}.
\end{align*}  
\end{proof}

In order to state the main perturbation theorem of \cite{TV26} we introduce the following flexible space of inhomogeneities: 
\begin{equation}\label{eq:def L+}
\begin{aligned}
L_+(s,T)\ceqq &\; L^p(s,T,\wk^s;X_0) & \text{($A$-part)} \\ 
& + L^{\pf}(s,T,\wk^s;X_\alpha) & \text{($F$-part)}  \\ 
& +L^q(s,T,\wkqp^s ;X_{\gamma}) & \text{($B$-part)}\\ 
& +L^{\tilde q}(s,T,\wktqtp^s ;X_{\gamma+\tilde \alpha}) &\, \text{($G$-part)}.\!\!
\end{aligned}
\end{equation}
One can check that all of the spaces appearing in $L_+(s,T)$ have the same time-space Sobolev index $-(1+\kappa)/p$. 

The corresponding maximal regularity space is as follows:
\begin{equation}\label{eq:def MRplus}\begin{aligned}
\MR_+(s,T)\ceqq &
\Big(L^p(s,T,\wk^s;X_1)\cap W^{1,p}(s,T,\wk^s;X_0)\Big) & \text{($A$-part)}
\\
&+\Big(L^{\pf}(s,T,\wk^s;X_{1+\alpha})\cap W^{1,\pf}(s,T,\wk^s;X_{\alpha})\Big) & \text{($F$-part)}
\\
& + \Big(L^q(s,T,\wkqp^s;X_{1+\gamma})\cap W^{1,q}(s,T,\wkqp^s;X_\gamma)\Big) & \text{($B$-part)}
\\ &+\Big(L^{\tilde q}(s,T,\wktqtp^s;X_{1+\gamma+\tilde \alpha})\cap W^{1,\tilde q}(s,T,\wktqtp^s;X_{\gamma+\tilde \alpha})\Big) & \text{($G$-part)}.\!\!
\end{aligned}
\end{equation}
The mixed integrability and spatial regularity are needed due to the singular behavior of skeleton equations.  We indicated which parts are relevant for which terms of the nonlinear equation \eqref{eq:parabolic_nonlinear_intro}. 
The regularity space is quite complicated, but often the following simpler regularity space is enough (see \cite[Cor.\ 3.6]{TV26}). 

Define the space:
\begin{align}
\label{eq:def Epkappa}
E_{p,\kappa}(s,T) & \ceqq L^p(s,T,\wk^s;X_1)\cap C([s,T];\Xtr).
\end{align}
Then 
\begin{equation}\label{eq: MR into Lp cont weighted cont}
\MR_+(s,T)\hookrightarrow E_{p,\kappa}(s,T).
\end{equation}
The latter space depends only on $(p,\kappa)$ and not on $\gamma, \alpha, \tilde \alpha$. The norm in the embedding \eqref{eq: MR into Lp cont weighted cont} is in general $T$-dependent, and blows up if $s\uparrow T$ unless one restricts to functions which vanish at $s$.

The following theorem gives the linear estimate used throughout Section \ref{sec:localwpn}. Its estimate is uniform in the initial time and on bounded sets of singular coefficients. Existence and maximal regularity follow from \cite[Th.\ 3.11]{TV26} and Lemma \ref{lem:time-indep maxreg constants}. The stated stronger uniqueness in $L^p(s,T,\wk^s;X_1)$ uses the additional boundedness assumption on $A$ and is proved below.

\begin{theorem}[Singular perturbation]\label{th:maxreg}
Let $p,\kappa,\gamma,\alpha,\tilde \alpha$ satisfy Assumption \ref{ass:parameters} and let $0\leq s<T<\infty$.  Suppose that Assumptions \ref{ass:refoperator} and \ref{ass:Atime-dep} hold. 
Let ${B}\col \R_+\to \calL(X_1,X_{\gamma})$ be   strongly measurable in the strong operator topology and suppose that 
\[\|{B}(\cdot)\|_{\calL(X_1,X_{\gamma})}\leq {b}(\cdot) \ \ \text{with} \ \ b\in L^{1/\gamma}_\loc([0,\infty)).\] 
Let $u_s\in (X_0, X_1)_{1-\frac{1+\kappa}{p},p}$  and $f\in L_+(s,T)$. 
Then the following equation has a unique strong solution $u\in L^p(s,T,w_{\kappa}^s;X_1)$:
\[
\begin{cases}
u' + Au+Bu= f,\\
u(s)=u_s.
\end{cases}
\] 
Moreover, $u\in \MR_+(s,T)$ and 
\begin{equation}\label{eq:MRLpCC}
\|u\|_{\MR_+(s,T)} +\|u\|_{E_{p,\kappa}(s,T)}
  \leq \mathfrak{C}_{s,T} \big(\|u_s\|_{X_{1-\frac{1+\kappa}{p},p}} +  \|f\|_{L_+(s,T)}\big)  
\end{equation}
for a constant $\mathfrak{C}_{s,T}$ independent of $u_s$ and $f$ and 
nondecreasing in $T$, $\|{b}\|_{L^{1/\gamma}(0,T)}$, $\mathcal M_{p,\kappa,A}(s,T)$, and $\sup_{r\in[s,T]}\|A(r)\|_{\mathcal L(X_1,X_0)}$.

If also Assumption \ref{ass:uniform constants} holds, then $\mathfrak{C}_{s,T}$ can additionally be chosen independent of $s$, with  
$\mathcal M_{p,\kappa,A}(s,T)$ in the dependence above  replaced by $\sup_{r\in[0,T)}\mathcal M_{p,\kappa,A}(r,T)$. 
\end{theorem}

The existence and the estimates follow from \cite[Th.\ 3.11]{TV26}. The above uniqueness assertion is stronger and follows from the additional assumptions made here as we will show next. 
\begin{proof}[Proof of uniqueness]
To prove the uniqueness, by a translation argument, we may assume $s=0$. It suffices to check that any strong solution $u\in L^p(0,T,w_{\kappa};X_1)$ is already in $\MR_+(0,T)$. Indeed, after that we can apply the uniqueness assertion of \cite[Th.\ 3.11]{TV26}. 

By H\"older's inequality,
\[
\|Bu\|_{L^q(0,T,\wkqp;X_\gamma)}
\leq \|b\|_{L^{1/\gamma}(0,T)}
     \|u\|_{L^p(0,T,\wk;X_1)},
\]
so $f-Bu\in L_+(0,T)$. By Assumption \ref{ass:refoperator}, the solution to 
\[
v'+\hat A v=f-Bu,\qquad v(0)=0
\]
satisfies $v\in\MR_+(0,T)$.  Since $u,v\in L^p(0,T,\wk;X_1)$ and
$\|A\|_{\calL(X_1, X_0)}$ is uniformly bounded in time, we obtain
\[
(u-v)'=-Au+\hat A v\in L^p(0,T,\wk;X_0).
\]
Consequently,
\[
u-v\in W^{1,p}(0,T,\wk;X_0)
       \cap L^p(0,T,\wk;X_1)\subseteq\MR_+(0,T).
\]
Thus $u\in\MR_+(0,T)$, and uniqueness follows from
\cite[Th.\ 3.11]{TV26}.
\end{proof}

\begin{remark}\label{rem: MRplus emb}
The following embedding results hold for $\MR_+(s,T)$. 
\begin{enumerate}
\item Let $C_{\delta}((s,T];Y)$ be defined as the space of continuous functions $u\col (s,T]\to Y$ for which $\|u\|_{C_{\delta}((s,T];Y)}\ceqq \sup_{t\in(s,T]}(t-s)^{\delta}\|u(t)\|_{Y}<\infty$. Then \cite[Cor.\ 3.6]{TV26} yields 
\begin{equation}\label{eq: MR into Cw}
\MR_+(s,T) \hookrightarrow C_{\nicefrac{\kappa}{p}}((s,T];\Xtrzero)
\end{equation}
\item If $X_0$ is a UMD space, then \cite[Cor.\ 3.25, Rem.\ 3.26]{TV26} yields 
  \begin{equation}\label{eq: MR into Hdeltap}
    \MR_+(s,T)\into H^{\theta,p}(s,T,w_\kappa^s;X_{1-\theta}), \qquad \theta\in[0,1-\max\{\alpha,\gamma+\tilde \alpha\}].
  \end{equation}
\end{enumerate}
The norms of the above embeddings are $T$-dependent and blow up as $T\downarrow s$, unless restricting to functions vanishing at $s$. However, by \cite[Rem.\ 3.12]{TV26}, the following estimate does hold with a constant $C_{s,T}$ which is nondecreasing in $T$: 
\begin{equation*}
\|u\|_{C_{\nicefrac{\kappa}{p}}((s,T];\Xtrzero)} + \|u\|_{H^{\theta,p}(s,T,w_\kappa^s;X_{1-\theta})} 
  \leq C_{s,T} \big(\|u_s\|_{X_{1-\frac{1+\kappa}{p},p}} +  \|f\|_{L_+(s,T)}\big),
\end{equation*}
where for the $H^{\theta,p}$-part we need the UMD condition again. 

In the  estimate  above, $C_{s,T}$ can be chosen
with the same dependence on the parameters as $\mathfrak C_{s,T}$
in Theorem \ref{th:maxreg}.
In particular, under Assumption \ref{ass:uniform constants},
it can be chosen independently of $s$.
\end{remark}

Although $A+B$ need not satisfy the uniform boundedness assumption of Definition \ref{def:MR}, the result of Theorem \ref{th:maxreg} could be seen as a maximal $L^p$-regularity result for $A+B$ if one uses the right generalisation of the definition. This viewpoint is not needed in the current manuscript, but for further details on this the reader is referred to \cite{TV26}.

\begin{table}[htbp]
\centering
\small
\renewcommand{\arraystretch}{1.28}
\setlength{\tabcolsep}{5pt}
\begin{tabularx}{\textwidth}{
  @{}
  |>{\centering\arraybackslash}p{0.115\textwidth}
  |>{\raggedright\arraybackslash}p{0.25\textwidth}
  |>{\raggedright\arraybackslash}p{0.2\textwidth}
  |>{\raggedright\arraybackslash}X|
  @{}
}
\hline
\textbf{Parameter}
&
\textbf{Name}
&
\textbf{Definition}
&
\textbf{Nonlinearity}
\\
\hline

$(p, \kappa)$
&
integrability and weight
&
&
$A(\cdot,u)u\in L^p(w_{\kappa};X_0)$.
\\
$(\gamma,q)$
&
$B$-exponents
&
$\frac1q=\frac1p+\gamma$
&
$B(\cdot,u)u\in L^q(w_{\kappa q/p};X_\gamma)$.
\\
$(\alpha, p_{\alpha})$
&
$F$-range indices
&
$\frac{1+\kappa}{\pf}
=
\frac{1+\kappa}{p}+\alpha$
&
$F(\cdot, u)\in 
L^{\pf}(w_\kappa;X_\alpha)$.
\\
$(\tilde\alpha,\tilde q)$
&
$G$-range indices
&
$\frac{1+\kappa}{\ptf}
=
\frac{1+\kappa}{p}+\tilde\alpha$, \quad  $\frac1{\tilde q}
= \frac1{\ptf}+\gamma$ \vspace{4pt}
&
$G(\cdot,u)\in
L^{\tilde q}(\wktqtp;X_{\gamma+\tilde\alpha})$.
\\
\hline
\end{tabularx}
\caption{Parameters associated with the nonlinear terms with $p\in (1, \infty), \kappa\in [0,p-1), 0\leq\alpha,\gamma<1-\frac{1+\kappa}{p}, 0\leq\tilde\alpha
<
1-\frac{1+\kappa}{p}-\gamma,  \gamma\neq 0$.
}
\label{tab:nonlinear-parameters}
\end{table}

\begin{table}[htbp]
\centering
\small
\renewcommand{\arraystretch}{1.25}
\setlength{\tabcolsep}{5pt}
\begin{tabularx}{\textwidth}{
  @{}
  |>{\centering\arraybackslash}p{0.11\textwidth}
  |>{\raggedright\arraybackslash}p{0.24\textwidth}
  |>{\raggedright\arraybackslash}X|
  @{}
}
\hline
\textbf{Space}
& \textbf{Name}
& \textbf{Definition}
\\
\hline
$E_{p,\kappa}(s,T)$
& basic solution space
& $\displaystyle
  \begin{aligned}[t]
  &L^p(s,T,w_\kappa^s;X_1)
  \cap C\bigl([s,T];X_{1-\frac{1+\kappa}{p},p}\bigr)
  \end{aligned}$
\\[8pt]
\hline
$\mathrm{MR}_+(s,T)$
& maximal regularity space
& $\displaystyle
  \begin{aligned}[t]
  &\Bigl(L^p(s,T,w_\kappa^s;X_1)\cap W^{1,p}(s,T,w_\kappa^s;X_0)\Bigr)
  \\[3pt]
  &{}+\Bigl(L^{p_\alpha}(s,T,w_\kappa^s;X_{1+\alpha})\cap W^{1,p_\alpha}(s,T,w_\kappa^s;X_\alpha)\Bigr)
  \\[3pt]
  &{}+\Bigl(L^q(s,T,w_{\kappa q/p}^s;X_{1+\gamma})\cap W^{1,q}(s,T,w_{\kappa q/p}^s;X_\gamma)\Bigr)
  \\[3pt]
  &{}+\Bigl(L^{\tilde q}(s,T,w_{\kappa\tilde q/p_{\tilde\alpha}}^s;
                         X_{1+\gamma+\tilde\alpha})\cap W^{1,\tilde q}(s,T,w_{\kappa\tilde q/p_{\tilde\alpha}}^s;
                             X_{\gamma+\tilde\alpha})\Bigr)
  \end{aligned}$
\\[8pt]
\hline
$L_+(s,T)$
& inhomogeneity space
& $\displaystyle
  \begin{aligned}[t]
  &L^p(s,T,w_\kappa^s;X_0)
  +L^{p_\alpha}(s,T,w_\kappa^s;X_\alpha)
  \\[3pt]
  &{}+L^q(s,T,w_{\kappa q/p}^s;X_\gamma)+L^{\tilde q}(s,T,w_{\kappa\tilde q/p_{\tilde\alpha}}^s;
                   X_{\gamma+\tilde\alpha}) 
  \end{aligned}$ \vspace{4pt}
\\[8pt]
\hline
\end{tabularx}
\caption{Function spaces used in the linear and nonlinear theory.}
\label{tab:function-spaces}
\end{table}
 
\section{Local well-posedness}\label{sec:localwpn}

In this section we prove local well-posedness for a quasilinear evolution equation with critical time-singular terms. The existence interval and solution estimates will be uniform when the structural bounds and the short-time forcing profile are fixed and the singular coefficient ranges over a bounded set in $L^{1/\gamma}$.

On $X_0$ we consider the following evolution equation
\begin{equation}
\label{eq:parabolic_nonlinear}
\begin{cases}
u' + (A(\cdot,u)+B(\cdot,u)) u= F(\cdot,u)+ G(\cdot,u)+ f,\\
u(0)=v_0.
\end{cases}
\end{equation}

The leading operator $A$ may depend on time and on the solution. The terms $B$ and $G$ are allowed to be unbounded in time, with their size controlled by $b\in L^{1/\gamma}_{\mathrm{loc}}$. The functions $F$ and $G$ permit critical nonlinear growth
while preserving the time-space Sobolev index of the leading term. All space-time Sobolev indices coincide with the Sobolev index of $A (\cdot, u) u$ and are $-\frac{1+\kappa}{p}$.

\subsection{Nonlinear assumptions and main result on local well-posedness}

We impose local Lipschitz conditions on the coefficients on an open subset of the trace space. The growth conditions on $F$ and $G$ involve separate interpolation indices for the coefficient and the difference of two arguments. Their criticality conditions ensure that the nonlinear terms belong to the inhomogeneity space $L_+(0,T)$. The forcing assumption is formulated so that the local existence time can be chosen uniformly for a family of equations.

\begin{assumption}\label{ass:nonlinear}
Let $p,\kappa,\gamma,\alpha,\tilde \alpha$ be as in Assumption \ref{ass:parameters}.  Let 
$\Opk$ be an open subset of $\Xtr$.

\begin{enumerate}
\item\label{it1:nonlinear} Let $A\col \R_+\times \O\to \calL(X_1,X_0)$ and $B\col \R_+\times \O\to \calL(X_1, X_{\gamma})$ be strongly measurable,  
and for all $T>0$ and $ n\geq 0$, there exists $C_{n,T}>0$ such that for all $t\in[0,T]$ and $x,y\in \Opk$ with $\|x\|_{\Xtr},\|y\|_{\Xtr}\leq n$:
\begin{align}
&\begin{cases}
 &\|A(t,x)\|_{\calL(X_1,X_0)}\leq C_{n,T}, \\  
 &\|B(t,x)\|_{\calL(X_1,X_{\gamma})}\leq C_{n,T}b(t), \\ 
 \end{cases}\label{eq: growth bnd AB}\\
 &\begin{cases}
& \|A(t,x)-A(t,y)\|_{\calL(X_1,X_0)}\leq C_{n,T}\|x-y\|_{\Xtr}, \\  
&\|B(t,x)-B(t,y)\|_{\calL(X_1,X_{\gamma})}\leq C_{n,T}b(t)\|x-y\|_{\Xtr},
\end{cases}\label{eq: loc lip cond AB} 
\end{align}
where $b\in L^{{1}/{\gamma}}_{\loc}([0,\infty))$ is a given function.  

\item\label{it2:nonlinear} Suppose that 
\[
F\col \R_+\times (X_1\cap\O)\to X_\alpha, \qquad G\col \R_+\times (X_1\cap\O)\to X_{\gamma+\tilde \alpha}
\]
are Borel measurable maps and satisfy the following conditions: there exists an $m\in\N$  
such that for all $n\geq 0$ and $T>0$ there exists $L_{n,T}>0$ such that for all $u,v\in X_1\cap\Opk$ with $\|u\|_{X_{1-\frac{1+\kappa}{p},p}},\|v\|_{X_{1-\frac{1+\kappa}{p},p}}\leq n$ and for all $t\in [0,T]$: 
\begin{align}
  &    \begin{cases}
      &\|F(t,u)\|_{X_{\alpha}} \leq  L_{n,T} \sum_{j=1}^m(1+\|u\|_{X_{\varphi_j,1}}^{\rho_j}\|u\|_{X_{\beta_j,1}}), \\
      &\|G(t,u)\|_{X_{\gamma+\tilde \alpha}} \leq  L_{n,T}  b(t)\sum_{j=1}^m(1+\|u\|_{X_{\tilde{\varphi}_j,1}}^{\tilde{\rho}_j} \|u\|_{X_{\tilde{\beta}_j,1}}),
      \end{cases}\label{eq: growth bnd FG}\\
&\begin{cases}
      &\|F(t,u)-F(t,v)\|_{X_{\alpha}} \leq L_{n,T} \sum_{j=1}^m(1+\|u\|_{X_{\varphi_j,1}}^{\rho_j}+\|v\|_{X_{\varphi_j,1}}^{\rho_j})\|u-v\|_{X_{\beta_j,1}}, \\
      &\|G(t,u)-G(t,v)\|_{X_{\gamma+\tilde \alpha}} \leq L_{n,T} b(t)\sum_{j=1}^m(1+\|u\|_{X_{\tilde{\varphi}_j,1}}^{\tilde{\rho}_j}+\|v\|_{X_{\tilde{\varphi}_j,1}}^{\tilde{\rho}_j})\|u-v\|_{X_{\tilde{\beta}_j,1}},
      \end{cases}\label{eq: loc lip cond FG}
\end{align}
where $\varphi_j,\tilde{\varphi}_j\in(1-\frac{1+\kappa}{p},1)$, $\beta_j\in(1-\frac{1+\kappa}{p},\varphi_j]$, $\alpha\in [0,1-\frac{1+\kappa}{p})$, $\tilde{\beta}_j\in (1-\frac{1+\kappa}{p},\tilde \varphi_j]$,
$\tilde\alpha\in[0,1-\frac{1+\kappa}{p}-\gamma)$, and $\rho_j,\tilde{\rho}_j\in(0,\infty)$ satisfy  for $j=1,\ldots,m$:
\begin{align}
&  1-\frac{1+\kappa}{p}\geq \frac{\beta_j+\rho_j\varphi_j-\alpha-1}{\rho_j},\label{eq: subcriticalF}\\
&  1-\frac{1+\kappa}{p}\geq \frac{ \tilde{\beta}_j+\tilde{\rho}_j\tilde{\varphi}_j -\tilde \alpha-1}{\tilde{\rho}_j}.\label{eq: subcriticalG} 
\end{align}
\item\label{it3:nonlinear} Lastly, the inhomogeneity $f:(0,\infty)\to X_0$ is such that for all $T>0$,  $f|_{(0,T)}\in L_+(0,T)$, where $L_+(0,T)$ is defined as in \eqref{eq:def L+}, and we assume that there is a function $C_{\rm inhom}:\{(t_1, t_2):0\leq t_1<t_2<\infty\}\to [0,\infty)$ such that for all $s<T$
\begin{align}\label{eq:condfinhom}
\|f\|_{L_+(s,T)}\leq C_{\rm inhom}(s,T) (1+\|b\|_{L^{1/\gamma}(s,T)}),
\\ \lim_{T \downarrow s}C_{\rm inhom}(s,T) = 0 \ \ \text{for all $s\geq 0$.}\nonumber 
\\ C_{\rm inhom}(s_1, s_2)  \leq C_{\rm inhom}(t_1, t_2) \ \ \text{if $[s_1,s_2]\subseteq [t_1, t_2]$.}\nonumber
\end{align}
\end{enumerate}
\end{assumption}

\begin{table}[htbp]
\centering
\renewcommand{\arraystretch}{1.2}
\setlength{\tabcolsep}{5pt}
\begin{tabularx}{\textwidth}{
  @{}
  |>{\centering\arraybackslash}p{0.06\textwidth}
  |>{\raggedright\arraybackslash}p{0.33\textwidth}
  |>{\raggedright\arraybackslash}X|
  @{}
}
\hline
{}
& \textbf{Name}
& \textbf{Role in the assumptions}
\\
\hline
$\alpha,\tilde\alpha$
& range shift indices
& $F(t,u)\in X_\alpha$ and
  $G(t,u)\in X_{\gamma+\tilde\alpha}$
\\[3pt]
$\beta_j,\tilde\beta_j$
& difference regularity indices for $F$ and $G$
&  $\|u-v\|_{X_{\beta_j,1}}$ for $F$ and
  $\|u-v\|_{X_{\tilde\beta_j,1}}$ for $G$
\\[3pt]
$\varphi_j,\tilde\varphi_j$
& growth regularity indices for $F$ and $G$
& $\|u\|_{X_{\varphi_j,1}}^{\rho_j}
  +\|v\|_{X_{\varphi_j,1}}^{\rho_j}$ for $F$
  \newline and $\|u\|_{X_{\tilde \varphi_j,1}}^{\tilde \rho_j}
  +\|v\|_{X_{\tilde \varphi_j,1}}^{\tilde \rho_j}$ for $G$
\\[3pt]
$\rho_j,\tilde\rho_j$ 
& growth exponents for $F$ and $G$
& Powers appearing in the Lipschitz coefficient
\\[3pt]
$\gamma$
& spatial--temporal balance
& $B(t,u)u\in X_\gamma$,  $G(t,u)\in X_{\gamma+\tilde\alpha}$
  and $b\in L^{1/\gamma}_{\mathrm{loc}}([0,\infty))$
\\[3pt]
$b$
& singular coefficient
& Controls $B$, $G$ and $f$
\\
\hline
\end{tabularx}
\caption{Parameters in the nonlinear assumptions. The untilded parameters $(\alpha, \beta_j, \varphi_j, \rho_j)$ refer to $F$, and the tilded parameters refer to $G$.}
\label{tab:nonlinear-assumption-parameters}
\end{table}

\begin{remark}\label{rem: triple choice justif}
The range shift indices $\alpha$ and $\tilde{\alpha}$ could be zero. Their role is to increase flexibility in the criticality conditions \eqref{eq: subcriticalF} and \eqref{eq: subcriticalG}. 

The term $B(\cdot, u)u$ is $X_{\gamma}$-valued and $G$ is $X_{\gamma+\tilde{\alpha}}$-valued, which makes them more regular in space. On the other hand, they are singular in time as $b$ in \eqref{eq: loc lip cond AB} and \eqref{eq: growth bnd FG} is not assumed to be uniformly bounded. This is exactly what is needed for the skeleton equation appearing in the weak convergence approach in large deviation theory. 
\end{remark}

Note that $F$ continuously extends to $\O\cap X_{\varphi,1}$, where $\varphi= \max_j \varphi_j$. A similar result holds for $G$. In the proofs and statements below we will always choose $m=1$ for simplicity, and therefore, also write $(\beta,\varphi, \rho, \wt{\beta}, \wt{\varphi}, \wt{\rho})$ instead of   $(\beta_j,\varphi_j, \rho_j, \wt{\beta}_j, \wt{\varphi}_j, \wt{\rho}_j)$ for $j=1$ everywhere. For the general case one can intersect interpolation spaces and sum over the corresponding bounds. The above setting could be further generalized by allowing several distinct $(F,\alpha)$ and $(G,\tilde \alpha)$ as well, which we explain in the next remark.
\begin{remark}
Instead of one single $B$, $F$ and $G$ one could consider sums of them $B=\sum_{i=1}^{n} B_i$, $F=\sum_{i=1}^{n} F_i$, $G=\sum_{i=1}^{n} G_i$, with possibly different $\gamma_i$, $\alpha_i$, and $\wt{\alpha}_i$. To keep the number of indices manageable, we have chosen to write everything out for $n=1$. In the general case one needs to change $\MR_+$ and $L_+$ accordingly. There are no extra complications in the proofs. 
\end{remark}

Note that conditions \eqref{eq: subcriticalF} and \eqref{eq: subcriticalG} are equivalent to
\begin{align}
\rho_j\Big(\varphi_j-1+\frac{1+\kappa}{p}\Big)
+\beta_j & \leq 1+\alpha.\label{eq: critical interpol est j v4}
\\ \tilde \rho_j\Big(\tilde \varphi_j-1+\frac{1+\kappa}{p}\Big)
+\tilde \beta_j& \leq 1+\tilde \alpha,\label{eq: critical interpol est j v4tilde}
\end{align}
which is closer to the formulation used in \cite{AV22nonlinear1} and \cite{PSW}. 

The most common case is highlighted in the next remark and might be more transparent for the reader:
\begin{remark}
Usually in applications it is enough to work with $\varphi_j =\beta_j$. The growth condition on $F$ in this case is equivalent to 
\[\|F(t,u)\|_{X_{\alpha}} \leq  L_{n,T} + L_{n,T} \sum_{j=1}^m \|u\|_{X_{\beta_j,1}}^{\rho_j+1}.\]
Similar rewriting can be done for $G$ and for the corresponding Lipschitz estimates. Finally, we mention that on the right-hand side of the estimates it is sufficient to use the complex interpolation spaces $X_{\beta_j}$. Indeed, this is immediate from $X_{\beta_j,1}\hookrightarrow X_{\beta_j}$.
\end{remark}

\begin{remark}
The condition on the inhomogeneity $f$ looks unnatural at first sight. The reason for the current form is that later we will vary over a class of functions $f$ and $b$ for which \eqref{eq:condfinhom} holds with the same function $C_{\rm inhom}$. In that case $s=0$ and $T$ has to be chosen small uniformly over $b$ with $\|b\|_{L^{1/\gamma}(0,T_0)} \leq K$. In applications we will have $f = f_0 + bg$, where 
\[f_0\in L^p(0,T_0,\wk;X_0) + L^{\pf}(0,T_0,\wk;X_\alpha) \ \ \text{and} \ \ g\in L^p(0,T_0,\wk ;X_{\gamma})+L^{p_{\tilde \alpha}}(0,T_0,\wk ;X_{\gamma+\tilde \alpha}).\]
The required estimate \eqref{eq:condfinhom} follows from H\"older's inequality. 
\end{remark}

We will frequently use the following solution space
\[E_{p,\kappa}(0,T) \ceqq L^p(0,T,w_{\kappa};X_1)\cap C([0,T];X_{1-\frac{1+\kappa}{p},p}).\]

\begin{definition}
Suppose Assumption \ref{ass:nonlinear} is satisfied for some $p\in (1, \infty)$ and $\kappa\in [0, p-1)$. Let $T\in (0,\infty)$ and $v_0\in \Opk$. A function $u:[0,T]\to X_0$ is called a {\em strong $E_{p,\kappa}$-solution} to \eqref{eq:parabolic_nonlinear} if $u\in E_{p,\kappa}(0,T)$, 
$u$ is $\Opk$-valued, and the following identity holds for all $t\in [0,T]$:
\begin{equation}\label{eq:stronsol}
u(t) - v_0 + \int_0^t [A(s,u(s)) +B(s,u(s))] u(s) \dd s = \int_0^t [F(s,u(s)) + G(s,u(s)) + f(s)] \dd  s.
\end{equation}
\end{definition}
Due to Lemma \ref{lem:estFG} the integrals of the $F$- and $G$-terms exist as Bochner integrals in $X_0$. Furthermore, for $\Opk$-valued $u\in E_{p,\kappa}(0,T)$ and $v\in L^p(0,T,w_{\kappa};X_1)$
\begin{align}
F(\cdot,u)\in L^{\pf}(0,T,\wk;X_\alpha) \ \ & \text{and} \ \ G(\cdot, u) \in L^{\tilde q}(0,T,\wktqtp;X_{\gamma+\tilde \alpha}).\label{eq:FGintg}
\\ A(\cdot,u)v\in L^{p}(0,T,\wk;X_0)  \ \ &\text{and} \ \
B(\cdot,u)v\in L^q(0,T,\wkqp;X_{\gamma}). \label{eq:ABintg}
\end{align}
For $A$ this is clear from \eqref{eq: growth bnd AB}. For $B$ we give the details here. Let $n = \|u\|_{C([0,T];X_{1-\frac{1+\kappa}{p},p})}$. Then by \eqref{eq: growth bnd AB} and H\"older's inequality 
\begin{align*}
\|B(\cdot, u) v\|_{L^{q}(0,T,w_{\kappa q/p};X_\gamma)}\leq C_{n,T} \big\| b(t) \|v\|_{X_1}\big\|_{L^q(0,T,w_{\kappa q/p})} \leq C_{n,T}\|b\|_{L^{1/\gamma}(0,T)} \|v\|_{L^p(0,T,w_{\kappa};X_1)}.
\end{align*}

The following theorem gives a common existence interval for initial values near a fixed $u_0\in\Opk$. Only the leading operator family frozen at $u_0$ needs to have maximal regularity. For each fixed admissible equation, the solution depends Lipschitz continuously on its initial value on a small time-interval. The interval, neighbourhood, and estimates are uniform over the class of singular coefficients
and forcings specified below.

\begin{theorem}[Local well-posedness]\label{th: loc well-posedness nonlinear}
Let Assumptions \ref{ass:refoperator} and \ref{ass:nonlinear} hold. Suppose that $u_0\in\Opk$  and that $A(\cdot,u_0)$ satisfies Assumption \ref{ass:Atime-dep} with $s=0$. Then the following hold:
\begin{enumerate}
\item\label{it1:loc well-posedness nonlinear} There exist $T,\eps>0$ such that $B_{\Xtr}(u_0,\eps)\subset\Opk$ 
and for all $v_0\in B_{\Xtr}(u_0,\eps)$, the problem \eqref{eq:parabolic_nonlinear} has a unique strong $E_{p,\kappa}$-solution $u_{v_0}$ on $[0,T]$; 
\item\label{it2:loc well-posedness nonlinear} The regularity $u_{v_0}\in \MR_+(0,T)\hookrightarrow E_{p,\kappa}(0,T)$ holds (see \eqref{eq:def MRplus});
\item\label{it3:loc well-posedness nonlinear} Given $A,F$, the interpolation and growth parameters, and constants $(C_{n,T})_{n,T},$ $(L_{n,T})_{n,T}$, $(C_{\rm inhom}(0,T))_{T}$ in Assumption \ref{ass:nonlinear}, for any $T_0,K>0$, we can choose $\varepsilon>0$ and $T\in(0,T_0]$  uniformly over $\{\|b\|_{L^{1/\gamma}(0,T_0)}\leq K\}$ in the sense that the conclusion above is valid for any $(B,G,b,f)$ satisfying Assumption \ref{ass:nonlinear} with $\|b\|_{L^{1/\gamma}(0,T_0)}\leq K$, and such that for each of the three choices of $Z(0,T)$ of the spaces $\MR_+(0,T)$, $E_{p,\kappa}(0,T)$, $C_{\nicefrac{\kappa}{p}}((0,T];\Xtrzero),$  one has
\begin{align*}
  \|u_{v_0}\|_{Z(0,T)}&\leq 1+C_{u_0,A,\hat A,T_0,K}\|u_0\|_{\Xtr}, 
\\  \|u_{v_0}-u_{v_1}\|_{Z(0,T)}& \leq \tilde{C}_{u_0,A,\hat A,T_0,K}\|v_0-v_1\|_{\Xtr},
\end{align*}
for constants $C_{u_0,A,\hat A,T_0,K}$, $\tilde C_{u_0,A,\hat A,T_0,K}$ independent of $b$, and for $v_1\in B_{\Xtr}(u_0,\eps)$. 
\end{enumerate}
\end{theorem}

\begin{remark}
In Theorem \ref{th: loc well-posedness nonlinear} the following additional properties can be shown:
\begin{enumerate}
\item If $X_0$ is UMD, then by \cite[Corollary 3.25 and Remark 3.26]{TV26} we further have 
    \[u_{v_0}\in H^{\theta,p}(0,T,w_\kappa;X_{1-\theta}), \qquad \theta\in[0,1-\max\{\alpha,\gamma+\tilde \alpha\}].\] 
Moreover, the estimates in \eqref{it3:loc well-posedness nonlinear} also hold if we take $Z(0,T)$ as the latter space. This follows from the proof below and from Remark \ref{rem: MRplus emb}. 
\item $u_{v_0}|_{[0,t]}$ is the unique strong $E_{p,\kappa}$-solution on $[0,t]$ for any $t\leq T$. 
\item The time $T$ depends on the profile of $u_0$ and not only on the norm of $u_0$. This is due to Lemma \ref{lem:zu0 unif bnds}. 
\end{enumerate}
\end{remark}

\subsection{Critical interpolation and nonlinear estimates}

The criticality conditions enter the proof through weighted interpolation estimates. We first choose time exponents that control the products in the growth and Lipschitz bounds for $F$ and $G$. The resulting estimates identify the nonlinear inhomogeneities and
provide the small factors needed in the fixed-point argument.

\begin{lemma}[Interpolation estimate]\label{lem:interpolationest}
Suppose that $p\in(1,\infty)$, $\kappa\in[0,{p}-1)$. Suppose that
\[\ell\in (1,\infty) \ \ \ \text{and} \ \ \   \phi\in (0,1)\cap \Big(1-\frac{1+\kappa}{p},
 \phi^*\Big], \ \ \text{where} \ \ \phi^* = 1-\frac{1+\kappa}{p}+\frac{1+\kappa}{\ell}.\]
Then there is a constant $C$ such that for all $T>0$ and $u\in L^\infty(0,T;X_{1-\frac{1+\kappa}{p},p})\cap L^{p}(0,T,\wk;X_1)$ one has 
\begin{align*}
  \|u\|_{L^{\ell}(0,T,\wk;X_{\phi,1})} \leq CT^{\varepsilon}\|u\|_{L^\infty(0,T;X_{1-\frac{1+\kappa}{p},p})}^{1-\theta}\|u\|_{L^{p}(0,T,\wk;X_1)}^{\theta},
\end{align*}
where $\theta =1-\frac{(1-\phi)p}{1+\kappa}\in (0,1)$ and $\varepsilon=
 \phi^* - \phi \geq 0$. 
\end{lemma}

The proof is a simple variation of the interpolation estimate in \cite[Lem.\ 4.3]{AVsurvey}.
For the proof one can use the following reiteration result (see \cite[Th.\ L.3.1]{HNVWvolume3}) :
\[\|x\|_{X_{\phi,1}}\leq C \|x\|_{X_{1-\frac{1+\kappa}{p},p}}^{1-\delta} \|x\|_{X_1}^{\delta}, \ \ x\in X_1 \ \ \text{with} \ \ \delta=1-(1-\phi)p/(1+\kappa).\]
After that one can apply H\"older's inequality.

We choose the time exponent for the growth factor at its
interpolation endpoint. The criticality condition then guarantees
enough remaining time integrability for the difference factor. To do so define
\[
\frac{1}{r'}
\ceqq
\frac{\rho
(\varphi-1+\frac{1+\kappa}{p})}
{\frac{1+\kappa}{p}+\alpha},
\ \ \text{and} \ \ \frac{1}{\tilde{r}'}
\ceqq
\frac{\tilde{\rho}
(\tilde{\varphi}-1+\frac{1+\kappa}{p})}
{\frac{1+\kappa}{p}+\tilde \alpha}.\]
Then, due to \eqref{eq: subcriticalF} and \eqref{eq: subcriticalG} it holds that $r',\tilde r' \in (1, \infty)$, and we define $r$ and $\tilde r$ as the H\"older conjugates of $r'$ and $\tilde r'$.

Now define
\begin{align}\label{eq: def frakX}
\begin{split}
\mathfrak{X}(s,T)\ceqq
&\Big(
L^{\pf r}(s,T,\wk^s;X_{\beta,1})
\cap
L^{\pf\rho r'}(s,T,\wk^s;X_{\varphi,1})
\Big)
\\
&\cap
\Big(
L^{\ptf\tilde{r}}(s,T,\wk^s;X_{\tilde{\beta},1})
\cap
L^{\ptf\tilde{\rho}\tilde{r}'}
(s,T,\wk^s;X_{\tilde{\varphi},1})
\Big).
\end{split}
\end{align}
Below we show that the criticality condition \eqref{eq: subcriticalF} ensures that we can apply Lemma \ref{lem:interpolationest} to obtain
\begin{align}\label{eq:frakXinter}
\|u\|_{L^{\pf r}(0,T,\wk;X_{\beta,1})} &\leq C T^{\varepsilon_\beta} \|u\|_{L^\infty(0,T;X_{1-\frac{1+\kappa}{p},p})}^{1-\theta_\beta}\|u\|_{L^{p}(0,T,\wk;X_1)}^{\theta_\beta}\leq  C T^{\varepsilon_{\beta}} \|u\|_{E_{p,\kappa}(0,T)}
\\ \label{eq:frakXinter2}
\|u\|_{L^{\pf\rho r'}(0,T,\wk;X_{\varphi,1})} & \leq C T^{\varepsilon_\varphi} \|u\|_{L^\infty(0,T;X_{1-\frac{1+\kappa}{p},p})}^{1-\theta_\varphi}\|u\|_{L^{p}(0,T,\wk;X_1)}^{\theta_\varphi}\leq  C T^{\varepsilon_\varphi} \|u\|_{E_{p,\kappa}(0,T)},
\end{align}
where $\theta_\beta = 1-\frac{(1-\beta)p}{1+\kappa}, \theta_{\varphi} = 1-\frac{(1-\varphi)p}{1+\kappa}$, and the values of $\varepsilon_{\beta}$ and $\varepsilon_{\varphi}$ can be read off from Lemma \ref{lem:interpolationest} and by construction $\varepsilon_\varphi=0$. The same type of interpolation estimates hold for $L^{\ptf\tilde{r}}(0,T,\wk;X_{\tilde{\beta},1})$ and $L^{\ptf\tilde{\rho}\tilde{r}'}(0,T,\wk;X_{\tilde{\varphi},1})$, using \eqref{eq: subcriticalG}. 

We provide a detailed proof of \eqref{eq:frakXinter} by checking the conditions of Lemma \ref{lem:interpolationest}. We have 
\[\beta^* =1-\frac{1+\kappa}{p}+\frac{1+\kappa}{\pf r} =1-\frac{1+\kappa}{p}+\frac{1+\kappa}{\pf} -\frac{1+\kappa}{\pf r'} = 1 + \alpha  - \rho
(\varphi-1+\frac{1+\kappa}{p}). \]
Therefore, the condition $\beta\leq \beta^*$ coincides with \eqref{eq: subcriticalF}. 

In particular, this shows that one has the continuous embedding 
\begin{align}\label{eq:EpkappaXemb}
E_{p,\kappa}(0,T) \hookrightarrow \X(0,T) \ \ \text{with constant nondecreasing in $T$.}
\end{align} 

Next, we check that $F(\cdot, u)$ and $G(\cdot,u)$ are in the right spaces and provide a useful estimate using the criticality condition. We state the result for $m=1$ for simplicity.
\begin{lemma}\label{lem:estFG} 
Suppose that Assumption \ref{ass:nonlinear} holds. Then  
for $u\in\X(0,T)\cap C([0,T];\O)$:
\[F(\cdot,u)\in L^{\pf}(0,T,\wk;X_\alpha) \ \ \text{and} \ \ G(\cdot, u) \in L^{\tilde q}(0,T,\wktqtp;X_{\gamma+\tilde \alpha}).\]
Moreover, if $u\in E_{p,\kappa}(0,T)$ with $\|u\|_{C([0,T];\Xtr)}\leq n$ and is $\Opk$ valued, then 
\begin{align} \label{eq: bnd FG}\begin{aligned}
  \|F(\cdot,u)\|_{L^{\pf}(0,T,\wk;X_\alpha)}&\leq  L_{n,T} \big(T^{\frac{1+\kappa}{\pf}}+ T^{\eps}\|u\|_{L^p(0,T,\wk;X_1)}^{\theta_{\varphi}\rho+ \theta_{\beta}}\big)\\
  \|G(\cdot,u)\|_{L^{\tilde q}(0,T,\wktqtp;X_{\gamma+\tilde \alpha})}&\leq L_{n,T} \|b\|_{L^{1/\gamma}(0,T)}\big( T^{\frac{1+\kappa }{p_{\tilde \alpha}}}+ T^{\tilde \eps} \|u\|_{L^p(0,T,\wk;X_1)}^{\theta_{\tilde \varphi}\tilde \rho+ \theta_{\tilde\beta}}\big),
 \end{aligned}
 \end{align} 
where $L_{n,T}$ is nondecreasing in $T$ and $n$ and $\varepsilon, \tilde \varepsilon\geq 0$.   
\end{lemma}
\begin{proof}
We only provide the details for $G$ as the other case is similar. Set $n = \|u\|_{C([0,T];X_{1-\frac{1+\kappa}{p},p})}$. By H\"older's inequality 
\begin{align*}
\Big\|
\|u\|_{X_{\tilde{\varphi},1}}^{\tilde{\rho}}
\|u\|_{X_{\tilde{\beta},1}}
\Big\|_{L^{\ptf}(0,T,\wk)}
&\leq
\|u\|_{L^{\ptf\tilde{\rho}\tilde{r}'}
(0,T,\wk;X_{\tilde{\varphi},1})}^{\tilde{\rho}}
\|u\|_{L^{\ptf\tilde{r}}
(0,T,\wk;X_{\tilde{\beta},1})}
\end{align*}
and the latter is finite by definition of $\X(0,T)$.  Combining the above estimate with \eqref{eq: growth bnd FG} and H\"older's inequality with $\frac1{\tilde q}= \frac1{\ptf}+\gamma$ it follows that 
\begin{align*}
&\|G(\cdot,u)\|_{L^{\tilde q}(0,T,\wktqtp;X_{\gamma+\tilde \alpha})} \leq L_{n,T} \Big\| b(t)(1+\|u\|_{X_{\tilde{\varphi},1}}^{\tilde{\rho}} \|u\|_{X_{\tilde{\beta},1}})  \Big\|_{L^{\tilde q}(0,T,\wktqtp)}
\\ & \leq  L_{n,T} \|b\|_{L^{1/\gamma}(0,T)} \Big\| 1+\|u\|_{X_{\tilde{\varphi},1}}^{\tilde{\rho}} \|u\|_{X_{\tilde{\beta},1}}\Big\|_{L^{p_{\tilde \alpha}}(0,T,w_{\kappa})}
\\ & \leq  L_{n,T} \|b\|_{L^{1/\gamma}(0,T)} \Big(C_{p,\tilde\alpha,\kappa} T^{\frac{1+\kappa }{p_{\tilde \alpha}}} + \|u\|_{L^{\ptf\tilde{\rho}\tilde{r}'}
(0,T,\wk;X_{\tilde{\varphi},1})}^{\tilde{\rho}} \|u\|_{L^{\ptf\tilde{r}}
(0,T,\wk;X_{\tilde{\beta},1})}\Big).
\end{align*}
To obtain \eqref{eq: bnd FG} we apply the tilde-variant of \eqref{eq:frakXinter} and \eqref{eq:frakXinter2}, and redefine $L_{n,T}$ and $\tilde\varepsilon$.  
\end{proof}

In the next lemma, we derive certain Lipschitz estimates which will be needed in the fixed point argument later on. 
\begin{lemma}\label{lem: first lipschitz est} 
Let Assumption \ref{ass:nonlinear} hold and let $n\geq 0$ and $T>0$. Then for all  $u,v\in C([0,T];\O)$  and $w\in L^p(0,T,\wk;X_1)$ with $\|u\|_{C([0,T];\Xtr)},\|v\|_{C([0,T];\Xtr)}\leq n$:  
\begin{align*} 
 &\|A(\cdot,u)w-A(\cdot,v)w\|_{L^{p}(0,T,\wk;X_0)}  \leq C_{n,T}\|u-v\|_{C([0,T];\Xtr)} \|w\|_{L^p(0,T,\wk;X_1)}\\
 &\|B(\cdot,u)w-B(\cdot,v)w\|_{L^{q}(0,T,\wkqp;X_{\gamma})} \leq C_{n,T} \|b\|_{L^{1/\gamma}(0,T)} \|u-v\|_{C([0,T];\Xtr)}\|w\|_{L^p(0,T,\wk;X_1)},
 \end{align*}
with constants $C_{n,T}>0$ (from Assumption \ref{ass:nonlinear}) nondecreasing in $T$. 
 
Moreover, for $u,v\in \X(0,T)\cap C([0,T];\O)$ with $\|u\|_{C([0,T];\Xtr)},\|v\|_{C([0,T];\Xtr)}\leq n$:  
\begin{align*}
&\|F(\cdot,u)-F(\cdot,v)\|_{L^{\pf}(0,T,\wk;X_\alpha)}  \leq L'_{n,T} \Big(T^\delta+ \|u\|_{\X(0,T)}^{{\rho}}+ \|v\|_{\X(0,T)}^{{\rho}}\Big)\|u-v\|_{\X(0,T)},\\
 &\|G(\cdot,u)-G(\cdot,v)\|_{L^{\tq}(0,T,\wktqtp;X_{\gamma+\ta})} \leq \tilde{L}'_{n,T} \|b\|_{L^{1/\gamma}(0,T)} \Big(T^{\tilde\delta}+ \|u\|_{\X(0,T)}^{\tilde{\rho}}+ \|v\|_{\X(0,T)}^{\tilde{\rho}}\Big)\|u-v\|_{\X(0,T)}. 
\end{align*}
with constants $L'_{n,T}, \tilde L'_{n,T}>0$ nondecreasing in $T$, and $\delta =\rho\Big(\varphi-1+\frac{1+\kappa}{p}\Big)>0$,
and similarly for $\tilde \delta>0$. 
\end{lemma}
\begin{proof}

For $B$, \eqref{eq: loc lip cond AB} and H\"older's inequality (recall that $\frac{1}{q}=\frac{1}{p}+\gamma$) give 
\begin{align*} 
\|B(\cdot,u)w-B(\cdot,v)w\|_{L^q(0,T,\wkqp;X_{\gamma})} 
&\leq C_{n,T}\big\|b(\cdot)\|u-v\|_{\Xtr}(\cdot)^{\kappa/p}\|w\|_{X_1} \big\|_{L^{q}(0,T)} \\
&\leq C_{n,T} \|b\|_{L^{1/\gamma}(0,T)}\|u-v\|_{C([0,T];\Xtr)}\|w\|_{L^p(0,T,\wk;X_1)}.
\end{align*}  

For $G$, \eqref{eq: loc lip cond FG} and H\"older's inequality give
\begin{align*} 
&\|G(\cdot,u)-G(\cdot,v)\|_{L^{\tilde q}(0,T,\wktqtp;X_{\gamma+\tilde \alpha})}\\ &\leq L_{n,T} \|b\|_{L^{1/\gamma}(0,T)} \big\|(1+\|u\|_{X_{\tilde{\varphi},1}}^{\tilde{\rho}}+\|v\|_{X_{\tilde{\varphi},1}}^{\tilde{\rho}})\|u-v\|_{X_{\tilde{\beta},1}}\big\|_{L^{p_{\tilde \alpha}}(0,T,\wk)}\\ 
&\leq  L_{n,T} \|b\|_{L^{1/\gamma}(0,T)} \Big(T^{\frac{\kappa+1}{\tilde r' p_{\tilde \alpha}}}+\|u\|_{L^{\tilde \rho p_{\tilde \alpha}\tilde r'}(0,T,\wk;X_{\tilde{\varphi},1})}^{\tilde{\rho}}+\|v\|_{L^{\tilde \rho p_{\tilde \alpha}\tilde r'}(0,T,\wk;X_{\tilde{\varphi},1})}^{\tilde{\rho}}\Big)
\|u-v\|_{L^{p_{\tilde \alpha} \tilde r}(0,T,\wk;X_{\tilde{\beta},1})}\\ 
&\leq  L_{n,T} \|b\|_{L^{1/\gamma}(0,T)} \Big(T^{\frac{\kappa+1}{\tilde r'p_{\tilde \alpha}}}+\|u\|_{\X(0,T)}^{\tilde{\rho}}+ \|v\|_{\X(0,T)}^{\tilde{\rho}}\Big)\|u-v\|_{\X(0,T)}.
\end{align*}  
The estimates for $A$ and $F$ follow analogously,   skipping the first application of H\"older's inequality for both. 
\end{proof}

\subsection{Reference solutions and uniform short-time bounds}
We construct the nonlinear solution near a solution of the equation obtained by freezing $A$ and $B$ at $u_0$. This reference solution depends on the singular coefficient. The key point is that its short-time bounds are uniform when $\|b\|_{L^{1/\gamma}(0,T_0)}\leq K$.

Fix $u_0\in\Opk$ and $T_0>0$ as in Theorem \ref{th: loc well-posedness nonlinear}.
For $v_0\in\Xtr$, let $z_{v_0}\in \MR_+(0,T_0)$ denote the solution of
\begin{equation}\label{eq: reference eq z_v0}
  \begin{cases}
    &u'+(A(\cdot,u_0)+B(\cdot,u_0))u=0, \\
    &u(0)=v_0.
  \end{cases}
\end{equation}
Now fix $\eps_0\in(0,1]$ such that $B_{\Xtr}(u_0,\eps_0)\subset\Opk$. We can find $T_1\in(0,T_0]$ such that 
\begin{equation}\label{eq: def T_1}
\|z_{u_0}-u_0\|_{C([0,T_1];\Xtr)}<\eps_0/3
\end{equation}
since $z_{u_0}(0)=u_0$ and $z_{u_0}\in C([0,T_0];\Xtr)$. 

We would like to choose $T_1$ in a certain uniform way over $B(\cdot,u_0)$ in terms of $b$ as given in \eqref{eq: growth bnd AB}. More precisely, given $K>0$ and $b$ which satisfies
\begin{equation}\label{eq:asm b}
\|b\|_{L^{1/\gamma}(0,T_0)}\leq K,
\end{equation}
we want to choose $T_1$ uniformly with respect to $b$ satisfying \eqref{eq:asm b}. This, and more, is established in the next lemma. 

Throughout the remainder of this section, we will frequently apply the maximal regularity result Theorem \ref{th:maxreg} to the linear pair $(\bar A,\bar B)\ceqq (A(\cdot,u_0),B(\cdot,u_0))$ and with $\bar b\ceqq C_{n_0,T}b$, where $T\in(0,T_0]$ and $C_{n_0,T}$ denotes the constant appearing in Assumption \ref{ass:nonlinear}  with
\[
n_0\ceqq \|u_0\|_{\Xtr}.
\]
We note that the constant $\mathfrak{C}_{T} = \mathfrak{C}_{0,T}$ in Theorem \ref{th:maxreg} can be chosen dependent on $C_{n_0,T}$ and $K$,   uniformly over all $b$ satisfying \eqref{eq:asm b}, since $\mathfrak{C}_{T}$ in Theorem \ref{th:maxreg} is non-decreasing in $\|\overline b\|_{L^{1/\gamma}(0,T)}$. 

\begin{lemma}\label{lem:zu0 unif bnds}
  Let $u_0\in\O\subset \Xtr$ and suppose that Assumption \ref{ass:refoperator} holds and $A(\cdot,u_0)$ satisfies Assumption \ref{ass:Atime-dep} (where $s=0$ is enough). Let  $B$ and $b$ be as in Assumption \ref{ass:nonlinear} and let $b$ satisfy \eqref{eq:asm b}. Let $z_{u_0}$ be the strong $L^p_{\kappa}$-solution to \eqref{eq: reference eq z_v0} on $[0,T_0]$ provided by Theorem \ref{th:maxreg}. 
  Then, for every $\delta>0$, there exists a  $T\in(0,T_0]$ depending only on $\delta, u_0,K,\kappa,p,\mathfrak{C}_{T_0}$, and $C_{n_0,T_0}$, such that  
  \[
  \|z_{u_0}-u_0\|_{C([0,T];\Xtr)}+\|z_{u_0}\|_{L^p(0,T,\wk;X_1)}<\delta.
  \]  
  Consequently, for every $\delta\in (0,\varepsilon_0)$, there also exists a  $T\in(0,T_0]$ depending only on $\delta, u_0,K,\kappa,p,\mathfrak{C}_{T_0}$, $C_{n_0+1,T_0}$, $L_{n_0+1,T_0}$, the parameters in \eqref{eq: subcriticalF}--\eqref{eq: subcriticalG}, and the norm of the embedding in \eqref{eq:EpkappaXemb},  such that  
  \[
  \|z_{u_0}\|_{\X(0,T)}+\|F(\cdot,z_{u_0})\|_{L^{\pf}(0,T,\wk;X_\alpha)}+\|G(\cdot,z_{u_0})\|_{L^{\tilde q}(0,T,\wktqtp;X_{\gamma+\tilde \alpha})}<\delta.
  \]
\end{lemma}
\begin{proof}
Using density, fix any $\xi \in X_1$ such that $\|\xi -u_0\|_{\Xtr}< \delta/(6\mathfrak{C}_{T_0})$. 
Note that $\xi$ depends only on $u_0$, $\delta$ and $\mathfrak{C}_{T_0}$. 
Moreover, $z_{u_0}-\xi$ is a strong $L^p_\kappa$-solution to
\[
\begin{cases}
  &w'+(A(\cdot,u_0)+B(\cdot,u_0))w=-(A(\cdot,u_0)+B(\cdot,u_0))\xi, \\
  &w(0)=u_0-\xi,
\end{cases}
\]
thus Theorem \ref{th:maxreg}, the growth bounds in \eqref{eq: growth bnd AB}, and H\"older's inequality for the $B$ term give for all $T\in(0,T_0]$:
\begin{align*}
\|z_{u_0}- \xi\|_{E_{p,\kappa}(0,T)}
&\leq \mathfrak{C}_{T_0}\Big(\|u_0-\xi\|_{\Xtr}+\|A(\cdot,u_0)\xi\|_{L^p(0,T,\wk;X_0)}+\|B(\cdot,u_0)\xi\|_{L^q(0,T,\wkqp;X_\gamma)}\Big)\\
&\leq \delta/6+\mathfrak{C}_{T_0}C_{n_0,T_0} (1+K)\|\xi\|_{L^p(0,T,\wk;X_1)}.
\end{align*}
We have
\[
\|\xi\|_{L^p(0,T,\wk;X_1)}=\Big(\frac{T^{\kappa+1}}{\kappa+1}\Big)^{1/p}\|\xi\|_{X_1},
\]
thus we can pick a $T \in(0,T_0]$ such that 
\[
\|\xi\|_{L^p(0,T,\wk;X_1)}\leq \frac{\delta}{6}\big((\mathfrak{C}_{T_0}C_{n_0,T_0} (1+K))^{-1}\wedge 1\big).
\]
Note that $T$ depends only on $\delta,\mathfrak{C}_{T_0},C_{n_0,T_0}, K,\kappa, p,$ and $\xi$ (with $\xi$ depending only on $u_0$, $\delta$ and $\mathfrak{C}_{T_0}$). 
Now, 
\[
\|z_{u_0}-u_0\|_{C([0,T];\Xtr)}\leq \|z_{u_0}-\xi\|_{E_{p,\kappa}(0,T)}+\|\xi-u_0\|_{\Xtr}<  2\delta/6 +\delta/6=\delta/2 
\]
and
\[
\|z_{u_0}\|_{L^p(0,T,\wk;X_1)}\leq \|z_{u_0}-\xi\|_{E_{p,\kappa}(0,T)}+\|\xi\|_{L^p(0,T,\wk;X_1)}\leq 2\delta/6+\delta/6=\delta/2,
\]
proving the first claimed estimate. 

The final claim follows by combining the already established estimate with Lemmas \ref{lem:interpolationest} and  \ref{lem:estFG}. 
Indeed, for any $\theta\in (0,1)$ one has
\begin{align*}
&\|z_{u_0}\|_{L^p(0,T,\wk;X_1)}^{\theta}\|z_{u_0}\|_{C([0,T];\Xtr)}^{1-\theta}\\
&\leq \|z_{u_0}\|_{L^p(0,T,\wk;X_1)}^{\theta}\big(\|z_{u_0}-u_0\|_{C([0,T];\Xtr)}+\|u_0\|_{\Xtr}\big)^{1-\theta}
\end{align*}
Note that $\|z_{u_0}\|_{\X(0,T)}$ is bounded by a linear combination of four of the above terms by \eqref{eq:frakXinter} and \eqref{eq:frakXinter2} and their tilde-variants. Combining this with the first part of the proof and redefining $T$ (now depending additionally on $\theta$ which depends on $\beta, \varphi, \tilde \beta, \tilde \varphi, p, \kappa$) we obtain the required bound for $\|z_{u_0}\|_{\X(0,T)}$. 

To prove the required bounds for $\|F(\cdot,z_{u_0})\|_{L^{\pf}(0,T,\wk;X_\alpha)}$ and $\|G(\cdot,z_{u_0})\|_{L^{\tilde q}(0,T,\wktqtp;X_{\gamma+\tilde \alpha})}$ one can combine \eqref{eq: bnd FG} with the above bound for $\|z_{u_0}\|_{L^p(0,T,\wk;X_1)}$ and redefine $T$ once more. 
\end{proof}

By Theorem \ref{th:maxreg}, and recalling the notation in \eqref{eq:def Epkappa} and \eqref{eq:MRLpCC}, we have 
\begin{equation}\label{eq: energy est z_v0}
  \|z_{v_0}\|_{E_{p,\kappa}(0,T_1)}\leq \mathfrak{C}_{T_0}\|v_0\|_{\Xtr}.
\end{equation}

For $r\in [0,\infty)$, $\varepsilon>0$, $v_0\in B_{\Xtr}(u_0,\eps)$ and $T\in(0,T_0]$, define 
\begin{equation}\label{eq:def Z_rT}
  Z_{r,T}(v_0)\ceqq\{v\in E_{p,\kappa}(0,T) : v(0)=v_0, \|v-z_{u_0}\|_{E_{p,\kappa}(0,T)}\leq r\}.
\end{equation}
Note that $Z_{r,T}(v_0)$ is a closed subset of $E_{p,\kappa}(0,T)$, hence complete. Note that $\varepsilon<r/\mathfrak C_{T_0}$ is used to ensure that $Z_{r,T}(v_0)$ is nonempty.  
To prove the local well-posedness of Theorem \ref{th: loc well-posedness nonlinear}, the strategy will be to apply the Banach fixed-point theorem to  $\Psi_{v_0}\col Z_{r,T}(v_0)\to Z_{r,T}(v_0)$, where $\Psi_{v_0}(v)$ will be  defined as the unique strong $L^p_{\kappa}$-solution $u$ on $[0,T]$ to 
\begin{equation}\label{eq: def Psi_v0}
  \begin{cases}
    &u'+(A(\cdot,u_0)+B(\cdot,u_0))u=(A(\cdot,u_0)-A(\cdot,v)+B(\cdot,u_0)-B(\cdot,v))v+F(\cdot,v)+G(\cdot,v)+f, \\
    &u(0)=v_0.
  \end{cases}
\end{equation}
It will be shown that for sufficiently small $r$ and $T$, and $v_0$ close enough to $u_0$, the map $\Psi_{v_0}$ is well-defined and strictly contractive. 
As a first step for well-definedness, note that $v\in Z_{r,T}(v_0)$ needs to be $\Opk$-valued to have  $A(\cdot,v)$, $B(\cdot,v)$, $F(\cdot,v)$ and $G(\cdot,v)$ in \eqref{eq: def Psi_v0} defined (see Assumption \ref{ass:nonlinear}). 
This issue is addressed by the following lemma, which follows as in  \cite[Lem.\ 18.2.9]{HNVWvolume3} using \eqref{eq: energy est z_v0}.

\begin{lemma}\label{lem:eps T_1}
Let $u_0,\eps_0,T_1$ be as above. Suppose that
Assumption \ref{ass:refoperator} holds and that
$A(\cdot,u_0)$ satisfies Assumption \ref{ass:Atime-dep},
where only $s=0$ is required.
Let $B,b$ be as in Assumption \ref{ass:nonlinear}, with
\eqref{eq:asm b} satisfied, and let $\mathfrak C_{T_1}\geq1$
be the corresponding maximal regularity constant.
Set
\[
r_1:=\eps_0/3,
\qquad
\eps_1:=(6\mathfrak C_{T_1})^{-1}.
\]
Then, for all $r\in(0,r_1]$, $\eps\in(0,\eps_1]$,
$T\in(0,T_1]$, $v_0\in B_{\Xtr}(u_0,\eps)$, and
$v\in Z_{r,T}(v_0)$, one has
\[
\|v-u_0\|_{C([0,T];\Xtr)}<\eps_0.
\]
In particular, $v(t)\in\Opk$ for every $t\in[0,T]$.
Moreover, $Z_{r,T}(v_0)$ is nonempty whenever
$\mathfrak C_{T_1}\eps\leq r$.
\end{lemma}

\begin{proof}
By \eqref{eq:def Z_rT} and \eqref{eq: def T_1},
\[
\begin{aligned}
\|v-u_0\|_{C([0,T];\Xtr)}
&\leq \|v-z_{u_0}\|_{C([0,T];\Xtr)}
     +\|z_{u_0}-u_0\|_{C([0,T];\Xtr)}\\
&<r+\eps_0/3
\leq2\eps_0/3<\eps_0.
\end{aligned}
\]
Since $B_{\Xtr}(u_0,\eps_0)\subset\Opk$, this proves
the first assertion.

If $\mathfrak C_{T_1}\eps\leq r$, linearity and
Theorem \ref{th:maxreg} give
\[
\|z_{v_0}-z_{u_0}\|_{E_{p,\kappa}(0,T)}
\leq\mathfrak C_{T_1}\|v_0-u_0\|_{\Xtr}
<\mathfrak C_{T_1}\eps\leq r.
\]
Thus $z_{v_0}\in Z_{r,T}(v_0)$.
\end{proof}

The next lemma provides useful growth bounds for the nonlinearities in \eqref{eq: def Psi_v0} and is analogous to \cite[Lem.\ 18.2.10]{HNVWvolume3}. Here, and in the remainder of this section, we let 
\begin{align}\label{eq: def n Gamma}\begin{split}
 n &\ceqq \eps_0+\|u_0\|_{\Xtr},\\
 \Gamma(T) &\ceqq \|z_{u_0}-u_0\|_{C([0,T];\Xtr)}+\|z_{u_0}\|_{L^p(0,T,\wk;X_1)}+\|z_{u_0}\|_{\X(0,T)}\\
  &\qquad+\|F(\cdot,z_{u_0})\|_{L^{\pf}(0,T,\wk;X_\alpha)}+\|G(\cdot,z_{u_0})\|_{L^{\tilde q}(0,T,\wktqtp;X_{\gamma+\tilde \alpha})}.
\end{split}
\end{align}
We observe that Lemma \ref{lem:zu0 unif bnds} in particular yields $\lim_{T\downarrow 0}\Gamma(T)=0$ uniformly in $b$ satisfying \eqref{eq:asm b}. 

The next estimate separates the error caused by freezing the
operators from the nonlinear terms. Both are controlled by the
radius of the fixed-point set and the short-time size of the
reference solution.
\begin{lemma}\label{lem: growth nonlinearities Psi_v0}
Let $u_0\in \Opk$ and let Assumption \ref{ass:nonlinear} hold with $b$ satisfying \eqref{eq:asm b}. Define $L_+(0,T)$ as in \eqref{eq:def L+}. 
For $\eps_1$ and $r_1$ from Lemma \ref{lem:eps T_1},  the following estimates hold for all  ${T}\in(0,T_1]$, $\eps\in(0,\eps_1]$, $r\in(0,r_1]$, $v_0\in B_{\Xtr}(u_0,\eps)$ and $v\in Z_{r,{T}}(v_0)$:
\begin{align*} 
\| (A(\cdot,u_0)-A(\cdot,v)+B(\cdot,u_0)-B(\cdot,v))v\|_{L_+(0,T)}&\leq C_{n,T_1}(1+K)(\Gamma(T)+r)^2,\\
\|F(\cdot,v)+G(\cdot,v)\|_{L_+(0,T)}&\leq \Gamma(T)+\hat L_{n,T_1}(1+K)\mu(T,r)r, 
\end{align*}
where $\hat L_{n,T_1}$ is a constant depending only on $n,T_1$, and the norm of the embedding in \eqref{eq:EpkappaXemb}, and 
\begin{equation}\label{eq: def mu}
\mu(T,r)\ceqq T^{\delta}+T^{\tilde\delta}+\big(r^{\rho}+r^{\tilde\rho}+\Gamma(T)^{\rho}+\Gamma(T)^{\tilde\rho}\big)
\end{equation}
  with $\delta,\tilde\delta>0$. 
\end{lemma}
\begin{proof}
By Lemma \ref{lem:eps T_1},
\begin{equation}\label{eq: v estimate}
\|v\|_{C([0,{T}];\Xtr)}\leq \|v-u_0\|_{C([0,T];\Xtr)}+\|u_0\|_{\Xtr}\leq \eps_0+ \|u_0\|_{\Xtr}= n.
\end{equation}
Thus Lemma \ref{lem: first lipschitz est} and triangle inequalities yield 
\begin{align*}
&\|(A(\cdot,u_0)-A(\cdot,v))v\|_{L^{p}(0,{T},\wk;X_0)}\\ &\leq C_{n,T_1}\big(\|u_0-z_{u_0}\|_{C([0,{T}];\Xtr)}+\|z_{u_0}-v\|_{C([0,{T}];\Xtr)}\big)\\
 &\qquad\qquad\,\cdot\big(\|v-z_{u_0}\|_{L^{p}(0,{T},\wk;X_1)}+\|z_{u_0}\|_{L^{p}(0,{T},\wk;X_1)}\big)\\
&\leq C_{n,T_1}(\Gamma({T})+r)^2.  
\end{align*}
The estimate for $B$ is similar. Let us turn to $F$ (again $G$ is similar). By \eqref{eq: def T_1},
\begin{align}\label{eq: z_u_0 estimate}
\begin{split}
 \|z_{u_0}\|_{C([0,{T}];\Xtr)}&\leq \|z_{u_0}-u_0\|_{C([0,T_1];\Xtr)}+\|u_0\|_{\Xtr}\\
&<\eps_0/3+\|u_0\|_{\Xtr}<n.
\end{split}
\end{align}
Let $C_{F,u_0} = \|F(\cdot,z_{u_0})\|_{L^{\pf}(0,{T},\wk;X_\alpha)}$. Now we use Lemma \ref{lem: first lipschitz est} (with \eqref{eq: v estimate} and \eqref{eq: z_u_0 estimate}), a triangle inequality and \eqref{eq:EpkappaXemb}, to obtain
\begin{align*}
 & \|F(\cdot,v)\|_{L^{\pf}(0,{T},\wk;X_\alpha)}\leq \|F(\cdot,v)-F(\cdot,z_{u_0})\|_{L^{\pf}(0,{T},\wk;X_\alpha)}+C_{F,u_0}\\
&\leq L'_{n,T} \Big(T^{\delta}+ \|v\|_{\X(0,T)}^{{\rho}}+ \|z_{u_0}\|_{\X(0,T)}^{{\rho}}\Big)\|v-z_{u_0}\|_{\X(0,T)}+C_{F,u_0}\\
&\leq L'_{n,T_1} \Big(T^{\delta}+ (1\vee2^{\rho-1})\|v-z_{u_0}\|_{\X(0,T)}^{{\rho}}+ ((1\vee2^{\rho-1})+1)\|z_{u_0}\|_{\X(0,T)}^{{\rho}}\Big)c_{T_1}r + C_{F,u_0}\\
&\leq L'_{n,T_1}c_{T_1} \Big(T^{\delta}+ (1\vee2^{\rho-1})(c_{T_1}r)^{{\rho}}+ ((1\vee2^{\rho-1})+1)\|z_{u_0}\|_{\X(0,T)}^{{\rho}} \Big)r + C_{F,u_0}.
\end{align*}
The required result follows by combining the estimates using \eqref{eq: def n Gamma}. 
\end{proof}

We next estimate differences of the frozen right-hand sides. These bounds will give contraction on a single fixed-point set and Lipschitz dependence on the initial value.

\begin{lemma}\label{lem: lipschitz estimates nonlinearities Psi_v0}
Let $u_0\in \Opk$ and let Assumption \ref{ass:nonlinear} hold with $b$ satisfying \eqref{eq:asm b}.  
For $\eps_1$ and $r_1$ from Lemma \ref{lem:eps T_1},  the following estimates hold for any ${T}\in(0,T_1]$, $\eps\in(0,\eps_1]$, $r\in(0,r_1]$, $v_0, w_0\in B_{\Xtr}(u_0,\eps)$, $v\in Z_{r,{T}}(v_0)$, $w\in Z_{r,{T}}(w_0)$ and $u\in E_{p,\kappa}(0,T)$:
\begin{align*}
&\|(A(\cdot,v)-A(\cdot,w))v\|_{L^{p}(0,{T},\wk;X_0)}+\|(B(\cdot,v)-B(\cdot,w))v\|_{L^q(0,{T},\wkqp;X_{\gamma})} \\
&\qquad\qquad\qquad \leq C_{n,T_1}(1+K)(r+\Gamma(T))\|v-w\|_{E_{p,\kappa}(0,T)},\\[.25em] &\|(A(\cdot,u_0)-A(\cdot,w))u\|_{L^{p}(0,{T},\wk;X_0)}+\|(B(\cdot,u_0)-B(\cdot,w))u\|_{L^q(0,{T},\wkqp;X_{\gamma})} \\
&\qquad\qquad\qquad \leq C_{n,T_1}(1+K)(r+\Gamma(T))\|u\|_{E_{p,\kappa}(0,T)},\\[.25em]
&\|F(\cdot,v)-F(\cdot,w)\|_{L^{\pf}(0,{T},\wk;X_\alpha)}+\|G(\cdot,v)-G(\cdot,w)\|_{L^{\tilde q}(0,{T},\wktqtp;X_{\gamma+\tilde \alpha})}
\\
&\qquad\qquad\qquad \leq \breve{L}_{n,T_1}(1+K)\mu({T},r)\|v-w\|_{E_{p,\kappa}(0,T)},
\end{align*}
where $\breve{L}_{n,T_1}$ is a constant depending only on $n,T_1,$   the parameters in \eqref{eq: subcriticalF}--\eqref{eq: subcriticalG}, and the norm of the embedding in \eqref{eq:EpkappaXemb}, and $\mu(T,r)$ is defined by \eqref{eq: def mu}. 
\end{lemma}
\begin{proof}
Fix $n\ceqq \|u_0\|_{\Xtr}+\eps_0$ and note that $\|v\|_{C([0,T];\Xtr)}, \|w\|_{C([0,T];\Xtr)}\leq n$ due to Lemma \ref{lem:eps T_1}. Therefore, Lemma \ref{lem: first lipschitz est} and \eqref{eq: MR into Lp cont weighted cont} give  
\begin{align*}
  \|&(A(\cdot,v)-A(\cdot,w))v\|_{L^{p}(0,{T},\wk;X_0)}+\|(B(\cdot,v)-B(\cdot,w))v\|_{L^q(0,{T},\wkqp;X_{\gamma})} \\
  &\leq  C_{n,T_1}(1+K)\|v-w\|_{C([0,T];\Xtr)}\|v\|_{L^p(0,T,\wk;X_1)}\\
  &\leq C_{n,T_1}(1+K) \|v-w\|_{E_{p,\kappa}(0,T)}(\|v-z_{u_0}\|_{E_{p,\kappa}(0,T)}+\|z_{u_0}\|_{L^p(0,T,\wk;X_1)})\\
  &\leq C_{n,T_1}(1+K) \|v-w\|_{E_{p,\kappa}(0,T)}(r+\|z_{u_0}\|_{L^p(0,T,\wk;X_1)})
\end{align*}
and similarly, 
\begin{align*}
  &\|(A(\cdot,u_0)-A(\cdot,w))u\|_{L^{p}(0,{T},\wk;X_0)}+\|(B(\cdot,u_0)-B(\cdot,w))u\|_{L^q(0,{T},\wkqp;X_{\gamma})} \\
  &\leq C_{n,T_1}(1+K) (\|u_0-z_{u_0}\|_{C([0,T];\Xtr)}+ \|z_{u_0}-w\|_{E_{p,\kappa}(0,T)})\|u\|_{E_{p,\kappa}(0,T)}\\
  &\leq C_{n,T_1}(1+K) (\|u_0-z_{u_0}\|_{C([0,T];\Xtr)}+r)\|u\|_{E_{p,\kappa}(0,T)}.
\end{align*}
The final estimates prove the claim, recalling the definition of $\Gamma$ (see \eqref{eq: def n Gamma}). 

Moreover, using Lemma \ref{lem: first lipschitz est} and \eqref{eq:EpkappaXemb}, we find
\begin{align*}
\|F(\cdot,v)-F(\cdot,w)\|_{L^{\pf}(0,{T},\wk;X_\alpha)}&\leq L'_{n,T_1}
\Big( T^{\delta}+\|v\|_{\X(0,T)}^{{\rho}}+ \|w\|_{\X(0,T)}^{{\rho}}\Big)c_{T_1}\|v-w\|_{E_{p,\kappa}(0,T)},\\
\|G(\cdot,v)-G(\cdot,w)\|_{L^{\tilde q}(0,{T},\wktqtp;X_{\gamma+\tilde \alpha})}&\leq  \tilde{L}'_{n,T_1}K 
\Big( T^{\tilde\delta}+ \|v\|_{\X(0,T)}^{\tilde{\rho}}+ \|w\|_{\X(0,T)}^{\tilde{\rho}}\Big)c_{T_1}\|v-w\|_{E_{p,\kappa}(0,T)}.
\end{align*}
Using \eqref{eq:EpkappaXemb} we can estimate 
$$
\|v\|_{\X(0,T)}\leq c_{T_1} \|v-z_{u_0}\|_{E_{p,\kappa}(0,T)}+\|z_{u_0}\|_{\X(0,T)}\leq c_{T_1}r+\Gamma(T)
$$  
and similarly for $w$. Combining the estimates above with the elementary bound $|x+y|^\rho\lesssim_\rho |x|^\rho+|y|^\rho$, we obtain the claimed estimate.
\end{proof} 

\subsection{Proof of local well-posedness}

We will now prove Theorem \ref{th: loc well-posedness nonlinear}. For this we combine the uniform reference-solution bounds with a contraction argument. The proof has three steps: construction of a fixed point, uniqueness in the full space $E_{p,\kappa}$, and the stronger maximal regularity estimates. All smallness choices are made with the same structural bounds and forcing profile.

\begin{proof}[Proof of Theorem \ref{th: loc well-posedness nonlinear}]
Fix $T_0,K>0$. Throughout the proof, $A,F,u_0$, the parameters, the structural constants, and the function $T\mapsto C_{\rm inhom}(0,T)$ are fixed.
We consider all $(B,G,b,f)$ satisfying the assumptions with
$\|b\|_{L^{1/\gamma}(0,T_0)}\leq K$ and the same $C_{\rm inhom}$. By \eqref{eq:condfinhom}, for
$0<T\leq T_0$,
\[
\|f\|_{L_+(0,T)}
\leq C_{\rm inhom}(0,T)
     \bigl(1+\|b\|_{L^{1/\gamma}(0,T)}\bigr)
\leq (1+K)C_{\rm inhom}(0,T).
\]
In particular, the latter tends to zero uniformly over the above class as $T\downarrow0$.

As mentioned before, the proof consists of three steps. First we use a fixed-point argument in the set $Z_{r,T}(v_0)$ to build a strong $E_{p,\kappa}$-solution. After that we prove uniqueness among all strong $E_{p,\kappa}$-solutions with initial data $v_0$. Finally, we obtain the stronger regularity estimates and establish the stated uniformity in $b$.

{\em Step 1 (Fixed-point argument):} Let  $T_1,\eps_1,r_1>0$ be as in Lemma \ref{lem:eps T_1} and let ${T}\in(0,T_1]$, $\eps\in(0,\eps_1]$, $r\in(0,r_1]$. Let $v_0 \in B_{\Xtr}(u_0,\varepsilon)$ and define $\Psi_{v_0}\colon Z_{r,T}(v_0)\to E_{p,\kappa}(0,T)$ by $\Psi_{v_0}(v)\coloneqq u$, where $u$ is the unique strong $E_{p,\kappa}$-solution to \eqref{eq: def Psi_v0} given by Theorem \ref{th:maxreg} and Lemma \ref{lem: growth nonlinearities Psi_v0}. 

Note that $u\in Z_{r,T}(v_0)$ solves \eqref{eq:parabolic_nonlinear} if and only if $\Psi_{v_0}(u)=u$. Recall that $Z_{r,T}(v_0)$ defined by \eqref{eq:def Z_rT} is closed in $E_{p,\kappa}(0,T)$, hence complete. It is also nonempty if $\mathfrak C_{T_1}\eps\leq r$ due to Lemma \ref{lem:eps T_1}. We impose this restriction on $\eps$ below.   

We show that for ${T},\eps,r$ small enough, the mapping $\Psi_{v_0}$ maps $Z_{r,{T}}(v_0)$ to itself and is contractive. The Banach fixed-point theorem then gives existence of a unique fixed point in $Z_{r,{T}}(v_0)$, hence existence of a solution to \eqref{eq:parabolic_nonlinear}. We will extend the uniqueness within $Z_{r,{T}}(v_0)$ to uniqueness in $E_{p,\kappa}(0,T)$. 

Let $v\in Z_{r,{T}}(v_0)$ and let $u\coloneqq \Psi_{v_0}(v)$. Let $z_{u_0}$ be defined as in \eqref{eq: reference eq z_v0} and define
\begin{equation}\label{eq: def f_v}
  f_v\ceqq (A(\cdot,u_0)-A(\cdot,v)+B(\cdot,u_0)-B(\cdot,v))v+F(\cdot,v)+G(\cdot,v)+f. 
\end{equation}
Note that this is the right-hand side of the equation \eqref{eq: def Psi_v0} for $\Psi_{v_0}(v)$. 
Lemma \ref{lem: growth nonlinearities Psi_v0} yields that  $f_v\in L_+(0,T)$. Moreover,  $y:=u-z_{u_0}$ solves
\[y'+(A(\cdot,u_0)+B(\cdot,u_0))y=f_v,\]
with initial value $y(0)=v_0 - u_0$ and $A(\cdot,u_0)$ satisfies Assumption \ref{ass:Atime-dep} with $s=0$. 

Therefore, Theorem \ref{th:maxreg}  and  Lemma \ref{lem: growth nonlinearities Psi_v0} give
 \begin{align}\label{eq:uz0MRplus}
 \begin{aligned}
\|u-z_{u_0}\|_{\MR_+(0,T)}
+\|u-z_{u_0}\|_{E_{p,\kappa}(0,T)} 
&\leq \mathfrak C_{T_1}\Big(
 \eps+C_{n,T_1}(1+K)(\Gamma(T)+r)^2+\Gamma(T)\\
&
 +\hat L_{n,T_1}(1+K)\mu(T,r)r
 +(1+K)C_{\rm inhom}(0,T)\Big).
 \end{aligned}
 \end{align}
 Here $\Gamma(T)\to0$ uniformly over the admissible coefficients by Lemma \ref{lem:zu0 unif bnds}, and
$\mu(T,r)\to0$ uniformly as $T,r\downarrow0$ by \eqref{eq: def mu}. Moreover, $C_{\rm inhom}(0,T)\to0$ as $T\downarrow0$. Thus all smallness conditions below can be imposed uniformly over the class of $(B,G,b,f)$ we consider.

First choose $r_2\in(0,r_1]$ sufficiently small. 

Then, for each $r\in(0,r_2]$, choose $T_2(r)\in(0,T_1]$ and
\[
0<\eps_2(r)\leq\eps_1\wedge\frac{r}{4\mathfrak C_{T_1}}
\]
sufficiently small that
\[
\mathfrak C_{T_1}(1+K)C_{\rm inhom}(0,T_2(r))\leq r/4
\]
and the right-hand side of the preceding estimate is at most $r$
whenever $T\leq T_2(r)$ and $\eps\leq\eps_2(r)$. Thus $\Psi_{v_0}(v)=u\in Z_{r,T}(v_0)$.
In particular, for all such $r,T,\eps$ and all $v_0\in B_{\Xtr}(u_0,\eps)$, $\Psi_{v_0}$ maps the nonempty complete set $Z_{r,T}(v_0)$ to itself, and we have for $u=\Psi_{v_0}(v)$:
\begin{align}\label{eq:loc energy}
\|u\|_{E_{p,\kappa}(0,T)}\leq \|u-z_{u_0}\|_{E_{p,\kappa}(0,T)}+\|z_{u_0}\|_{E_{p,\kappa}(0,T)}
&\leq r_1+\mathfrak{C}_{T_1}\|u_0\|_{\Xtr}\notag\\
&<1+\mathfrak{C}_{T_1}\|u_0\|_{\Xtr},
\end{align} 
recalling that $r_1=\eps_0/3$ in Lemma \ref{lem:eps T_1} and   $\eps_0\in(0,1]$. 
By Lemma \ref{lem:zu0 unif bnds}, the smallness of $\Gamma(T)$ is uniform over $b$ satisfying \eqref{eq:asm b}. Thus $r_2,T_2(r),\eps_2(r)$ can be chosen uniformly over this class.

Next, we show that there exists $r_3\in(0,r_2]$ and  $\tilde{T}_3>0$ 
such that for all  $r\in(0,r_3]$,   $ {T}\in(0,T_3(r)]$ and $\eps\in(0,\eps_2(r)]$, with $T_3(r)\ceqq T_2(r)\wedge \tilde{T}_3$,   the map $\Psi_{v_0}\colon Z_{r,{T}}(v_0)\to Z_{r,{T}}(v_0)$ is contractive for all $v_0\in B_{\Xtr}(u_0,\eps)$. Simultaneously, we will prove continuous dependence on the initial value $v_0$.
Let $v_0,w_0\in B_{\Xtr}(u_0,\eps)$, $v\in Z_{r,{T}}(v_0)$, $w\in Z_{r,{T}}(w_0)$ and note that $u\coloneqq \Psi_{v_0}(v)-\Psi_{w_0}(w)$ is a strong $E_{p,\kappa}$-solution to 
\begin{equation*}
  \begin{cases}
    &u'+(A(\cdot,u_0)+B(\cdot,u_0))u=f_v-f_w\quad \text{on } [0,{T}],\\
    &u(0)=v_0-w_0,
  \end{cases}
\end{equation*}
where $f_v$ and $f_w$ are defined as in \eqref{eq: def f_v}. 
Theorem \ref{th:maxreg} yields
\[
\|\Psi_{v_0}(v) -\Psi_{w_0}(w)\|_{E_{p,\kappa}(0,T)} =\|u\|_{E_{p,\kappa}(0,T)}\leq  \mathfrak{C}_{T_1}(\|v_0-w_0\|_{\Xtr}+\|f_v-f_w\|_{L_+(0,{T})}).
\]
Note that 
\begin{align*}
f_v-f_w= & -(A(\cdot,v)-A(\cdot,w)+B(\cdot,v)-B(\cdot,w))v\\
&+ (A(\cdot,u_0)-A(\cdot,w)+B(\cdot,u_0)-B(\cdot,w))(v-w) \\
& +F(\cdot,v)-F(\cdot,w)+G(\cdot,v)-G(\cdot,w).
\end{align*}  
Hence, applying Lemma \ref{lem: lipschitz estimates nonlinearities Psi_v0}, 
we obtain 
\begin{align*}
&\|\Psi_{v_0}(v)-\Psi_{w_0}(w)\|_{E_{p,\kappa}(0,T)} \\
&\leq  \mathfrak{C}_{T_1}\Big(\|v_0-w_0\|_{\Xtr}+(1+K)\big( 2C_{n,T_1}(r+\Gamma(T))+\breve{L}_{n,T_1} \mu({T},r)\big)\|v-w\|_{E_{p,\kappa}(0,T)}\Big)
\end{align*}
with $\Gamma(T),\mu(T,r)\downarrow 0$ as ${T},r\downarrow 0$. 
Therefore, for all small enough  $r$ and $T$ (in the sense claimed above):
\begin{equation}\label{eq: Psi contraction}
\|\Psi_{v_0}(v)-\Psi_{w_0}(w)\|_{E_{p,\kappa}(0,T)}\leq \mathfrak{C}_{T_1}\|v_0-w_0\|_{\Xtr}+\frac{1}{2}\|v-w\|_{E_{p,\kappa}(0,T)}.
\end{equation}
The contraction threshold $\tilde T_3$ can be chosen uniformly over the class of coefficients we consider.  Since $T_3(r)=T_2(r)\wedge\tilde T_3$, the same holds for $T_3(r)$ over the coefficients $(B,G,b,f)$, with $C_{\rm inhom}(0,\cdot)$ and the other data fixed.
Application to $w_0=v_0$ shows that $\Psi_{v_0}\colon Z_{r,{T}}(v_0)\to Z_{r,{T}}(v_0)$ is a strict contraction. A unique fixed point is thus guaranteed by the Banach fixed-point theorem. 
Now let $u_{v_0}\in Z_{r,{T}}(v_0)$ and $u_{w_0}\in Z_{r,{T}}(w_0)$ be fixed points of $\Psi_{v_0}$ and $\Psi_{w_0}$, respectively. Then \eqref{eq: Psi contraction} gives 
\[
\|u_{v_0}-u_{w_0}\|_{E_{p,\kappa}(0,T)}=\|\Psi_{v_0}(u_{v_0})-\Psi_{w_0}(u_{w_0})\|_{E_{p,\kappa}(0,T)}\leq \mathfrak{C}_{T_1}\|v_0-w_0\|_{\Xtr}+\frac{1}{2}\|u_{v_0}-u_{w_0}\|_{E_{p,\kappa}(0,T)}. 
\] 
Hence, 
\begin{equation}\label{eq: ct dependence inside proof}
\begin{aligned}
  \|u_{v_0}-u_{w_0}\|_{E_{p,\kappa}(0,T)}&\leq 2\mathfrak{C}_{T_1}\|v_0-w_0\|_{\Xtr} \leq 2\mathfrak{C}_{T_0}\|v_0-w_0\|_{\Xtr}.
\end{aligned}
\end{equation}

{\em Step 2 (Uniqueness):} 
Next, we show that uniqueness of strong $L^p_\kappa$-solutions not only holds within $Z_{r,{T}}(v_0)$ but also within the larger space $E_{p,\kappa}(0,T)$, and similarly for subintervals. To achieve this, it is necessary to decrease $\eps$ and $T$ even further. 
Let $r\in (0,r_3]$ be fixed but arbitrary. By what we already have shown, for any $v_0\in B_{\Xtr}(u_0,\eps_2(r))$, and $T\in(0,T_3(r)]$,  there exists a   strong $L^p_{\kappa}$-solution $u_{v_0}$ to \eqref{eq:parabolic_nonlinear} on $[0,T]$ and uniqueness holds amongst strong $L^p_{\kappa}$-solutions lying in $Z_{r,T}(v_0)$. 

Define
$$
\eps_4(r)\ceqq \eps_2(r)\wedge \frac{r}{8\mathfrak{C}_{T_1}}, 
$$
and  let ${T}_4(r)\in(0,T_3(r)]$ be sufficiently small 
so that 
\[
\|u_{u_0}-z_{u_0}\|_{E_{p,\kappa}(0,{T}_4(r))}< r/2. \]
To justify the uniform choice of $T_4(r)$, let
$0<T\leq T_3(r)$. Both $u_{u_0}$ and $z_{u_0}$
belong to $Z_{r,T}(u_0)$. Since $u_{u_0}$ is a fixed
point, \eqref{eq: Psi contraction} gives
\begin{align*}
\|u_{u_0}-z_{u_0}\|_{E_{p,\kappa}(0,T)}
&\leq \tfrac12
 \|u_{u_0}-z_{u_0}\|_{E_{p,\kappa}(0,T)}
 +\|\Psi_{u_0}(z_{u_0})-z_{u_0}\|_{E_{p,\kappa}(0,T)}.
\end{align*}
The last difference has zero initial value and
right-hand side $f_{z_{u_0}}$. Hence, by
Theorem \ref{th:maxreg}, the definition of $\Gamma$,
and \eqref{eq:condfinhom},
\begin{align*}
\|u_{u_0}-z_{u_0}\|_{E_{p,\kappa}(0,T)}
&\leq 2\mathfrak C_{T_1}\|f_{z_{u_0}}\|_{L_+(0,T)}\\
&\leq 2\mathfrak C_{T_1}\Big(
 C_{n,T_1}(1+K)\Gamma(T)^2+\Gamma(T)
 +(1+K)C_{\rm inhom}(0,T)\Big).
\end{align*}
The right-hand side tends to zero uniformly over the
admissible $(B,G,b,f)$. We can therefore choose
$T_4(r)\in(0,T_3(r)]$ uniformly so that the preceding bound is less
than $r/2$.

For any $v_0\in B_{\Xtr}(u_0,\eps_4(r))$, we have $u_{v_0}\in Z_{r,T_4(r)}(v_0)$. Indeed, by \eqref{eq: ct dependence inside proof}:
\begin{align}\label{eq: in ZrT}
\begin{split}
\|u_{v_0}-z_{u_0}\|_{E_{p,\kappa}(0,{T}_4(r))}
&\leq\|u_{v_0}-u_{u_0}\|_{E_{p,\kappa}(0,{T}_4(r))}+\|u_{u_0}-z_{u_0}\|_{E_{p,\kappa}(0,{T}_4(r))}\\
&< 2\mathfrak{C}_{T_1}\eps_4(r)+r/2\leq \frac{3}{4}r.
\end{split}
\end{align}
Now let $v_0\in B_{\Xtr}(u_0,\eps_4(r))$ be arbitrary and let $v\in E_{p,\kappa}(0,T_4(r))$ be any strong $E_{p,\kappa}$-solution to \eqref{eq:parabolic_nonlinear}. 
We will show that $v=u_{v_0}$ on $[0,T_4(r)]$. To this end, we apply the above stated uniqueness for solutions in  $Z_{r,T}(v_0)$ with two specific choices of $T \in (0,T_3(r)]$.  
Define
\begin{align*}
\tau_v \ceqq 
\begin{cases} \inf\{t\in (0,T_4(r)]:\|v-z_{u_0}\|_{E_{p,\kappa}(0,t)}\geq r\},\quad  & v\notin Z_{r,T_4(r)}(v_0), \\
 T_4(r), &  v\in Z_{r,T_4(r)}(v_0) 
\end{cases}
\end{align*}
and note that $\tau_v\in (0,T_4(r)]\subset (0,T_3(r)]$. 

By construction, we have $v|_{[0,\tau_v]}\in Z_{r,\tau_v}(v_0)$. Moreover,   we already showed that  $u_{v_0}\in Z_{r,T_4(r)}(v_0)$, so   $u_{v_0}\in Z_{r,\tau_v}(v_0)$ as well, since $\tau_v\leq T_4(r)$ (and recalling   \eqref{eq:def Z_rT}). Uniqueness in $Z_{r,\tau_v}(v_0)$ implies that $v=u_{v_0}$ on $[0,\tau_v]$. 
Combining the latter fact with \eqref{eq: in ZrT} yields
\begin{equation}\label{eq:uniqueest}
  \|v-z_{u_0}\|_{E_{p,\kappa}(0,\tau_v)}
\leq \|u_{v_0}-z_{u_0}\|_{E_{p,\kappa}(0,{T}_4(r))}<r.
\end{equation}
Therefore, $\tau_v=T_4(r)$, by the definition of $\tau_v$ and continuity of $t\mapsto \|v-z_{u_0}\|_{E_{p,\kappa}(0,t)}$. This proves the uniqueness on the full interval. 

The same argument on $[0,\tau]$ for $\tau\leq T_4(r)$ proves uniqueness on subintervals. 

{\em Step 3 (Regularity):} Set $T=T_4(r)$ and $\eps=\eps_4(r)$. By Theorem \ref{th:maxreg},
$\Psi_{v_0}$ maps into $\MR_+(0,T)\hookrightarrow E_{p,\kappa}(0,T)$.

The estimate \eqref{eq:uz0MRplus} established in Step~1, applied to the fixed point
$u_{v_0}=\Psi_{v_0}(u_{v_0})$, gives
\[
\|u_{v_0}-z_{u_0}\|_{\MR_+(0,T)}
+\|u_{v_0}-z_{u_0}\|_{E_{p,\kappa}(0,T)}
\leq r.
\]
Applying Theorem \ref{th:maxreg} also to $z_{u_0}$ yields
\begin{align*}
\|u_{v_0}\|_{\MR_+(0,T)}
+\|u_{v_0}\|_{E_{p,\kappa}(0,T)}
&\leq r+\mathfrak C_{T_1}\|u_0\|_{\Xtr}\leq 1+\mathfrak C_{T_0}\|u_0\|_{\Xtr}.
\end{align*}
This proves the required estimates with $C_{u_0,A,\hat A,T_0,K}=\mathfrak C_{T_0}$.

Similarly, the full linear estimate and the bounds used to obtain
\eqref{eq: Psi contraction} give
\begin{align*}
\|u_{v_0}-u_{v_1}\|_{\MR_+(0,T)}
 +\|u_{v_0}-u_{v_1}\|_{E_{p,\kappa}(0,T)}& \leq \mathfrak C_{T_1}\|v_0-v_1\|_{\Xtr}
 +\tfrac12\|u_{v_0}-u_{v_1}\|_{E_{p,\kappa}(0,T)}
\\ & \leq 2\mathfrak C_{T_0}\|v_0-v_1\|_{\Xtr},
\end{align*}
where we used \eqref{eq: ct dependence inside proof}. This proves
the corresponding
estimate in $\MR_+(0,T)$.

All choices of $T_i(r)$ and $\eps_i(r)$ made above are uniform over $(B, G, b, f)$
if \eqref{eq:asm b} holds, with $A,F,u_0$, the parameters,
and the structural constants fixed, proving the claimed uniformity.

By Theorem \ref{th:maxreg} and Remark \ref{rem: MRplus emb} and the above proof, the estimates extend to the spaces $Z$ as stated. 
\end{proof}

\subsection{Uniform local well-posedness for bounded initial data in the subcritical case} 

In Theorem \ref{th: loc well-posedness nonlinear}(\ref{it3:loc well-posedness nonlinear}), we already established uniformity of the local existence time $T$ over all $b$ with $\|b\|_{L^{1/\gamma}(0,T_0)}\leq K$ for given $T_0$ and $K$, and over initial data $v_0$ in a ball of a small radius $\eps$ around a given $u_0$. 
For future applications to uniform large deviation principles, we are also interested in obtaining such a local existence time uniformly over $\Xtr$-bounded sets of initial data $u_0$. In subcritical settings, where $F$ and $G$ are subcritical, and $A$ and $B$ satisfy the strengthened  local Lipschitz  bounds of \eqref{eq:AB subcrit} below, it turns out that such a uniform local existence time can always be obtained. 

We note that in the semilinear case, where $A$ and $B$
are independent of the state variable, the strengthened local
Lipschitz estimates \eqref{eq:AB subcrit} and the uniformity of the maximal regularity
constants assumed below are automatic.

\begin{proposition}\label{prop:loc wpn subcritical}
Let Assumptions \ref{ass:refoperator} and \ref{ass:nonlinear} hold
with $\Opk=\Xtr$. Suppose that
\eqref{eq: subcriticalF}--\eqref{eq: subcriticalG} hold with strict
inequalities. Moreover, suppose that for some
$\eta\in[0,1-\frac{1+\kappa}{p})$, the local Lipschitz estimates
in \eqref{eq: loc lip cond AB} hold in the following stronger form:
\begin{equation}\label{eq:AB subcrit}
\begin{cases}
&\|A(t,x)-A(t,y)\|_{\calL(X_1,X_0)}
\leq C_{n,T}\|x-y\|_{X_\eta},\\
&\|B(t,x)-B(t,y)\|_{\calL(X_1,X_{\gamma})}
\leq C_{n,T}b(t)\|x-y\|_{X_\eta}.
\end{cases}
\end{equation}
Finally, suppose that for every $u_0\in\Xtr$, $A(\cdot,u_0)$
satisfies Assumption \ref{ass:Atime-dep} with $s=0$, and that
for all $R,T>0$,
\[
\sup_{\|u_0\|_{\Xtr}\leq R}
\mathcal M_{p,\kappa,A(\cdot,u_0)}(0,T)<\infty.
\]

Let $R,T_0,K>0$ and let $(B,G,b,f)$ vary as in
Theorem \ref{th: loc well-posedness nonlinear}
(\ref{it3:loc well-posedness nonlinear}), with common constants $(C_{n,T})_{n,T},(L_{n,T})_{n,T}, (C_{\rm inhom}(0,T))_{T}$ in Assumption \ref{ass:nonlinear} and in \eqref{eq:AB subcrit}. 

Then there exist $T'\in(0,T_0]$ and $C>0$ such that for all 
$u_0\in\Xtr$ with $\|u_0\|_{\Xtr}\leq R$ and $(B,G,b,f)$
with $\|b\|_{L^{1/\gamma}(0,T_0)}\leq K$, the problem
\eqref{eq:parabolic_nonlinear} with $v_0=u_0$ has a unique strong
$E_{p,\kappa}$-solution $u_{u_0}$ on $[0,T']$. 

Moreover, for these $T'$ and $C$,  for all  $u_0,v_0\in\Xtr$ with
$\|u_0\|_{\Xtr},\|v_0\|_{\Xtr}\leq R$ and $(B,G,b,f)$ with  $\|b\|_{L^{1/\gamma}(0,T_0)}\leq K$, and 
for each of the three choices of $Z(0,T')$ of the spaces $\MR_+(0,T')$, $E_{p,\kappa}(0,T')$, $C_{\nicefrac{\kappa}{p}}((0,T'];\Xtrzero)$, one has
\begin{align*}
\|u_{u_0}\|_{Z(0,T')}&\leq C,\qquad \|u_{u_0}-u_{v_0}\|_{Z(0,T')}\leq C\|u_0-v_0\|_{\Xtr}.
\end{align*} 
\end{proposition}
\begin{proof}
We will follow the proof of Theorem \ref{th: loc well-posedness nonlinear},
but avoid the smallness estimates for the reference solution $z_{u_0}$
from Lemma \ref{lem:zu0 unif bnds}. For the terms involving $A$ and $B$, thanks to the strengthened
Lipschitz assumptions, it will suffice to make
$\|v-u_0\|_{C([0,T];X_\eta)}$ small, which can be achieved
uniformly over bounded sets of initial data. For $F$ and $G$,
the required smallness will follow from subcriticality. 

Fix $R,T_0,K>0$ and let $\|b\|_{L^{1/\gamma}(0,T_0)}\leq K$.
Let $T\in(0,T_0\wedge1]$ and $u_0,v_0\in\Xtr$ with
$\|u_0\|_{\Xtr},\|v_0\|_{\Xtr}\leq R$.

\emph{Step 1 (Fixed-point argument):}
As in the proof of Theorem \ref{th: loc well-posedness nonlinear},
define $\Psi_{v_0}\colon E_{p,\kappa}(0,T)\to E_{p,\kappa}(0,T)$ by
$\Psi_{v_0}(v)\ceqq u$, where $u$ is the unique strong $E_{p,\kappa}$-solution
to \eqref{eq: def Psi_v0}, i.e.,
\[
 \begin{cases}
 u'+(A(\cdot,u_0)+B(\cdot,u_0))u=f_v,\\
 u(0)=v_0,
 \end{cases}
\]
with $f_v$ as in \eqref{eq: def f_v} given by
\[
 f_v\ceqq \big(A(\cdot,u_0)-A(\cdot,v)+B(\cdot,u_0)-B(\cdot,v)\big)v
        +F(\cdot,v)+G(\cdot,v)+f.
\]
We note that  $f_v\in L_+(0,T)$ by \eqref{eq:FGintg} and \eqref{eq:ABintg}, so  $\Psi_{v_0}$ is well-defined by Theorem \ref{th:maxreg}. 
Moreover, $u$ solves \eqref{eq:parabolic_nonlinear} with initial value
$v_0$ if and only if $\Psi_{v_0}(u)=u$, and our first goal will be to prove that $\Psi_{v_0}$ has a fixed point on a suitable closed subset of $E_{p,\kappa}(0,T')$ for some $T'>0$. For the construction of the solution we take $v_0=u_0$.
For the Lipschitz estimate in Step~3, we will allow $v_0$ to vary while keeping $A$ and $B$ frozen at $u_0$.

We define 
\begin{align*}
\tilde Z_T&\ceqq\{v\in E_{p,\kappa}(0,T):v \text{ is weakly differentiable, }v'\in L_+(0,T)\},\\
\|v\|_{\tilde Z_T}&\ceqq\|v\|_{E_{p,\kappa}(0,T)}+\|v'\|_{L_+(0,T)}.  
\end{align*}
With this norm, $\tilde Z_T$ is a Banach space. 
 By Theorem \ref{th:maxreg}, for any $T\in(0,T_0]$ and $h\in L_+(0,T)$, the strong $E_{p,\kappa}$-solution
$w$ to $w'+(A(\cdot,u_0)+B(\cdot,u_0))w=h$, $w(0)=x$ satisfies
\begin{equation}\label{eq:uniform local linear}
 \|w\|_{\tilde Z_T}+\|w\|_{\MR_+(0,T)}
 \leq C_0\big(\|x\|_{\Xtr}+\|h\|_{L_+(0,T)}\big), 
\end{equation}
where we use  that $\|w'\|_{L_+(0,T)}\leq \|w\|_{\MR_+(0,T)}$. By \eqref{eq: growth bnd AB}, the assumed uniform bound on the
maximal regularity constants of $A(\cdot,u_0)$, and the dependence of the constant in Theorem \ref{th:maxreg}, we can choose $C_0\geq1$ independently of $T$, $u_0$ and $(B,G,b,f)$. 

Put $M\ceqq 2C_0(R+1)$. We will show that for sufficiently small $T$, $\Psi_{u_0}$ maps the closed subset
\[
 \widetilde Z_{M,T}(u_0)\ceqq
 \{v\in\tilde Z_T:v(0)=u_0,\ \|v\|_{\tilde Z_T}\leq M\}
\]
to itself and is contractive. Note that 
$\widetilde Z_{M,T}(u_0)$ is nonempty since it contains the solution $w$ from    \eqref{eq:uniform local linear} with $h=0$ and $x=u_0$.

Let $v\in\widetilde Z_{M,T}(u_0)$ and
$w\in\widetilde Z_{M,T}(v_0)$. From now on, we consider $T\in(0,1\wedge T_0]$. We claim that there exist
$\omega,d>0$ such that 
\begin{equation}\label{eq:uniform local fv}
\begin{aligned}
 \|f_v\|_{L_+(0,T)}
 &\leq C_{M,T_0,K}(T^\omega+T^d)+(1+K)C_{\rm inhom}(0,T),\\
 \|f_v-f_w\|_{L_+(0,T)}
 &\leq C_{M,T_0,K}\big((T^\omega+T^d)\|v-w\|_{\tilde Z_T}
                   +\|u_0-v_0\|_{\Xtr}\big).
\end{aligned}
\end{equation}
Here, $C_{M,T_0,K}$ may also depend on  the fixed structural data, 
but it is independent of $T,u_0,v_0,$ and $(B,G,b,f)$. Recall that in both $f_v$ and $f_w$ we freeze $A$ and $B$ at $u_0$.

To prove \eqref{eq:uniform local fv}, we first estimate the terms
involving $A$ and $B$. By \eqref{eq:AB subcrit} and H\"older's inequality, we obtain
\begin{align*}
&\|\big(A(\cdot,u_0)-A(\cdot,v)+B(\cdot,u_0)-B(\cdot,v)\big)v\|_{L_+(0,T)}\\
&\qquad
\leq C_{M,T_0}(1+K)\|v-u_0\|_{C([0,T];X_\eta)}
\|v\|_{L^p(0,T,\wk;X_1)}.
\end{align*}
For the corresponding terms in $f_v-f_w$, again by
\eqref{eq:AB subcrit} and H\"older's inequality, we obtain
\begin{align*}
&\big\|\big(A(\cdot,u_0)-A(\cdot,v)+B(\cdot,u_0)-B(\cdot,v)\big)v -\big(A(\cdot,u_0)-A(\cdot,w)+B(\cdot,u_0)-B(\cdot,w)\big)w\big\|_{L_+(0,T)}\\
&\leq\|\big(A(\cdot,u_0)-A(\cdot,v)+B(\cdot,u_0)-B(\cdot,v)\big)(v-w)\|_{L_+(0,T)} \\
&\qquad+\|\big(A(\cdot,w)-A(\cdot,v)+B(\cdot,w)-B(\cdot,v)\big)w\|_{L_+(0,T)}\\
&\leq C_{M,T_0}(1+K)\big(
\|v-u_0\|_{C([0,T];X_\eta)}\|v-w\|_{L^p(0,T,\wk;X_1)} 
+\|v-w\|_{C([0,T];X_\eta)}\|w\|_{L^p(0,T,\wk;X_1)}\big).
\end{align*}
To obtain the required smallness in $T$ in
these estimates, we note that by weighted
H\"older's inequality in time,
\[
 \|h\|_{L^1(0,T;X_0)}
 \lesssim T^\sigma\|h\|_{L_+(0,T)},
\]
where
\begin{align*}
\sigma&\ceqq \min\Big\{
1-\frac{1+\kappa}{p},\,
1-\frac{1+\kappa}{\pf},\,
1-\frac{1+\kappa q/p}{q},\,
1-\frac{1+\kappa\tilde q/\ptf}{\tilde q}
\Big\} =1-\frac{1+\kappa}{p}
-\max\{\alpha,\gamma+\tilde\alpha\}>0.
\end{align*}
Hence, for all $z\in\tilde Z_T$,  
\[
\|z-z(0)\|_{C([0,T];X_0)}\leq \|z'\|_{L^1(0,T;X_0)}
\lesssim T^\sigma\|z'\|_{L_+(0,T)} 
\leq T^\sigma\|z\|_{\tilde Z_T}.
\]
Combined with interpolation, we obtain
\begin{equation}\label{eq:uniform local increments} 
\|z-z(0)\|_{C([0,T];X_\eta)}
\lesssim \|z-z(0)\|_{C([0,T];X_0)}^{1-\theta}
\|z-z(0)\|_{C([0,T];\Xtr)}^\theta 
\lesssim T^{\sigma(1-\theta)}\|z\|_{\tilde Z_T}, 
\end{equation}
where $\theta\ceqq\frac{p\eta}{p-1-\kappa}\in[0,1)$, and we used that for $\eta>0$, by reiteration,
\[
(X_0,\Xtr)_{\theta,1}=X_{\eta,1}\into X_\eta.
\]
Putting  
$\omega\ceqq\sigma(1-\theta)>0$ and applying \eqref{eq:uniform local increments} to $v$ and $v-w$
gives
\begin{align*}
 \|v-u_0\|_{C([0,T];X_\eta)} \lesssim T^\omega M,\qquad
 \|v-w\|_{C([0,T];X_\eta)}
 \lesssim \|u_0-v_0\|_{\Xtr} +T^\omega\|v-w\|_{\tilde Z_T}.
\end{align*}

Now we turn to the terms with $F$ and $G$. 
As in the proofs of Lemmas \ref{lem:estFG} and
\ref{lem: first lipschitz est}, by   \eqref{eq: growth bnd FG}, \eqref{eq: loc lip cond FG},
H\"older's inequality, \eqref{eq:frakXinter2}, and using that
$\|v\|_{\tilde Z_T},\|w\|_{\tilde Z_T}\leq M$, we obtain
\begin{align*}
 \|F(\cdot,v)\|_{L^{\pf}(0,T,\wk;X_\alpha)}
 &\leq \hat L_{M,T_0}\big(T^{\frac{1+\kappa}{\pf}}
 +\|v\|_{L^{\pf r}(0,T,\wk;X_{\beta,1})}\big),\\
 \|F(\cdot,v)-F(\cdot,w)\|_{L^{\pf}(0,T,\wk;X_\alpha)}
 &\leq \hat L_{M,T_0}\|v-w\|_{L^{\pf r}(0,T,\wk;X_{\beta,1})}.
\end{align*} 
Analogous estimates hold for $G$ in
$L^{\tilde q}(0,T,\wktqtp;X_{\gamma+\tilde\alpha})$
with tilded parameters and an additional factor
$\|b\|_{L^{1/\gamma}(0,T)}\leq K$ on the right-hand side. 
Next, to obtain a suitable $T$-dependence, we exploit the
subcriticality assumption. Indeed, by \eqref{eq:frakXinter} and
the strict inequality in \eqref{eq: subcriticalF}, for all $z\in E_{p,\kappa}(0,T)$,
\begin{align*}
 \|z\|_{L^{\pf r}(0,T,\wk;X_{\beta,1})}
 \lesssim T^{\varepsilon_\beta}
 \|z\|_{E_{p,\kappa}(0,T)}, \quad 
 \varepsilon_\beta
 \ceqq 1+\alpha-\beta-\rho(\varphi-1+\tfrac{1+\kappa}{p})>0.\end{align*}
Similarly, the corresponding estimates for $G$ hold with
$\varepsilon_{\tilde\beta}>0$ by the strict inequality in
\eqref{eq: subcriticalG}.
Applying these estimates to $v$ and $v-w$, and recalling that
$\|v\|_{\tilde Z_T}\leq M$, we obtain
\begin{align*}
 \|F(\cdot,v)+G(\cdot,v)\|_{L_+(0,T)}
 &\leq \bar L_{M,T_0}(1+K)T^d,\\
 \|F(\cdot,v)-F(\cdot,w)+G(\cdot,v)-G(\cdot,w)\|_{L_+(0,T)}
 &\leq \bar L_{M,T_0}(1+K)T^d\|v-w\|_{\tilde Z_T},
\end{align*}
where $d\ceqq\min 
\{\frac{1+\kappa}{\pf},\frac{1+\kappa}{\ptf},\varepsilon_{\beta},\varepsilon_{\tilde\beta}\}>0$. 
Combining the estimates for $A,B,F,G,$ and using \eqref{eq:condfinhom}
for $f$ proves \eqref{eq:uniform local fv}. 

Now choose $T'\in(0,T_0\wedge1]$ sufficiently small that
\[
 C_{M,T_0,K}((T')^\omega+(T')^d)+(1+K)C_{\rm inhom}(0,T')\leq1,\quad
 C_0C_{M,T_0,K}((T')^\omega+(T')^d)\leq\tfrac12 .
\]
Taking $v_0=u_0$ in \eqref{eq:uniform local fv} and applying
\eqref{eq:uniform local linear}, we find that for all $T\leq T'$ and
$v,w\in\widetilde Z_{M,T}(u_0)$,
\begin{align*}
 \|\Psi_{u_0}(v)\|_{\tilde Z_T}&\leq C_0(R+1)=M/2,\qquad
 \|\Psi_{u_0}(v)-\Psi_{u_0}(w)\|_{\tilde Z_T}\leq\tfrac12\|v-w\|_{\tilde Z_T}.
\end{align*}
The Banach fixed-point theorem gives a unique fixed point
$u_{u_0}$ in $\widetilde Z_{M,T}(u_0)$. 
 
\emph{Step 2 (Uniqueness):}
Let $T\in(0,T']$ and let $v\in E_{p,\kappa}(0,T)$ be any strong
$E_{p,\kappa}$-solution to \eqref{eq:parabolic_nonlinear} with
$v(0)=u_0$. By Remark \ref{rem:Lpkappa sol is autom in MRspace by MR}
below, $v\in\MR_+(0,T)$ and hence $v\in\tilde Z_T$.

As in Step~2 of the proof of Theorem \ref{th: loc well-posedness nonlinear},
define $
\tau_v\ceqq \inf\{t\in(0,T]:\|v\|_{\tilde Z_t}\geq M\}\wedge T$. 
Since $t\mapsto\|v\|_{\tilde Z_t}$ is continuous and 
$\lim_{t\downarrow0}\|v\|_{\tilde Z_t}=\|u_0\|_{\Xtr}<M$, we have $\tau_v\in(0,T]$
and $v|_{[0,\tau_v]}\in\widetilde Z_{M,\tau_v}(u_0)$.
Moreover, by Step~1, $
\|u_{u_0}\|_{\tilde Z_{\tau_v}}
\leq \|u_{u_0}\|_{\tilde Z_T}\leq M/2$. 
Thus uniqueness in $\widetilde Z_{M,\tau_v}(u_0)$ implies that
$v=u_{u_0}$ on $[0,\tau_v]$. Consequently, $
\|v\|_{\tilde Z_{\tau_v}}\leq M/2<M$, 
so $\tau_v=T$ by the definition of $\tau_v$ and continuity
of $t\mapsto\|v\|_{\tilde Z_t}$. This proves uniqueness in
$E_{p,\kappa}(0,T)$.

\emph{Step 3 (Maximal regularity estimates):}
By \eqref{eq:uniform local linear} and \eqref{eq:uniform local fv},
$\|u_{u_0}\|_{\tilde Z_{T'}}+\|u_{u_0}\|_{\MR_+(0,T')}\leq M/2$.
Since $u_{u_0}=\Psi_{u_0}(u_{u_0})$ and $u_{v_0}=\Psi_{v_0}(u_{v_0})$, the difference $w\ceqq  u_{u_0}-u_{v_0}$ solves
\[
 \begin{cases}
w'+(A(\cdot,u_0)+B(\cdot,u_0))w
 =f_{u_{u_0}}-f_{u_{v_0}},\\
 w(0)=u_0-v_0.
 \end{cases}
\]
Applying \eqref{eq:uniform local linear} and \eqref{eq:uniform local fv} once more gives
\begin{align*}
 &\|w\|_{\tilde Z_{T'}}
 +\|w\|_{\MR_+(0,T')} \leq C_0(1+C_{M,T_0,K})\|u_0-v_0\|_{\Xtr}
 +\tfrac12\|w\|_{\tilde Z_{T'}} .
\end{align*}
Absorbing the last term gives the desired Lipschitz estimate.
Since $T'$ is fixed, \eqref{eq: MR into Cw} yields both estimates
in $C_{\nicefrac{\kappa}{p}}((0,T'];\Xtrzero)$.
\end{proof}

\section{Maximal solutions and blow-up criteria}\label{sec:blowup}

Here we derive blow-up criteria that characterize  global well-posedness of \eqref{eq:parabolic_nonlinear}. The conditions they provide  to guarantee global well-posedness are often practical to check. The proofs in this section are inspired by a combination of arguments from \cite[Chap.\ 5]{PSbook}, \cite[\S 18.2]{HNVWvolume3} and \cite[\S 4]{AV22nonlinear2}.  Depending on the setting, one can use different criteria. 

Before proving blow-up criteria, we first discuss maximal solutions. 

\subsection{Maximal solution: first steps}

\begin{definition}[Maximal solution]\label{def: maximal solution}
Let Assumption \ref{ass:parameters} hold. 
Let $T_*\in (0,\infty]$ and $u_*:[0,T_{*})\to X_0$. The pair $(u_*,T_*)$  is called \emph{a maximal unique $E_{p,\kappa}$-solution} to \eqref{eq:parabolic_nonlinear} if 
\begin{enumerate}
  \item\label{it:maxsol1} for all $T\in(0,T_*)$, $u_*|_{[0,T]}$ is the unique  
  strong $E_{p,\kappa}$-solution to \eqref{eq:parabolic_nonlinear} on $[0,T]$,
  \item\label{it:maxsol2} for any $T\in(0,\infty)$ and for any $u$ such that for every $T_0\in(0,T)$, $u|_{[0,T_0]}$ is the unique strong $E_{p,\kappa}$-solution to \eqref{eq:parabolic_nonlinear} on $[0,T_0]$, it holds that $T\leq T_*$ and $u=u_*$ on $[0,T)$.
\end{enumerate}
If \eqref{it:maxsol1} and \eqref{it:maxsol2} hold without the word `unique', then we call $(u_*,T_*)$ a  \emph{maximal $E_{p,\kappa}$-solution}.
\end{definition}

Note that maximal unique $E_{p,\kappa}$-solutions are unique by  Definition \ref{def: maximal solution}.  Also, maximal $E_{p,\kappa}$-solutions  are unique by combining parts (1) and (2) of Definition \ref{def: maximal solution}. 
Furthermore, in the next result, we will see that existence of a maximal unique $E_{p,\kappa}$-solution $(u_*,T_*)$ follows from Theorem \ref{th: loc well-posedness nonlinear}. Existence of a maximal $E_{p,\kappa}$-solution will be obtained under a slightly stronger condition in Theorem \ref{thm: blow up criterion found}. 

\begin{proposition}\label{prop:existence max unique sol}
Suppose that $u_0\in\Opk$ and that Assumption \ref{ass:refoperator} holds and $A(\cdot,u_0)$ satisfies Assumption \ref{ass:Atime-dep} (where $s=0$ is enough). Let Assumption \ref{ass:nonlinear} hold. Then there exists $\eps>0$ such that $B_{\Xtr}(u_0,\eps)\subset\Opk$ 
and for all $v_0\in B_{\Xtr}(u_0,\eps)$, \eqref{eq:parabolic_nonlinear} has a maximal unique $E_{p,\kappa}$-solution $(u_*,T_*)$. 
\end{proposition}
\begin{proof}
We use the same reasoning as in \cite[Th.\ 18.2.14]{HNVWvolume3}: let $T_*$ be the supremum of the set of $T>0$ for which there exists a strong $E_{p,\kappa}$-solution on $[0,T]$ with the \emph{uniqueness property}, the latter meaning that for any strong solution $\tilde u\in E_{p,\kappa}(0,\tilde{T})$, it holds that $\tilde u=u$ on $[0,T\wedge \tilde T]$. Then the supremum is taken over a non-empty set by Theorem \ref{th: loc well-posedness nonlinear}, and one can glue strong solutions $u_n$ on $[0,\min\{T_*-\frac1n, n\}]$ ($n>1/T_*$) with the uniqueness property to obtain  $u_*\col [0,T_*)\to X_0$ such that $(u_*,T_*)$ is a maximal unique $E_{p,\kappa}$-solution. 
\end{proof}

\begin{remark}[$E_{p,\kappa}\!\mathrel{\scalebox{0.7}[1]{$\to$}} \MR_+$ regularization and equivalence]\label{rem:Lpkappa sol is autom in MRspace by MR} 
A maximal $E_{p,\kappa}$-solution $(u, T_*)$ in Definition \ref{def: maximal solution} satisfies $u\in \MR_+(0,T)$ for every $T\in (0,T_*)$. Indeed, if Assumptions \ref{ass:nonlinear} and  \ref{ass:refoperator} hold, 
then the following implication holds for any $T\in(0,\infty)$: if $u$ is a strong $E_{p,\kappa}$-solution to \eqref{eq:parabolic_nonlinear} on $[0,T]$, then $u\in \MR_+(0,T)$.  
To see this, consider the linear equation 
\[
\begin{cases}
v'+\hat A v= \bar f, \\
v(0)=v_0,
\end{cases} 
\]
with inhomogeneity $\bar{f}\ceqq (\hat A-A(u))u+ {F}(u)+{f}-B(u)u+G(u)$. 
Since $u\in E_{p,\kappa}(0,T)$,  Assumption \ref{ass:nonlinear}, \eqref{eq:FGintg} and \eqref{eq:ABintg} imply that $\bar{f}$ belongs to $L_+(0,T)$ defined in \eqref{eq:def L+}.  
By Theorem \ref{th:maxreg} (and since $\hat A$ satisfies Assumptions \ref{ass:refoperator} and \ref{ass:Atime-dep}), we obtain a strong solution $v\in \MR_+(0,T)$ to the equation above. 
By the uniqueness of strong solutions in $E_{p,\kappa}(0,T)$ stated in Theorem \ref{th:maxreg}, we have $v=u$, proving the claim. 
\end{remark} 

\subsection{Maximal solution and foundational blow-up criterion}

The next result will provide the maximal solution and a general blow-up criterion, which will be the basis of the rest of the section. Its proof is a standard restarting argument (cf. \cite[Lem.\ 5.4]{AV22nonlinear2}, \cite[Th.\ 18.2.15, Rem.\ 18.2.16]{HNVWvolume3} and \cite[Cor.\ 5.1.2]{PSbook}).  
 
\begin{theorem}[Foundational blow-up criterion]\label{thm: blow up criterion found} 
Suppose that Assumption \ref{ass:nonlinear} holds and that $A(\cdot,v)$ satisfies Assumption \ref{ass:Atime-dep} for all $v\in\Opk$ with $\kappa$ and $s=0$. Let Assumption \ref{ass:refoperator} be satisfied. Let $v_0\in \Opk$.  

Then equation \eqref{eq:parabolic_nonlinear} has a maximal $E_{p,\kappa}$-solution $(u_*,T_*)$. Moreover, $u_*\in \MR_+(0,T)$ for every $T<T_*$. Furthermore, if $T_*<\infty$, then at least one of the following claims holds: 
\begin{itemize}
  \item  $\lim_{t\uparrow T_*}u_*(t)$ does not exist in $\Xtrzero$, 
  \item  $u^*\ceqq \lim_{t\uparrow T_*}u_*(t)$  exists in $\Xtrzero$ and  $u^*\in\Xtrzero\setminus \Opk$, 
      \item $\|u_*\|_{L^p(0,T_*,\wk;X_1)}=\infty$.  
\end{itemize} 
\end{theorem}

To prove Theorem \ref{thm: blow up criterion found} we need a simple lemma which is similar to \cite[Rem.\ 4.8]{AV22nonlinear2}. 
 
\begin{lemma}\label{lem:ass-kappa implies zero}
Let $(A,B,F,G,f)$ satisfy Assumption \ref{ass:nonlinear}
for some $\kappa\in[0,p-1)$. 

Then $(A,B,F,G)$ satisfy
the corresponding conditions of Assumption \ref{ass:nonlinear} with $\kappa$ replaced by $0$ and $\Opk$ replaced by $\mathcal{O}_p^0\ceqq\Opk\cap\Xtrzero$, with possibly new $\beta,\varphi,\rho,\tilde{\beta},\tilde{\varphi},\tilde{\rho}$. 
Consequently, for any $s\in(0,\infty)$, $(A(\cdot+s,\cdot),B(\cdot+s,\cdot),F(\cdot+s,\cdot),
G(\cdot+s,\cdot),f(\cdot+s))$ satisfies Assumption \ref{ass:nonlinear} with the same replacements.
\end{lemma}

\begin{proof}
First, observe that $\gamma\in(0,1-\frac{1+\kappa}{p})\subset (0, 1-\frac{1}{p})$, $\alpha \in[0,1-\frac{1+\kappa}{p})\subset [0, 1-\frac{1}{p})$ and $\tilde{\alpha}\in [0, 1-\frac{1}{p}-\gamma)$, so the   parameter conditions of Assumption \ref{ass:parameters} are satisfied for $\kappa=0$.

The set $\mathcal{O}_p^0$ is open   in $\Xtrzero$ since $\Opk$ is open in $\Xtr$ and $\Xtrzero\into\Xtr$. Also, the latter embedding guarantees that the estimates for $A$ and $B$ hold with $\kappa=0$. 
 
Next, we check the conditions on $F$ and $G$ of Assumption \ref{ass:nonlinear}.  Writing the parameters for the $\kappa=0$-case with an apostrophe, we can let $\rho' = \rho$ and $\tilde{\rho}' = \tilde\rho$ and 
\begin{itemize}
  \item if $\beta>1-\frac{1}{p}$: let $\beta' = \beta$ and $\varphi' = \varphi$, 
  \item if $\tilde{\beta}>1-\frac{1}{p}$: let $\tilde{\beta}'= \tilde{\beta}$ and $\tilde \varphi' = \tilde \varphi$.
\end{itemize}
The case \(\beta\leq 1-\frac1p\) is slightly more involved. One can check that 
\[
\alpha+\frac1p-\rho\Big(\big(\varphi-1+\frac1p\big)\vee 0\Big) >0.
\]
Choose
\[
0<\varepsilon<
\min\left\{
\frac1p,\,
\frac{\alpha+\frac1p-\rho\big((\varphi-1+\frac1p)\vee 0\big)}{\rho+1}
\right\},
\]
and set
\[
\beta'=1-\frac1p+\varepsilon,\qquad
\varphi'=\max\left\{\varphi,1-\frac1p+\varepsilon\right\}.
\]
Then the required conditions hold in a subcritical setting. 
Apply exactly the same construction to the tilded parameters.

In all of these cases, \eqref{eq: subcriticalF} and \eqref{eq: subcriticalG} are satisfied with $\kappa=0$, and  \eqref{eq: growth bnd FG} and \eqref{eq: loc lip cond FG} hold due to the fact that $\beta'\geq \beta$, $\tilde{\beta}'\geq \tilde{\beta}$.  

For the last part, note that we obtain that $f$ is in the unweighted version of $L_+$ since we shifted away from zero:
\[f(\cdot+s)\in L^p_{\rm loc}([0,\infty);X_0) + L^{\pf'}_{\rm loc}([0,\infty);X_\alpha) +L^{q'}_{\rm loc}([0,\infty);X_{\gamma})  +L^{\tilde q'}_{\rm loc}([0,\infty);X_{\gamma+\tilde \alpha}),\]
where $\pf',q',\tilde{q}'$ are the new exponents calculated with $\kappa=0$. 

Clearly, $b(\cdot+s)\in L^{1/\gamma}_{\loc}([0,\infty))$. Moreover, the estimates for $(A,B,F,G)$ trivially carry over under the shift, putting ${C}_{n,T}^s\ceqq C_{n,T+s}$, ${L}_{n,T}^s\ceqq L_{n,T+s}$, and  $C_{\rm inhom}^s(a,c)\ceqq\|f(\cdot+s)\|_{L_{+,0}(a,c)}$, where $L_{+,0}(a,c)$ denotes the space $L_+(a,c)$ corresponding to $\kappa=0$.  
\end{proof}

\begin{proof}[Proof of Theorem \ref{thm: blow up criterion found}]
We have existence of a maximal \emph{unique}  $E_{p,\kappa}$-solution $(u_*,T_*)$ by Proposition \ref{prop:existence max unique sol}. Now, we first prove the claimed blow-up criterion for $(u_*,T_*)$. At the end, we will argue why $(u_*,T_*)$ is in fact a \emph{maximal $E_{p,\kappa}$-solution}. 

Suppose that $T_*<\infty$, $u^*\coloneqq \lim_{t\uparrow T_*}u_*(t)$ exists in $\Xtrzero$, $u^*\in \Opk$ and $\|u_*\|_{L^p(0,T_*,\wk;X_1)}<\infty$. We will derive a contradiction. 

Since $u^*\in \Opk$, $A(\cdot,u^*)$ satisfies Assumption \ref{ass:Atime-dep} for $s=0$ by the assumptions in this theorem. By Lemma \ref{lem:kappa implies zero},  $A(\cdot,u^*)$ then also satisfies Assumption \ref{ass:Atime-dep}  with $\kappa$ replaced by 0 and with $s=T_*\in(0,\infty)$. Moreover, Lemma \ref{lem:ass-kappa implies zero} guarantees that Assumption \ref{ass:nonlinear} holds for shifted coefficients, with $\kappa$ replaced by $0$ and $\Opk$ replaced by $\O\cap  \Xtrzero$. 
 Now let us write $\MR_{+,w_0}(s,T)$ for the $\MR_+$-space defined in \eqref{eq:def MRplus} in which we take $\kappa=0$. 
Note that $A(\cdot, u^*)$ has maximal $L^p(T_*,T)$-regularity by Lemma \ref{lem:kappa implies zero}.
Applying Theorem \ref{th: loc well-posedness nonlinear} with $\kappa=0$ to equation \eqref{eq:parabolic_nonlinear} shifted over time $T_*$, yields that there exists $\delta>0$ such that 
\begin{equation}\label{eq: loc sol in cond x}
  \begin{cases}
    &u' + (A(\cdot,u)+B(\cdot,u)) u= F(\cdot,u)+G(\cdot,u)+ f\quad \text{on } [T_*,T_*+\delta],\\
    &u(T_*)=u^* 
  \end{cases}
\end{equation}
has a unique strong  solution $u\in\MR_{+,w_0}(T_*,T_*+\delta)$. 
Now define
\[
\bar{u}(t)\coloneqq   \begin{cases}
    u_*(t), \qquad &t\in [0,T_*),  \\
    u(t), &t\in [T_*,T_*+{\delta}].
  \end{cases}
\]
We have  $\bar{u}\in L^p(0,T_*+{\delta},\wk;X_1)$  (using the assumption  $\|u_*\|_{L^p(0,T_*,\wk;X_1)}<\infty$) 
and 
\begin{align}
 \bar{u}|_{[0,T]} &\in  C([0,T];\Xtr)\cap C_{\nicefrac{\kappa}{p}}((0,T];\Xtrzero)\quad\text{ for } T<T_*, \label{eq:fact1 ext}\\
 \bar{u}&\in C((0,T_*+\delta];\Xtrzero). \label{eq:fact2 ext}
\end{align} 
Here, \eqref{eq:fact1 ext} holds since $u_*$ is a maximal unique $E_{p,\kappa}$-solution, and \eqref{eq:fact2 ext} follows from \eqref{eq:fact1 ext} combined with the fact that $\lim_{t\uparrow T_*}u_*(t)=u^*=u(T_*)$   in $\Xtrzero$ and 
   $u\in C([T_*,T_*+\delta];X_{1-\frac1p,p})$ (since $u\in\MR_{+,w_0}(T_*,T_*+\delta)$). Since $\Xtrzero\into\Xtr$, we conclude that 
$$\bar{u}\in L^p(0,T_*+{\delta},\wk;X_1)\cap C([0,T_*+\delta];\Xtr)=E_{p,\kappa}(0,T_*+\delta)
$$ 
and $\bar{u}$ is a unique strong $E_{p,\kappa}$-solution to \eqref{eq:parabolic_nonlinear} on $[0,T_*+{\delta}]$ within $\MR_+(0,T_*+\delta)$ (by Remark \ref{rem:Lpkappa sol is autom in MRspace by MR}). Uniqueness follows from the uniqueness on $[0,T_*)$ of the maximal unique $E_{p,\kappa}$-solution $u_*$ and by the uniqueness of $u$ on $[T_*,T_*+\delta]$ from Theorem \ref{th: loc well-posedness nonlinear}. 
Thus we have arrived at a contradiction with the maximality of $(u_*,T_*)$ in Definition \ref{def: maximal solution}(2). 

It remains to prove that $(u_*,T_*)$ is also a maximal $E_{p,\kappa}$-solution.  To this end, we have to verify part (2) of Definition \ref{def: maximal solution} without the word `unique'. Suppose that $T>0$ and $u$ is a strong $E_{p,\kappa}$-solution  to \eqref{eq:parabolic_nonlinear} on $[0,T]$. Suppose that $T>T_*$. We derive a contradiction. It follows that $T_*<\infty$ and by uniqueness of our maximal unique solution (see Definition \ref{def: maximal solution}(1) with the word `unique'), $u=u_*$ on $[0,T_*)$. From this identity and the properties of $u$ we can conclude that $\lim_{t\uparrow T_*}u_*(t)$ exists, is in $\Opk$, and $u_*\in L^p(0,T_*,w_{\kappa};X_1)$. This contradicts the blow-up we have just proved. Thus, $T\leq T_*$ and $u=u_*$ on $[0,T)$. We conclude that $(u_*,T_*)$ is a maximal $E_{p,\kappa}$-solution. 
\end{proof}

In the next blow-up criterion we weaken the limit condition of Theorem \ref{thm: blow up criterion found}. 
\begin{corollary}[Intermediate blow-up criterion]\label{cor: blow up criterion intermed} 
Suppose that Assumption \ref{ass:nonlinear} holds and that $A(\cdot,v)$ satisfies Assumption \ref{ass:Atime-dep} for all $v\in\Opk$ with $\kappa$ and $s=0$. Let Assumption \ref{ass:refoperator} be satisfied. Let $v_0\in \Opk$.  Let $(u_*,T_*)$ be the maximal $E_{p,\kappa}$-solution to \eqref{eq:parabolic_nonlinear} given by Theorem \ref{thm: blow up criterion found}, and suppose that   
$$\overline{u_*((0,T_*))}^{\Xtrzero}\subset \Opk.$$ 
If $T_*<\infty$, 
then  
\[  
\sup_{t\in[0, T_*)}\|u_*(t)\|_{\Xtr}+\|u_*\|_{L^p(0,T_*,\wk;X_1)}=\infty. 
\]
\end{corollary}
Note that the condition on the closure is redundant when $\Opk = X_{1-\frac{1+\kappa}{p},p}$, which is quite often the case. 
\begin{proof}
Suppose that $T_*<\infty$ and $\sup_{t\in[0, T_*)}\|u_*(t)\|_{\Xtr}+\|u_*\|_{L^p(0,T_*,\wk;X_1)}<\infty$. 
We apply Theorem \ref{thm: blow up criterion found} to derive a contradiction. 

Fix any $u_0\in \Opk$ and define as in Remark \ref{rem:Lpkappa sol is autom in MRspace by MR}: \[
f_{u_*}=(A(\cdot,u_0)-A(\cdot,u_*))u_* +(B(\cdot,u_0)-B(\cdot,u_*))u_* + F(\cdot,u_*)+G(\cdot,u_*)+f.
\]
Note that   $u_*|_{[0,T]}$ is a strong $E_{p,\kappa}$-solution for $T\in(0,T_*)$, so $u_*|_{[0,T_*)}$ is $\Opk$-valued and $f_{u_*}$ is well-defined. 
Moreover, since $u_*\in L^p(0,T_*,\wk;X_1)\cap L^\infty(0,T_*;\Xtr)$, we have  $f_{u_*}\in L_+(0,T_*)$ (see \eqref{eq:def L+} and note that \eqref{eq: bnd FG} also holds for $u\in L^p(0,T,\wk;X_1)\cap L^\infty(0,T;\Xtr)$ with $n\geq \|u\|_{L^\infty(0,T;\Xtr)}$). Theorem \ref{th:maxreg} applied with $(A(\cdot,u_0),B(\cdot,u_0))$ gives a unique strong solution $u\in L^p(0,T_*,w_{\kappa};X_1)$ to 
\begin{align}\label{eq:fustarproblem}
\begin{cases}
u' + A(\cdot,u_0) u+B(\cdot, u_0)u= f_{u_*},\\
u(0)=v_0.
\end{cases}
\end{align}
on the interval $[0,T_*]$. Moreover, the additional regularity $u\in \MR_+(0,T_*)$ holds, and thus in particular $\lim_{t\uparrow T_*}u(t)$ exists in $\Xtrzero$ by \eqref{eq: MR into Cw}.
 
Since $u_*\in L^p(0,T_*,w_{\kappa};X_1)$ is a strong solution to \eqref{eq:fustarproblem} on $[0,T]$ for every $T\in(0,T_*)$, by the uniqueness in Theorem \ref{th:maxreg},  it follows that $u=u_*$ on $[0,T_*)$. Therefore, $\lim_{t\uparrow T_*}u_*(t)= \lim_{t\uparrow T_*}u(t)$ exists in $\Xtrzero$ and must belong to $\Opk$ by our assumption on the range  $u_*((0,T_*))$. This contradicts  Theorem \ref{thm: blow up criterion found}.
\end{proof}

\subsection{Refined blow-up criteria}\label{subs:refinedblow}

Next, we prove the following stronger blow-up criterion, using Corollary \ref{cor: blow up criterion intermed}. The result and proof are analogous to \cite[Th.\ 5.1(1)]{AVsurvey}. We need to use the stronger Assumption \ref{ass:uniform constants} instead of Assumption \ref{ass:Atime-dep}, exploiting the uniform maximal regularity constants.

\begin{theorem}[Refined blow-up criterion using limits]\label{th: blow up criterion} 
Let Assumption \ref{ass:nonlinear} be satisfied. 
Suppose that Assumption \ref{ass:refoperator} holds and 
$A(\cdot,v)$ satisfies Assumption \ref{ass:uniform constants}  
for all $v\in\Opk$ (with constants that may depend on $v$). Let $v_0\in \Opk$.   
Let $(u_*,T_*)$ be the  maximal $E_{p,\kappa}$-solution to \eqref{eq:parabolic_nonlinear} given by Theorem \ref{thm: blow up criterion found}.  If $T_*<\infty$, then one of the following claims holds: 
\begin{itemize}
  \item  $\lim_{t\uparrow T_*}u_*(t)$ does not exist in $\Xtr$,
  \item  $u^*\ceqq \lim_{t\uparrow T_*}u_*(t)$  exists in $\Xtr$ and  $u^*\in\Xtr\setminus \Opk$. 
\end{itemize}
\end{theorem}
\begin{proof}

{\em Step 1 (Reduction):}
We will use Corollary \ref{cor: blow up criterion intermed} to prove the statement by contradiction. Suppose that $T_*<\infty$,   $u^*\ceqq\lim_{t\uparrow T_*}u_*(t)$  exists in $\Xtr$, and   $u^*\in\Opk$. 
In particular, we have $\sup_{t\in[0, T_*)}\|u_*(t)\|_{\Xtr}<\infty$, and we have   $\overline{u_*((0,T_*))}\subseteq \Opk$ with the closure taken in $X_{1-\frac1p,p}$, using that $u_*([0,T_*])$ is a compact subset of $\Opk$ in $\Xtr$. If we can now show that $\|u_*\|_{L^p(0,T_*,\wk;X_1)}<\infty$, this leads to the desired contradiction with Corollary \ref{cor: blow up criterion intermed}. 

We will write $u_*$ for the continuous function extended to $[0,T_*]$. 
The following observation is crucial for our proof: if there exists some $s\in(0,T_*)$ such that $\|u_*\|_{L^p(s,T_*,\wk^s;X_1)}<\infty$, then for $t\ceqq\frac{s+T_*}{2}\in(s,T_*)$, we have 
$$
  \|u_*\|_{L^p(t,T_*,\wk;X_1)}\leq T_*^{\frac{\kappa}{p}}(t-s)^{-\frac{\kappa}{p}} \|u_*\|_{L^p(s,T_*,\wk^s;X_1)}<\infty.  
$$ 
Also, $u_*|_{[0,t]}\in L^p(0,t,\wk;X_1)$ by Definition \ref{def: maximal solution}(1), thus  $\|u_*\|_{L^p(0,T_*,\wk;X_1)}<\infty$, as desired. 
We will prove that for $s\in(0,T_*)$ close enough to $T_*$, we have $\|u_*\|_{L^p(s,T_*,\wk^s;X_1)}<\infty$. 

{\em Step 2 (Vanishing $\X$-norms):}
We claim that for every $R>0$ and $\varepsilon>0$, there exists an $s_0\in(0,T_*)$ such that for all $s_0<s<t<T_*$,
\begin{equation}\label{eq:short}
 \|u_*\|_{L^p(s,t,\wk^s;X_1)}\leq R
 \quad\Longrightarrow\quad
 \|u_*\|_{\X(s,t)}<\varepsilon.
\end{equation}
For fixed $s<T_*$, the norm on the left tends to zero as $t\downarrow s$, so the left-hand side is always satisfied for $t$ sufficiently close to $s$.

Fix $R>0$ and $\varepsilon>0$. We only explain the proof for the first component of $\X(s,t)$ (see \eqref{eq: def frakX}), since the other components are similar. The interpolation estimate \eqref{eq:frakXinter} (shifted appropriately) gives that for any
$x\in X_1$, whenever $T_*-s\leq 1$ and
$\|u_*\|_{L^p(s,t,\wk^s;X_1)}\leq R$,
\begin{align*}
 \|u_*-x\|_{L^{\pf r}(s,t,\wk^s;X_{\beta,1})} &\leq C \|u_*-x\|_{C([s,T_*];\Xtr)}^{1-\theta_\beta} \|u_* - x\|_{L^p(s,t,w_{\kappa}^s;X_1)}^{\theta_{\beta}}
\\ & \leq  C\|u_*-x\|_{C([s,T_*];\Xtr)}^{1-\theta_\beta}
 \bigl(R+C(T_*-s)^{(1+\kappa)/p}\|x\|_{X_1}\bigr)^{\theta_\beta}.
\end{align*}
By density of $X_1$ in $\Xtr$, we can make this arbitrarily small by first choosing $x\in X_1$ close to $u^*$ and then choosing $s$ close to $T_*$. By the triangle inequality, we find that 
\[
 \|u_*\|_{L^{\pf r}(s,t,\wk^s;X_{\beta,1})}\leq \|u_*-x\|_{L^{\pf r}(s,t,\wk^s;X_{\beta,1})} + \|x\|_{L^{\pf r}(s,T_*,\wk^s;X_{\beta,1})},
\]
thus the norm on the left-hand side can be made arbitrarily small by choosing $s$ close to $T_*$.

{\em Step 3 (Bound for $\|u_*\|_{L^p(s,T_*,\wk^s;X_1)}$):}
Let $0<s<t<T_*$. Since $(u_*,T_*)$ is a maximal $E_{p,\kappa}$-solution, $u_*\in E_{p,0}(s,t)\subset E_{p,\kappa}(s,t)$ and $u_*$ is a strong $E_{p,\kappa}$-solution to the following equation on $[s,t]$: 
\begin{equation}\label{eq:eq u_*}
   \begin{cases}
u' + (A(\cdot,u^*)+B(\cdot,u_*(\cdot)))u= f_{u_*},\\
u(s)=u_*(s),
\end{cases}
\end{equation}
where 
$
f_{u_*}\ceqq (A(\cdot,u^*)-A(\cdot,u_*))u_*+ F(\cdot,u_*)+G(\cdot,u_*)+ f. 
$ 
By Theorem \ref{th:maxreg} applied on $[s,t]$ (see \eqref{eq:def L+} for the definition of $L_+(s,t)$), we have 
  \begin{align}
 \|u_*\|_{L^p(s,t,\wk^s;X_1)}
 &\leq C_{T_*}\big(
   \|u_*(s)\|_{X_{1-\frac{1+\kappa}{p},p}}
   +\|f_{u_*}\|_{L_+(s,t)}\big)
   \notag\\
 &\leq C_{T_*}\Big(
   N+\|(A(\cdot,u^*)-A(\cdot,u_*))u_*\|_{L^p(s,t,\wk^s;X_0)}
   \notag\\
 &\qquad\qquad
   +\|F(\cdot,u_*)\|_{L^{p_\alpha}(s,t,\wk^s;X_\alpha)}
   +\|G(\cdot,u_*)\|_{L^{\tilde q}
     (s,t,w_{\scriptscriptstyle\kappa\tilde q/\ptf}^s;
     X_{\gamma+\tilde\alpha})}
   \Big),
   \label{eq:blow-up prep MR}
\end{align} 
  where ${N}\ceqq \sup_{r\in[0,T_*)}\|u_*(r)\|_{\Xtr} + \|f\|_{L_+(0,T_*)}$ and we can choose $C_{T_*}>0$ independent of $s$ and $t$. 
  Here, we exploited Assumption \ref{ass:uniform constants} (with $T\ceqq T_*$, $A\ceqq A(\cdot,u^*)$), which guarantees that the constant $C_{T_*}$ is independent of $s$ and $t$ as is given by the final part of Theorem \ref{th:maxreg}. To bound $F$ and $G$, we can use the proof of Lemma \ref{lem:estFG} (and translation) to obtain that for $T_*-s\leq 1$,
  \begin{align}\label{eq:FplusGproof1}\begin{split}
  \|F(\cdot,u_*)\|_{L^{p_\alpha}(s,t,\wk^s;X_\alpha)} 
  & \leq C_{N,T_*} \Big((T_*-s)^{\delta}+\|u_*\|_{\X(s,t)}^{\rho+1}\Big),
  \\   \|G(\cdot,u_*)\|_{L^{\tilde q}(s,t,w_{\scriptscriptstyle\kappa\tilde q/\ptf}^s;X_{\gamma+\tilde \alpha})}&\leq C_{N,T_*,b} \Big((T_*-s)^{\tilde\delta}+\|u_*\|_{\X(s,t)}^{\tilde{\rho}+1}\Big),\end{split}
  \end{align}
  with $\delta,\tilde\delta>0$. From Lemma \ref{lem: first lipschitz est} (and translation), we obtain
  \begin{align}\label{eq:Atermdiffproof}
    \|(A(\cdot,u^*)-A(\cdot,u_*))u_*\|_{L^p(s,t,\wk^s;X_0)} \leq C_{{N},T_*}\|u^*-u_*\|_{C([s,t];\Xtr)}\|u_*\|_{L^p(s,t,\wk^s;X_1)}.
  \end{align}
Now fix $R=2C_{T_*}(N+3)>0$.  Choose $\eps>0$  such that $\max\{
  C_{N,T_*}\eps^{\rho+1}, C_{N,T_*,b}\eps^{\tilde\rho+1}\}\leq 1/2$. Applying Step 2 with these $R$ and $\eps$, and using \eqref{eq:FplusGproof1}, we can choose $s_0<T_*$ sufficiently close to $T_*$ such that whenever $s_0<s<t<T_*$ and $\|u_*\|_{L^p(s,t,w_\kappa^s;X_1)}\leq R$,
the norms of $F(\cdot,u_*)$ and $G(\cdot,u_*)$
 in \eqref{eq:blow-up prep MR} are at most $1$. Since $u_*(t)\to u^*$ in $\Xtr$, by further enlarging $s_0$, we may assume that the right-hand side of \eqref{eq:Atermdiffproof} is at most $1$ whenever $\|u_*\|_{L^p(s,t,w_\kappa^s;X_1)}\leq R$. Then, for all $s_0<s<t<T_*$ with $\|u_*\|_{L^p(s,t,w_\kappa^s;X_1)}\leq R$, \eqref{eq:blow-up prep MR} gives
  \begin{align*}
  \|u_* \|_{L^p(s,t,\wk^s;X_1)}  \leq C_{T_*}(N+3) \leq R/2. 
  \end{align*}
Thus we can conclude that for all $s_0<s<t<T_*$,
\begin{align}\label{eq:ustarimplicationbound}
\|u_* \|_{L^p(s,t,\wk^s;X_1)}\leq R \ \ \implies \ \ \|u_* \|_{L^p(s,t,\wk^s;X_1)}\leq R/2.
\end{align}
Fix $s\in(s_0,T_*)$. Since $\lim_{t\downarrow s}\|u_* \|_{L^p(s,t,\wk^s;X_1)}=0< R$ and by continuity in $t$,   $\|u_* \|_{L^p(s,t,\wk^s;X_1)}$ cannot exceed $R$ for any $t\in (s,T_*)$, as it would then also hit $R$ and \eqref{eq:ustarimplicationbound} would give a contradiction. Combined with the Monotone Convergence Theorem, we obtain
\[
\|u_* \|_{L^p(s,T_*,\wk^s;X_1)}=\lim_{t\uparrow T_*}\|u_* \|_{L^p(s,t,\wk^s;X_1)}\leq R.
\]
Recalling the reduction in Step 1, this completes the proof.
\end{proof}

For the next two theorems, we define  for $m>0$:
\[
\Gamma_m\ceqq
\{v\in L^\infty(\R_+;\Xtr):
v(t)\in\Opk\text{ for a.e.\ }t\in\R_+
\text{ and }\|v\|_{L^\infty(\R_+;\Xtr)}\leq m\}.
\]
 
\begin{theorem}[Refined blow-up criterion
in the subcritical case]\label{th: blow up criterion sub}
Suppose that Assumptions \ref{ass:refoperator} and
\ref{ass:nonlinear} hold and that \eqref{eq: subcriticalF}
and \eqref{eq: subcriticalG} hold with strict inequalities. 
Suppose that for all $m>0$ and $v\in\Gamma_m$,
$A(\cdot,v(\cdot))$ satisfies
Assumption \ref{ass:uniform constants}. 
Let $v_0\in\Opk$ and let $(u_*,T_*)$ be the maximal
$E_{p,\kappa}$-solution to \eqref{eq:parabolic_nonlinear}
given by Theorem \ref{thm: blow up criterion found}.

Then the following   hold:

\begin{enumerate}[label=\textup{(\arabic*)}]
\item\label{it:subcrit qualitative}
\textup{(Blow-up criterion)}
Suppose that
$\overline{u_*((0,T_*))}^{\Xtrzero}\subset\Opk$.
If $T_*<\infty$, then for all $\tau\in[0,T_*)$,
\[
\sup_{t\in[\tau,T_*)}\|u_*(t)\|_{\Xtr}=\infty.
\]

\item\label{it:subcrit quantitative}
\textup{(Quantitative estimate)}
Suppose additionally that for all $m,T>0$,
\begin{equation}\label{eq:MR loc unif}
D_{m,T}\ceqq
\sup_{v\in\Gamma_m}\sup_{r\in[0,T)}
\mathcal M_{p,\kappa,A(\cdot,v(\cdot))}(r,T)<\infty.
\end{equation}

For any $0\leq\tau<T<T_*$ and $M>0$, if
\begin{equation}\label{eq:asm finite sub}
\sup_{r\in[\tau,T]}\|u_*(r)\|_{\Xtr}\leq M,
\end{equation}
then
\begin{equation}\label{eq:X1est sub}
\|u_*\|_{L^p(\tau,T,\wk^\tau;X_1)}
\leq\Theta(T,M,\|b\|_{L^{1/\gamma}(0,T)})
\end{equation}
with $\Theta\colon\R_+^3\to\R_+$ nondecreasing in all three
components. The function $\Theta$ depends on the fixed structural
data, including the constants and $C_{\rm inhom}$ in
Assumption \ref{ass:nonlinear}, and 
$(D_{m,S})_{m,S>0}$ in \eqref{eq:MR loc unif}, 
but is independent of $v_0$, $\tau$,
and the particular choice of $(B,G,b,f)$.
\end{enumerate}
\end{theorem}

A similar blow-up criterion can be found in
\cite[Prop.\ 2.12]{AgrSau}. In the critical setting, boundedness in $\Xtr$ alone does not suffice in general, even in the semilinear case.
We treat the critical case in Theorem \ref{th:blow-up X1-kappap}.

\begin{proof}
We first prove \ref{it:subcrit quantitative}.
Let $0\leq\tau<T<T_*$ and suppose that
\eqref{eq:asm finite sub} holds.
Put $K\ceqq\|b\|_{L^{1/\gamma}(0,T)}$. 
On sufficiently small intervals $[s,t]\subset[\tau,T]$, we will
apply maximal regularity to the equation
\begin{equation}\label{eq:linearized for blow-up sub}
\begin{cases}
u'+(A(\cdot,u_*(\cdot))+B(\cdot,u_*(\cdot)))u=f_{u_*},\\
u(s)=u_*(s),
\end{cases}
\end{equation}
where  $f_{u_*}\ceqq F(\cdot,u_*)+G(\cdot,u_*)+f$. 

In Step~1, we exploit the subcriticality assumption
to obtain suitable bounds for the terms involving $F$
and $G$.
In Step~2, we apply maximal regularity to obtain a
quantitative bound for the weighted norms
$\|u_*\|_{L^p(s,t,\wk^s;X_1)}$ when $[s,t]$ is sufficiently
small.
In Step~3, we apply Step~2 iteratively on small, overlapping
intervals to obtain a final quantitative bound for the
weighted norm $\|u_*\|_{L^p(\tau,T,\wk^\tau;X_1)}$.
In Step~4, we prove \ref{it:subcrit qualitative}.

{\em Step 1 (Estimates for $F(u_*)$ and $G(u_*)$):} 

Let $[s,t]\subset[\tau,T]$.  
Since $u_*\in E_{p,\kappa}(0,t)$ and $\wk^s\leq\wk$ on $(s,t)$,
we have $u_*\in E_{p,\kappa}(s,t)$. 
From Lemma \ref{lem:estFG} and \eqref{eq:asm finite sub}, we obtain
\begin{align}\begin{split}
\|F(\cdot,u_*)\|_{L^{\pf}(s,t,\wk^s;X_\alpha)}
&\leq L_{M,T}\big(
(t-s)^{\frac{1+\kappa}{\pf}}
+(t-s)^\eps
\|u_*\|_{L^p(s,t,\wk^s;X_1)}^\delta
\big), \\
\|G(\cdot,u_*)\|_{L^{\tilde q}
(s,t,\wktqtp^s;X_{\gamma+\tilde\alpha})}
&\leq L_{M,T}K
\big((t-s)^{\frac{1+\kappa}{\ptf}} +(t-s)^{\tilde\eps}
\|u_*\|_{L^p(s,t,\wk^s;X_1)}^{\tilde\delta}
\big),\end{split}
\label{eq:FG est sub}
\end{align}
where $\delta,\tilde\delta>0$, and $\eps,\tilde\eps>0$ due to the strict inequalities
in \eqref{eq: subcriticalF} and \eqref{eq: subcriticalG}, and $L_{M,T}$ is nondecreasing in $T$ and $M$.

{\em Step~2 (Maximal regularity estimate and absorption):}

We prove that there exist $R>0$ and $h\in(0,1]$ such that
for every $[s,t]\subset[\tau,T]$,
\begin{equation}\label{eq:short interval sub}
t-s\leq h
\quad\implies\quad
\|u_*\|_{L^p(s,t,\wk^s;X_1)}\leq R/2.
\end{equation}
Moreover, $R$ and $h$ can be chosen independently of $\tau,s,t,v_0$ and the particular choice of $(B,G,b,f)$.
We can take $R$ nondecreasing and $h$ nonincreasing in $T,M$ and $K$.

By \eqref{eq:FG est sub} and \eqref{eq:condfinhom},
$f_{u_*}\in L_+(s,t)$.

Now, by Theorem \ref{th:maxreg}, $u_*$ is the unique strong solution in $E_{p,\kappa}(s,t)$ to the linear equation \eqref{eq:linearized for blow-up sub} and
\begin{align}
\|u_*\|_{L^p(s,t,\wk^s;X_1)}
&\leq\mathfrak C_{T,M,K}
\big[\|u_*(s)\|_{\Xtr}
+\|f_{u_*}\|_{L_+(s,t)}\big]\notag\\
&\leq\mathfrak C_{T,M,K}\big[
M+(1+K)C_{\rm inhom}(0,T)+
\|F(\cdot,u_*)\|_{L^{\pf}(s,t,\wk^s;X_\alpha)}\notag\\
&\qquad\qquad\qquad
+\|G(\cdot,u_*)\|_{L^{\tilde q}
(s,t,\wktqtp^s;X_{\gamma+\tilde\alpha})}
\big],
\label{eq:blow-up prep MRsubcrit}
\end{align}
where in the last inequality we used
\eqref{eq:asm finite sub} and \eqref{eq:condfinhom}.

Here, $\mathfrak C_{T,M,K}\geq1$ can be chosen independently
of $\tau,s,t,v_0$ and the particular choice of $(B,G,b,f)$,
and nondecreasing in $T,M$ and $K$. Indeed, let $v$ be the extension of $u_*|_{[\tau,T]}$
to $\R_+$ by setting $v=u_*(T)$ outside  $[\tau,T]$. 
By \eqref{eq:asm finite sub}, $v\in\Gamma_M$. Hence, by \eqref{eq:MR loc unif} and \cite[Lem.\ 2.2]{TV26},
$\sup_{r\in[0,t)}\mathcal M_{p,\kappa,A(\cdot,v(\cdot))}(r,t)\leq D_{M,T}$. 
Moreover, by \eqref{eq: growth bnd AB} and
\eqref{eq:asm finite sub}, for all $r\in[0,T]$, we have $\|A(r,v(r))\|_{\calL(X_1,X_0)}\leq C_{M,T}$ and $\|B(r,v(r))\|_{\calL(X_1,X_\gamma)}\leq C_{M,T}b(r)$. 
Since $v=u_*$ on $[s,t]$, the claimed dependence of $\mathfrak C_{T,M,K}$ now follows from Theorem \ref{th:maxreg}.

Next, define $
R\ceqq 2\mathfrak C_{T,M,K}[M+2+(1+K)C_{\rm inhom}(0,T)]$. 
Since $\eps,\tilde\eps>0$, we can choose $h\in(0,1]$
sufficiently small such that
\begin{equation}\label{eq:smallness FG sub} 
L_{M,T} (h^{\frac{1+\kappa}{\pf}}
+h^\eps R^\delta )\vee 
L_{M,T}K (h^{\frac{1+\kappa}{\ptf}}
+h^{\tilde\eps}R^{\tilde\delta} ) \leq1. 
\end{equation}
Taking $h$ to be the largest number in $(0,1]$ satisfying \eqref{eq:smallness FG sub}, we can choose $h$ nonincreasing in $T,M$ and $K$. 

Now suppose that $t-s\leq h$ and
$\|u_*\|_{L^p(s,t,\wk^s;X_1)}\leq R$.
Then, by \eqref{eq:FG est sub} and
\eqref{eq:smallness FG sub}, the norms of $F(\cdot,u_*)$
and $G(\cdot,u_*)$ in \eqref{eq:blow-up prep MRsubcrit}
are at most $1$. Hence,
\[
\|u_*\|_{L^p(s,t,\wk^s;X_1)}
\leq\mathfrak C_{T,M,K}
\big[M+2+(1+K)C_{\rm inhom}(0,T)\big]=R/2.
\]
We now argue as in the proof of Theorem \ref{th: blow up criterion}. 
The implication above rules out the possibility that
$\|u_*\|_{L^p(s,t,\wk^s;X_1)}\in(R/2,R]$ if $t-s\leq h$.
Since $t\mapsto\|u_*\|_{L^p(s,t,\wk^s;X_1)}$ is continuous
and tends to zero as $t\downarrow s$, we conclude that
\eqref{eq:short interval sub} holds. 

{\em Step~3 (Partitioning and iteration of Step~2):}
 
 Let $\tau=t_0<t_1<\ldots<t_N=T$ be the equidistant partition
of $[\tau,T]$ into $N\ceqq\lceil 2(T-\tau)/h\rceil$ intervals.
For $n=2,\ldots,N$, we apply Step~2 on $[t_{n-2},t_n]$
so that the weight $\wk^{t_{n-2}}$ is bounded away from zero
on $[t_{n-1},t_n]$ and can be compared with $\wk^\tau$. 
Indeed, we have $t_n-t_{n-2}\leq h$ and
\[
 r-\tau\leq T-\tau=N(t_{n-1}-t_{n-2})\leq N(r-t_{n-2}),
 \qquad r\in[t_{n-1},t_n].
\]
Hence, combined with \eqref{eq:short interval sub}, we obtain
\begin{align*}
\|u_*\|_{L^p(t_{n-1},t_n,\wk^\tau;X_1)}^p
&\leq N^\kappa
\|u_*\|_{L^p(t_{n-2},t_n,\wk^{t_{n-2}};X_1)}^p
\leq N^\kappa(\tfrac R2)^p.
\end{align*}
For $n=1$, the same bound follows directly from
\eqref{eq:short interval sub}. Summing over $n=1,\ldots,N$
and taking the $p$-th root gives
\[
\|u_*\|_{L^p(\tau,T,\wk^\tau;X_1)}
\leq N^{\frac{1+\kappa}{p}}\tfrac R2
\leq \big(1+\tfrac{2T}{h}\big)^{\frac{1+\kappa}{p}}\tfrac R2, 
\]
proving \eqref{eq:X1est sub}. The claimed monotonicity of
$\Theta$ follows since $R$ and $h$ are, respectively,
nondecreasing and nonincreasing in $T$, $M$ and $K$. 

\emph{Step~4 (Proof of \ref{it:subcrit qualitative}):}

For a contradiction, suppose that $T_*<\infty$ and $
\sup_{t\in[\tau,T_*)}\|u_*(t)\|_{\Xtr}<\infty$ with $\tau\in [0,T_*)$. 
Since $u_*\in C([0,\tau];\Xtr)$, this gives
$M\ceqq 1+\sup_{t\in[0,T_*)}\|u_*(t)\|_{\Xtr}<\infty$.
By 
the reduction in Step~1 of the proof of
Theorem \ref{th: blow up criterion} (using the additional assumption on the closure of the range of $u_*$), it suffices to show that
$\|u_*\|_{L^p(s,T_*,\wk^s;X_1)}<\infty$ for some $s\in(0,T_*)$.

Extend $u_*$ by $v_0$ on $[T_*,\infty)$ and denote the extension
by $v$. Then $v\in\Gamma_M$ and  by
Assumption \ref{ass:uniform constants}, $
\sup_{r\in[0,T_*)}
\mathcal M_{p,\kappa,A(\cdot,v(\cdot))}(r,T_*)<\infty$. 
Using this bound instead of $D_{M,T}$ in Step~2 and taking
all other bounds at $T_*$, we can choose $R$ and $h$ in
\eqref{eq:short interval sub} with $\tau=0$ independently
of $T\in(0,T_*)$.
Now fix any $s\in(0,T_*)$ such that $T_*-s\leq h$.  Then
\eqref{eq:short interval sub} and the Monotone Convergence Theorem
give $
\|u_*\|_{L^p(s,T_*,\wk^s;X_1)}
=\lim_{t\uparrow T_*}\|u_*\|_{L^p(s,t,\wk^s;X_1)}
\leq R/2,$ as desired. 
\end{proof}

The following result extends both the blow-up criterion and
the quantitative estimate of Theorem \ref{th: blow up criterion sub}
to the critical setting. A similar blow-up criterion can be found in
\cite[Th.\ 4.10(3)]{AV22nonlinear2}. In addition to boundedness in $\Xtr$, we now require an
$L^p(\tau,T_*;X_{1-\frac{\kappa}{p}})$-bound.
Note that the main point is that in the latter space,
no temporal weight appears, and for $\kappa>0$ the required
spatial regularity is lower than that of $X_1$.
Its space-time Sobolev index coincides with that of
$L^\infty(\tau,T_*;\Xtr)$ and
$L^p(\tau,T_*,\wk^\tau;X_1)$. 

\begin{theorem}[Refined blow-up criterion in the critical case]\label{th:blow-up X1-kappap}
Suppose that Assumptions \ref{ass:refoperator} and
\ref{ass:nonlinear} hold.
Suppose that for all $m>0$ and $v\in\Gamma_m$,
$A(\cdot,v(\cdot))$ satisfies
Assumption \ref{ass:uniform constants}.
Let $v_0\in\Opk$ and let $(u_*,T_*)$ be the maximal
$E_{p,\kappa}$-solution to \eqref{eq:parabolic_nonlinear}
given by Theorem \ref{thm: blow up criterion found}.

Then the following assertions hold:

\begin{enumerate}[label=\textup{(\arabic*)}]
\item\label{it:crit qualitative}
\textup{(Blow-up criterion)}
Suppose that
$\overline{u_*((0,T_*))}^{\Xtrzero}\subset\Opk$.
If $T_*<\infty$, then for all $\tau\in[0,T_*)$,
\[
\sup_{t\in[\tau,T_*)}\|u_*(t)\|_{\Xtr}
+\|u_*\|_{L^p(\tau,T_*;X_{1-\frac{\kappa}{p}})}
=\infty.
\]

\item\label{it:crit quantitative}
\textup{(Quantitative estimate)}
Suppose additionally that \eqref{eq:MR loc unif} holds
for all $m,T>0$.
For any $0\leq\tau<T<T_*$ and $M>0$, if
\begin{equation}\label{eq:asm finite}
\sup_{r\in[\tau,T]}\|u_*(r)\|_{\Xtr}
+\|u_*\|_{L^p(\tau,T;X_{1-\frac{\kappa}{p}})}
\leq M,
\end{equation}
then
\begin{equation}\label{eq:X1est}
\|u_*\|_{L^p(\tau,T,\wk^\tau;X_1)}
\leq\Theta(T,M,\|b\|_{L^{1/\gamma}(0,T)})
\end{equation}
with $\Theta\colon\R_+^3\to\R_+$ nondecreasing in all three
components. The function $\Theta$ depends on the fixed structural
data, including the constants and $C_{\rm inhom}$ in
Assumption \ref{ass:nonlinear} and $(D_{m,S})_{m,S>0}$ in
\eqref{eq:MR loc unif}, but is independent of $v_0$, $\tau$,
and the particular choice of $(B,G,b,f)$.
\end{enumerate}
\end{theorem}

For the proof we need an interpolation lemma which is similar to  \cite[Lem.\ 5.5]{AVsurvey}. We replace ${}_0\mathrm{MR}_X^{\theta,\kappa}(a,b)= {}_0H^{\theta,p}(a,b,\wk^a;X_{1-\theta})\cap L^p(a,b,\wk^a;X_1)$ therein by the space $\mathcal{E}_{p,\kappa}(0,T)$ here. In this way we can avoid the UMD condition on $X_0$ and $X_1$. 
\begin{lemma}\label{lem:interpol with new sp}
Let $p\in(1,\infty)$, $\kappa\in[0,p-1)$, and $T>0$. 
Define
\[
\mathcal{E}_{p,\kappa}(0,T)
\ceqq 
L^p(0,T,\wk;X_1)
\cap
C_{\frac{\kappa}{p}}((0,T];X_{1-\frac1p,p}).
\]
Let $\psi\in(1-\frac{1+\kappa}{p},1)$ and $\delta\in(0,\frac12]\cap (0,\frac{p(1-\psi)}{1+\kappa})$,  and set
\[
\zeta\ceqq  \frac{1+\kappa}{\psi-1+\frac{1+\kappa}{p}}, \qquad
\phi \ceqq  \frac{p}{(1+\kappa)(1-\delta)}\Big(\psi-1+\frac{1+\kappa}{p}\Big).
\]
Then, $\phi\in(0,1)$. Moreover, there exists a constant $C$ independent of $T$ such that for all $v\in L^\infty(0,T;\Xtr)\cap\mathcal{E}_{p,\kappa}(0,T)\cap L^p(0,T;X_{1-\frac{\kappa}{p}})$:
\[ 
\|v\|_{L^\zeta(0,T,\wk;X_{\psi,1})}
\leq
C
\|v\|_{L^\infty(0,T;\Xtr)}^{1-\phi}
\|v\|_{\mathcal{E}_{p,\kappa}(0,T)}^{(1-\delta)\phi} 
\|v\|_{L^p(0,T;X_{1-\frac{\kappa}{p}})}^{\delta\phi}. 
\]  
\end{lemma}

\begin{proof}
Define 
\[
\alpha\ceqq 1-\frac{1+\kappa}{p},
\qquad
\beta\ceqq 1-\frac1p,
\qquad
\gamma\ceqq 1-\frac{\kappa}{p}, \qquad
\mu\ceqq 1-\delta\frac{1+\kappa}{p}.
\]
The assumption $\delta<\frac{p(1-\psi)}{1+\kappa}$ implies that $\psi<\mu$. Moreover, $\mu-\alpha =\frac{(1+\kappa)(1-\delta)}{p}$, and hence
\begin{equation}\label{eq:varphi rewritten}
\phi=\frac{\psi-\alpha}{\mu-\alpha}.
\end{equation} 
Combined with the fact that $\alpha<\psi<\mu$, it follows that $\phi\in(0,1)$.

To prove the claimed estimate, we first interpolate between the spaces $X_{\alpha,p}$ and $X_{\mu,\infty}$.  
By \eqref{eq:varphi rewritten}, we have $\psi=(1-\phi)\alpha+\phi\mu$, thus reiteration for real interpolation yields
\[
\|x\|_{X_{\psi,1}}\leq
C \|x\|_{X_{\alpha,p}}^{1-\phi}\|x\|_{X_{\mu,\infty}}^{\phi}.
\]
Applying this pointwise to $v(t)$, we obtain
\begin{equation}\label{eq:prep Xpsi1}
\|v\|_{L^\zeta(0,T,\wk;X_{\psi,1})}
\leq C\|v\|_{L^\infty(0,T;X_{\alpha,p})}^{1-\phi} \|v\|_{L^{\phi\zeta}(0,T,\wk;X_{\mu,\infty})}^\phi. 
\end{equation}
Next, we establish an interpolation estimate for the  $X_{\mu,\infty}$-norm. Put
\[
\nu\ceqq \frac{\beta+\gamma}{2}
=
1-\frac{1+\kappa}{2p}.
\]
Then, we have the following interpolation estimate:
\[
\|x\|_{X_{\nu,\infty}}
\leq C\|x\|_{X_{\beta,p}}^{\frac12}\|x\|_{X_{\gamma}}^{\frac12}.
\]
Since $\delta\in(0,\frac12]$, we have $1-2\delta\in[0,1)$ and $
2\delta\nu+(1-2\delta)=1-\delta\frac{1+\kappa}{p}=\mu$. 
Therefore,  interpolation and the preceding estimate give
\[ 
\|x\|_{X_{\mu,\infty}}
\leq
C\|x\|_{X_{\nu,\infty}}^{2\delta}\|x\|_{X_1}^{1-2\delta}
\leq
C \|x\|_{X_{\beta,p}}^{\delta}\|x\|_{X_1}^{1-2\delta}
\|x\|_{X_\gamma}^{\delta},
\]  
where we note that $(X_{\nu,\infty},X_1)_{1-2\delta,\infty}\into X_{\mu,\infty}$ for the case $1-2\delta\in(0,1)$. 
Moreover, recalling the definition of $\|v\|_{C_{\frac{\kappa}{p}}((0,T];X_{\beta,p})}$, it follows that
\begin{align}
t^{\frac{\kappa}{{\phi\zeta}}}\|v(t)\|_{X_{\mu,\infty}}
&\leq
C t^{\frac{\kappa}{{\phi\zeta}}-\frac{\kappa\delta }{p}} \|v\|_{C_{\frac{\kappa}{p}}((0,T];X_{\beta,p})}^{\delta}
\|v(t)\|_{X_1}^{(1-2\delta)}
\|v(t)\|_{X_\gamma}^{\delta} \notag\\
&\leq C \|v\|_{C_{\frac{\kappa}{p}}((0,T];X_{\beta,p})}^{\delta}
(
t^\kappa\|v(t)\|_{X_1}^{p}
)^{\frac{1-2\delta}{p}}
(
\|v(t)\|_{X_\gamma}^{p}
)^{\frac{\delta}{p}},\label{eq:prep Xmu}
\end{align}
where we use that $\frac{\kappa}{{\phi\zeta}}-\frac{\kappa\delta}{p}=\frac{\kappa(1-2\delta)}{p}$, which in turn follows from the fact that 
\[ 
\phi\zeta=\frac{\psi-\alpha}{\mu-\alpha}\frac{1+\kappa}{\psi-\alpha}=\frac{1+\kappa}{\mu-\alpha}
=\frac{p}{1-\delta}. 
\] 
This last identity also gives  $\frac{(1-2\delta)}{p}+\frac{\delta }{p}
=\frac{1}{\phi\zeta}$, so by \eqref{eq:prep Xmu} and  H\"older's inequality, we obtain
\[ 
\|v\|_{L^{\phi\zeta}(0,T,\wk;X_{\mu,\infty})}
\leq C\|v\|_{C_{\frac{\kappa}{p}}((0,T];X_{\beta,p})}^\delta
\|v\|_{L^p(0,T,\wk;X_1)}^{1-2\delta} 
\|v\|_{L^p(0,T;X_\gamma)}^\delta. 
\]
Combining this with \eqref{eq:prep Xpsi1}, we conclude that 
\[ 
\|v\|_{L^\zeta(0,T,\wk;X_{\psi,1})}
\leq
C
\|v\|_{L^\infty(0,T;X_{\alpha,p})}^{1-\phi}
\|v\|_{C_{\frac{\kappa}{p}}((0,T];X_{\beta,p})}^{\delta\phi} 
\|v\|_{L^p(0,T,\wk;X_1)}^{
(1-2\delta)\phi}
\|v\|_{L^p(0,T;X_\gamma)}^{\delta\phi},
\]
and the stated estimate immediately follows by recalling the definition of $\mathcal{E}_{p,\kappa}(0,T)$.  
\end{proof} 

The proof below is similar to that of Theorem \ref{th: blow up criterion sub}.
However, the smallness estimates for $F$ and $G$ are derived differently, and the equidistant partition is replaced by a partition determined by the $L^p$-norm of $u_*$ with values in $X_{1-\frac{\kappa}{p}}$.
 
\begin{proof}[Proof of Theorem \ref{th:blow-up X1-kappap}]
We first prove \ref{it:crit quantitative}. 
Let $0\leq\tau<T<T_*$ and suppose that \eqref{eq:asm finite} holds. Put $K\ceqq\|b\|_{L^{1/\gamma}(0,T)}$.  
We need to prove the estimate \eqref{eq:X1est}. Note that if $\kappa=0$, then $\|u_*\|_{L^p(\tau,T;X_1)}\leq M$, and \eqref{eq:X1est} immediately holds with $\Theta(x,y,z)\ceqq y$. Therefore, throughout Steps 1--4, we assume that $\kappa>0$.  
In our proof, we will exploit maximal regularity for the following equation, on sufficiently small intervals $[s,t]\subset [\tau,T]$: 
\begin{equation}\label{eq:linearized for blow-up}
\begin{cases}
u' + (A(\cdot,u_*(\cdot))+B(\cdot,u_*)) u= F(\cdot,u_*) + G(\cdot,u_*)+ f,\\
u(s)=u_*(s).
\end{cases}
\end{equation} 
In Step 1 below, we collect preliminary interpolation estimates. In Step 2, we use these to prove suitable bounds for the inhomogeneities appearing in the equation above. In Step 3, we apply maximal regularity to obtain a  quantitative bound for the weighted norms  $\|u_*\|_{L^p(s,t,\wk^s;X_1)}$ when $[s,t]$ is sufficiently small. In Step 4, we apply Step 3 iteratively on small overlapping intervals to obtain a final quantitative bound for the   norm  $\|u_*\|_{L^p(\tau,T,\wk^\tau;X_1)}$.  In Step~5, we prove \ref{it:crit qualitative}.  

Throughout Steps 1--3, we consider intervals $[s,t]\subset [\tau,T]$ with $s>0$.  

{\em Step 1 (Interpolation estimates):}

As before, we assume that $m=1$ and write $\beta_1=\beta,\varphi_1=\varphi$, et cetera, for the parameters in Assumption \ref{ass:nonlinear}, since the proof immediately extends to  $m>1$. 

We start by proving a preliminary estimate for $F$.  
Note that $\beta,\varphi \in(1-\frac{1+\kappa}{p},1)$, thus we can apply 
Lemma \ref{lem:interpol with new sp} with $\psi=\beta,\varphi$, fixing any $\delta\in(0,\frac12]\cap (0,\frac{p(1-\varphi)}{1+\kappa}\wedge\frac{p(1-\beta)}{1+\kappa})$,  to obtain a constant  $C>0$  
such that for all $\tau\leq s<t\leq T$:
\begin{align*} 
\|u_*\|_{L^{\zeta_\varphi}
(s,t,w_\kappa^s;X_{\varphi,1})} 
&\leq CM^{1-\phi_{\varphi,\delta}}\|u_*\|_{\mathcal{E}_{p,\kappa}(s,t)}^{(1-\delta)\phi_{\varphi,\delta}}
\|u_*\|_{L^p(s,t;X_{1-\frac{\kappa}{p}})}^{\delta\phi_{\varphi,\delta}},\\
 \|u_*\|_{L^{\zeta_\beta}(s,t,w_\kappa^s;X_{\beta,1})} 
&\leq CM^{1-\phi_{\beta,\delta}}\|u_*\|_{\mathcal{E}_{p,\kappa}(s,t)}^{(1-\delta)\phi_{\beta,\delta}}
\|u_*\|_{L^p(s,t;X_{1-\frac{\kappa}{p}})}^{\delta\phi_{\beta,\delta}}, 
\end{align*} 
where $\mathcal{E}_{p,\kappa}(s,t)\ceqq L^p(s,t,\wk^s;X_1)\cap C_{\frac{\kappa}{p}}((s,t];\Xtrzero)
$ and $\zeta_\varphi,\zeta_\beta,\phi_{\varphi,\delta},\phi_{\beta,\delta}$ are as defined in Lemma \ref{lem:interpol with new sp}, and we used that $\|u_*\|_{L^\infty(s,t;\Xtr)}\leq M$. 
By the (sub)criticality condition \eqref{eq: subcriticalF} for $F$, we have  
\begin{equation}\label{eq:range muF}
\frac{\rho}{\zeta_\varphi}
+\frac1{\zeta_\beta}
 =\frac{\rho\big(\varphi-1+\frac{1+\kappa}{p}\big)+\beta-1+\frac{1+\kappa}{p}
}{1+\kappa} \leq\frac{\alpha+\frac{1+\kappa}{p}}{1+\kappa}=\frac1{p_\alpha}. 
\end{equation} 
Therefore, by H\"older's inequality with measure $(r-s)^\kappa\dd r$ and the estimates above, we have for all $\tau\leq s<t\leq T$:
\begin{align} 
\big\|
1+\|u_* \|_{X_{\varphi,1}}^\rho
\|u_* \|_{X_{\beta,1}}
\big\|_{L^{p_\alpha}(s,t,w_\kappa^s)}
&\leq \hat C^F_T
\Big(1+\|u_*\|_{L^{\zeta_\varphi}(s,t,w_\kappa^s;X_{\varphi,1})}^{\rho}
\|u_*\|_{L^{\zeta_\beta}(s,t,w_\kappa^s;X_{\beta,1})}\Big) \notag\\ 
&\leq C^F_T \Big(1+ M^{\nu_F}\|u_*\|_{\mathcal{E}_{p,\kappa}(s,t)}^{\mu_F}
\|u_*\|_{L^p(s,t;X_{1-\frac{\kappa}{p}})}^{\rho\delta\phi_{\varphi,\delta}+\delta\phi_{\beta,\delta}}\Big),\label{eq:u*F}
\end{align}
where $\hat C^F_T,C^F_T$ are constants nondecreasing in $T$  and 
\begin{align*}
&\nu_F\ceqq \rho(1-\phi_{\varphi,\delta})+ (1-\phi_{\beta,\delta}) \in (0,\infty), \\ 
&\mu_F\ceqq \rho(1-\delta)\phi_{\varphi,\delta}+(1-\delta)\phi_{\beta,\delta}=p\big(\frac{\rho}{\zeta_\varphi}+\frac1{\zeta_\beta}\big)\in\big(0,\frac{p}{\pf}\big].
\end{align*}
The equality after the expression for $\mu_F$ follows from the definition  of $\phi_{\varphi,\delta}$ and $\phi_{\beta,\delta}$ (see Lemma \ref{lem:interpol with new sp}), and the claimed range of $\mu_F$ follows from \eqref{eq:range muF}. 

By the same reasoning, using the (sub)criticality condition \eqref{eq: subcriticalG} for $G$, we have 
\begin{align} 
\big\|
1+\|u_*&\|_{X_{\tilde\varphi,1}}^{\tilde\rho}
\|u_*\|_{X_{\tilde\beta,1}}
\big\|_{L^{\ptf}(s,t,w_\kappa^s)} \leq C^G_T  \Big(1+ M^{\nu_G}\|u_*\|_{\mathcal{E}_{p,\kappa}(s,t)}^{\mu_G} 
\|u_*\|_{L^p(s,t;X_{1-\frac{\kappa}{p}})}^{\tilde\rho\tilde\delta\phi_{\tilde\varphi,\tilde\delta}+\tilde\delta\phi_{\tilde\beta,\tilde\delta}}\Big),
\label{eq:u*G}
\end{align}
where $C^G_T$ is nondecreasing in $T$ and we fix any $\tilde\delta\in (0,\frac12]\cap (0,\frac{p(1-\tilde\varphi)}{1+\kappa}\wedge\frac{p(1-\tilde\beta)}{1+\kappa})$ and put 
\begin{align*}
&\nu_G\ceqq \tilde\rho(1-\phi_{\tilde\varphi,\tilde\delta})+ (1-\phi_{\tilde\beta,\tilde\delta}) \in (0,\infty), \\ 
&\mu_G\ceqq \tilde\rho(1-\tilde\delta)\phi_{\tilde\varphi,\tilde\delta}+(1-\tilde\delta)\phi_{\tilde\beta,\tilde\delta}
=p\big(\frac{\tilde\rho}{\zeta_{\tilde\varphi}}+\frac1{\zeta_{\tilde\beta}}\big)\in\big(0,\frac{p}{\ptf}\big].
\end{align*}

{\em Step 2 (Estimates for $F(u_*)$ and $G(u_*)$):} 

Recall that $K=\|b\|_{L^{1/\gamma}(0,T)}$. 
By \eqref{eq: growth bnd FG} combined with \eqref{eq:u*F}, \eqref{eq:u*G}, and H\"older's inequality for the $G$-term, 
we have for all $\tau\leq s<t \leq T$:
\begin{align}
\|F(\cdot,u_*)&\|_{L^{\pf}(s,t,w_\kappa^{s};X_\alpha)}
+\|G(\cdot,u_*)\|_{L^{\tilde q}
(s,t,\wktqtp^{s};X_{\gamma+\tilde\alpha})}
\notag\\
&\leq C_T(1+K)L_{M,T}(1\vee M)^{\nu}\Big( 
1+(1\vee \|u_*\|_{\mathcal E_{p,\kappa}(s,t)})^{\mu} \Upsilon(s,t)\Big),
\label{eq:FG est}
\end{align}
where  $C_T\ceqq 1\vee C_{T}^F\vee C_T^G$,
$\nu\ceqq \nu_F\vee \nu_G$ and $\mu\ceqq \mu_F\vee \mu_G\in(0,\frac{p}{\pf}\vee\frac{p}{\ptf}]$, and 
\begin{align}\label{eq:def Upsilon}
\Upsilon(s,t)
\ceqq \|u_*\|_{L^p(s,t;X_{1-\frac{\kappa}{p}})}
^{\rho\delta\phi_{\varphi,\delta}+\delta\phi_{\beta,\delta}}+ \|u_*\|_{L^p(s,t;X_{1-\frac{\kappa}{p}})}
^{\tilde\rho\tilde\delta\phi_{\tilde\varphi,\tilde\delta}+\tilde\delta\phi_{\tilde\beta,\tilde\delta}}. 
\end{align}    
By the dominated convergence theorem and \eqref{eq:asm finite}, we have 
$
\lim_{s\uparrow t}\|u_*\|_{L^p(s,t;X_{1-\frac{\kappa}{p}})}=0 
$ for all $t\in(\tau,T]$, and  all exponents   in the definition of
$\Upsilon(s,t)$ are strictly positive, 
hence
\begin{equation}\label{eq:Upsilon conv}
\lim_{s\uparrow t}\Upsilon(s,t)=0. 
\end{equation}

{\em Step 3 (Maximal regularity estimate and absorption):}  

Here, we   prove that for any interval $[s,t]\subset [\tau,T]\subset [0,T_*)$ with $s>0$, the following implication holds: 
\[
\Upsilon(s,t)<\frac{1}{2(1\vee 2\Lambda)^\mu} \quad \implies\quad
\|u_*\|_{L^p(s,t,\wk^{s};X_1)}\leq 2\Lambda, 
\]
where we define 
\begin{equation}\label{eq:defLambda}
\Lambda\ceqq
\mathfrak C_{T,M,K}C_T\Big[M+  (1+K)\big(
L_{M,T }(1\vee M)^\nu+C_{\rm inhom}(0,T) \big) \Big],
\end{equation}
with $C_T\geq 1$ and $L_{M,T}$ as above, and $\mathfrak C_{T,M,K}$ will be specified below. 
The constants $C_T$ and $L_{M,T}$ are nondecreasing in $T$ and $M$
and independent of $b$. The constant
$\mathfrak C_{T,M,K}$ will be chosen independent of
$\tau,s,t,$ and the particular choice of $(B,G,b,f)$, and  nondecreasing in $T,M,$ and $K$.

Assume that $\Upsilon(s,t)<\frac{1}{2(1\vee 2\Lambda)^\mu}.$ 
Since $(u_*,T_*)$ is the maximal $E_{p,\kappa}$-solution, we have  
$u_*\in \MR_+(0,t)$ (by Remark \ref{rem:Lpkappa sol is autom in MRspace by MR}), hence $u_*\in E_{p,0}(s,t)\subset E_{p,\kappa}(s,t)$. Moreover, by \eqref{eq:FG est} and \eqref{eq:condfinhom},
$$
F(\cdot,u_*)+G(\cdot,u_*)+f\in L_+(s,t).
$$ 
By Theorem \ref{th:maxreg}, for any $t_0\in(s,t]$, $u_*$ is the unique strong solution in $E_{p,\kappa}(s,t_0)$ to the linear equation \eqref{eq:linearized for blow-up}, and recalling also Remark \ref{rem: MRplus emb}, we have 
\begin{align*}
\| u_*\|_{\mathcal E_{p,\kappa}(s,t_0)} 
 \leq \mathfrak C_{T,M,K}\Big[
 \|&u_*(s)\|_{\Xtr}
+\|F(\cdot,u_*)\|_
{L^{\pf}(s,t_0,w_\kappa^{s};X_\alpha)}\\
&
+\|G(\cdot,u_*)\|_
{L^{\tilde q}(s,t_0,\wktqtp^{s};
X_{\gamma+\tilde\alpha})}
+\|f\|_{L_+(s,t_0)}
\Big]
\end{align*}
for a constant $\mathfrak C_{T,M,K}$ nondecreasing in $T,M$, and $K$. 
This monotonicity  follows as in Step~2 of the proof of Theorem \ref{th: blow up criterion sub},
by extending $u_*|_{[\tau,T]}$ by $u_*(T)$ outside $[\tau,T]$ and using \eqref{eq:MR loc unif} and \eqref{eq: growth bnd AB}.  

Combining the estimate above with \eqref{eq:asm finite} and \eqref{eq:FG est}, and using that $\|f\|_{L_+(s,t_0)}  \leq C_{\rm inhom}(0,T) (1+K)$ by \eqref{eq:condfinhom}, we obtain  
\begin{align}
\| u_*\|_{\mathcal E_{p,\kappa}(s,t_0)} 
&\leq \mathfrak C_{T,M,K} C_T\Big[M+(1+K)\notag\\
 &\qquad\qquad\qquad\cdot\big(L_{M,T}(1\vee M)^{\nu}
\big(1+(1\vee \|u_*\|_{\mathcal E_{p,\kappa}(s,t_0)})^{\mu}\Upsilon(s,t_0)\big) 
+ C_{\rm inhom}(0,T) \big)\Big]\notag\\
 &\leq \Lambda\big(1+\Upsilon(s,t)(1\vee \|u_*\|_{\mathcal E_{p,\kappa}(s,t_0)})^{\mu}
\big), \label{eq:barrier prep}
\end{align} 
with $\Lambda$ defined in \eqref{eq:defLambda}.

We claim that $\|u_*\|_{\mathcal E_{p,\kappa}(s,t)}<2\Lambda$. 
Indeed, otherwise, since   $r\mapsto\|u_*\|_{\mathcal E_{p,\kappa}(s,r)}$ is continuous on $(s,t]$ and tends to zero as $r\downarrow s$ (recall that $\kappa>0$), there exists $t_0\in(s,t]$ such that $\|u_*\|_{\mathcal E_{p,\kappa}(s,t_0)}=2\Lambda$. Hence, by \eqref{eq:barrier prep},
\[
2\Lambda\leq \Lambda\big(1+\Upsilon(s,t)(1\vee2\Lambda)^\mu\big)<\tfrac32 \Lambda,
\]
a contradiction. This proves the implication stated at the beginning of Step 3. 

{\em Step 4 (Partitioning and iteration of Step 3):} 

Fix any $t_0\in(\tau,T)$. 
Thanks to \eqref{eq:asm finite}, we can find a partition $t_0<t_1<\ldots<t_N=T$ of $[t_0,T]$ for some $N\in\N$ 
such that 
\begin{align*}
&\|u_*\|_{L^p(t_{n-1},t_n;X_{1-\frac{\kappa}{p}})}=\eta,\qquad n=1,\ldots, N-1,\\
&\|u_*\|_{L^p(t_{N-1},t_N;X_{1-\frac{\kappa}{p}})}\leq \eta,
\end{align*}
where we let  
\begin{align*}
\eta\ceqq \frac12
\min\Big\{
(8(1\vee 2\Lambda)^\mu)^{-(\rho\delta\phi_{\varphi,\delta}+\delta\phi_{\beta,\delta})^{-1}},
(8(1\vee 2\Lambda)^\mu)^{-(\tilde\rho\tilde\delta\phi_{\tilde\varphi,\tilde\delta}
+\tilde\delta\phi_{\tilde\beta,\tilde\delta})^{-1}}
\Big\}.
\end{align*}
Observe that  $N\leq 1+M^p\eta^{-p}$, since by the construction of our partition, we have 
\begin{equation}\label{eq:upper bnd N}
M^p\geq \|u_*\|_{L^p(\tau,T;X_{1-\frac{\kappa}{p}})}^p
\geq \sum_{n=1}^{N-1}\|u_*\|_{L^p(t_{n-1},t_n;X_{1-\frac{\kappa}{p}})}^p=(N-1)\eta^p. 
\end{equation}
The target weight $\wk^{t_0}$ is positive at each interior partition
point $t_{n-1}$. Starting the estimate of Step~3 at $t_{n-1}$ would
give a weight that vanishes there. We therefore start one interval
earlier, at $t_{n-2}$. Our choice of $\eta$ ensures that Step~3 applies
on $[t_{n-2},t_n]$, and on $[t_{n-1},t_n]$ its weight is bounded below
by $(t_{n-1}-t_{n-2})^\kappa$. The resulting unweighted estimate,
combined with interpolation and the defining equality for $\eta$,
gives a lower bound for the ratio of successive interval lengths for
$2\leq n\leq N-1$. Together with the bound on $N$ in
\eqref{eq:upper bnd N}, this yields a uniform upper bound for
$\wk^{t_0}/\wk^{t_{n-2}}$ on $[t_{n-1},t_n]$ for every $2\leq n\leq N$.

Note that $\|u_*\|_{L^p(t_{n-2},t_n;X_{1-\frac{\kappa}{p}})}\leq 2\eta$, and therefore, recalling 
the definitions of $\eta$ and $\Upsilon$ (see \eqref{eq:def Upsilon}), we have   
\[
\Upsilon(t_{n-2},t_n)\leq 2(8(1\vee 2\Lambda)^\mu)^{-1} 
<\frac{1}{2(1\vee 2\Lambda)^\mu},\qquad n=2,\ldots,N.
\]
Hence, by the implication proved in Step 3, we obtain
\begin{align}\label{eq:tn-2tn}
\|u_*\|_{L^p(t_{n-2},t_n,\wk^{t_{n-2}};X_1)}\leq 2\Lambda, \qquad n=2,\ldots,N. 
\end{align}
Moreover, defining  $h_n\ceqq t_n-t_{n-1}$ and noting that $r-t_{n-2}\geq h_{n-1}$ on $[t_{n-1},t_n]$, the inequality above gives 
\begin{align}\label{eq:tn-1tn}
\|u_*\|_{L^p(t_{n-1},t_n;X_1)}\leq h_{n-1}^{-\frac{\kappa}{p}}2\Lambda, \qquad n=2,\ldots,N. 
\end{align}
Next, we apply successively the interpolation estimate $\|\cdot\|_{X_{1-\frac{\kappa}{p}}}\leq C\|\cdot\|_{\Xtr}^{\kappa/(1+\kappa)}\|\cdot\|_{X_1}^{1/(1+\kappa)}$, H\"older's inequality, \eqref{eq:asm finite}, and \eqref{eq:tn-1tn}, to find for $n=2,\ldots, N-1$:
\begin{align*}
\eta=\|u_*\|_{L^p(t_{n-1},t_n;X_{1-\frac{\kappa}{p}})}&\leq  
C\|u_*\|_{C([t_{n-1},t_n];\Xtr)}^{\frac{\kappa}{1+\kappa}}h_n^{\frac{\kappa}{(1+\kappa)p}}\|u_*\|_{L^p(t_{n-1},t_n;X_1)}^{\frac{1}{1+\kappa}}\\
&\leq CM^{\frac{\kappa}{1+\kappa}}h_n^{\frac{\kappa}{(1+\kappa)p}}h_{n-1}^{-\frac{\kappa}{(1+\kappa)p}}(2\Lambda)^{\frac{1}{1+\kappa}}.
\end{align*}
Hence,
\[
\frac{h_n}{h_{n-1}}\geq\eta^{\frac{(1+\kappa)p}{\kappa}}\big(C(M\vee 1)^{\frac{\kappa}{1+\kappa}}(2\Lambda)^{\frac{1}{1+\kappa}}\big)^{-\frac{(1+\kappa)p}{\kappa}}\wedge 1\eqqc R, 
\qquad n=2,\ldots,N-1.
\]
The latter gives for $n=2,\ldots,N$ and $t\in[t_{n-1},t_n]$: 
\[
\frac{t-t_0}{t-t_{n-2}}=1+\frac{t_{n-2}-t_0}{t-t_{n-2}}\leq1+\sum_{i=1}^{n-2}\frac{h_i}{h_{n-1}}
\leq 1+\sum_{i=1}^{n-2}R^{-(n-1-i)}\leq 1+NR^{-N},
\]
using that $R\in(0,1]$ in the last inequality. Combined with \eqref{eq:tn-2tn}, we obtain
for $n=2,\ldots,N$,
\begin{align*}
\|u_*\|_{L^p(t_{n-1},t_n,\wk^{t_0};X_1)}^p
&\leq (1+NR^{-N})^\kappa
\|u_*\|_{L^p(t_{n-2},t_n,\wk^{t_{n-2}};X_1)}^p \leq (1+NR^{-N})^\kappa(2\Lambda)^p.
\end{align*} 
Moreover,  \eqref{eq:tn-2tn} directly gives
$\|u_*\|_{L^p(t_{0},t_1,\wk^{t_0};X_1)}^p\leq (2\Lambda)^p$ (if $N=1$, this still holds by Step 3). 
Summing over $n=1,\ldots,N$, we obtain 
\begin{align*}
\|u_*\|_{L^p(t_{0},T,\wk^{t_0};X_1)}^p
&\leq (2\Lambda)^p+(N-1)(1+NR^{-N})^\kappa(2\Lambda)^p\\
& \leq (2\Lambda)^p+M^p\eta^{-p}(1+(1+M^p\eta^{-p})R^{-(1+M^p\eta^{-p})})^\kappa(2\Lambda)^p,
\end{align*} 
where we used \eqref{eq:upper bnd N} and $R\in(0,1]$ in the second inequality. 
Since the last bound is independent of $t_0$, we obtain by the Monotone Convergence Theorem: 
\[
\|u_*\|_{L^p(\tau,T,\wk^{\tau};X_1)}=\lim_{t_0\downarrow \tau}\|u_*\|_{L^p(t_{0},T,\wk^{t_0};X_1)}\leq 2\Lambda+M\eta^{-1}(1+(1+M^p\eta^{-p})R^{-(1+M^p\eta^{-p})})^{\frac{\kappa}{p}}2\Lambda.
\]
Recalling the definitions of $\Lambda,\eta,$ and $R$, this proves the estimate \eqref{eq:X1est}. 
The claimed monotonicity of $\Theta$ follows since    $\Lambda$ is nondecreasing in $M,T,$ and $K$, $\eta$ is nonincreasing in $\Lambda$, and $R\in(0,1]$ is nondecreasing in $\eta$ and nonincreasing in $M$ and $\Lambda$.  

{\em Step 5 (Proof of \ref{it:crit qualitative}):}

For a contradiction, suppose that $T_*<\infty$, $\tau\in[0,T_*)$, and  $$
M\ceqq  1+\sup_{t\in[\tau,T_*)}\|u_*(t)\|_{\Xtr}
+\|u_*\|_{L^p(\tau,T_*;X_{1-\frac{\kappa}{p}})}<\infty.$$  
As in Step~1 of the proof of Theorem \ref{th: blow up criterion},
it suffices to show that $\|u_*\|_{L^p(s,T_*,\wk^s;X_1)}<\infty$
for some $s\in(\tau,T_*)$, where we use the assumption on the closure
of the range of $u_*$. For $\kappa=0$, this follows already from the definition of $M$. Thus, let $\kappa>0$.  

As in Step~4 of the proof of
Theorem \ref{th: blow up criterion sub}, we can choose the
constant $\Lambda$ in Step~3 independently of $T\in(\tau,T_*)$ without assuming
\eqref{eq:MR loc unif}. Indeed, letting $v$ be the extension of $u_*|_{[\tau,T_*)}$
defined by $u_*(\tau)$ outside $[\tau,T_*)$, we have $v\in\Gamma_{M}$.
We may therefore use $\sup_{r\in[0,T_*)}\mathcal M_{p,\kappa,A(\cdot,v(\cdot))}(r,T_*)<\infty$ instead of \eqref{eq:MR loc unif} and take all bounds at $T=T_*$.

Since $u_*\in L^p(\tau,T_*;X_{1-\frac{\kappa}{p}})$, we can
choose $s\in(\tau,T_*)$ sufficiently close to $T_*$ such that $
\Upsilon(s,T_*)<\frac{1}{2(1\vee 2\Lambda)^\mu}$.  Since $\Upsilon(s,t)\leq\Upsilon(s,T_*)$ for all $t\in(s,T_*)$, 
Step~3 and the Monotone Convergence Theorem   give
$\|u_*\|_{L^p(s,T_*,\wk^s;X_1)}=\lim_{t\uparrow T_*}\|u_*\|_{L^p(s,t,\wk^s;X_1)}\leq 2\Lambda,$ 
as desired.  
\end{proof}

\begin{proof}[Proof of Theorem \ref{thm:semilinearsummary}\eqref{it1:semilinearsummary}--\eqref{it2:semilinearsummary}]

\eqref{it1:semilinearsummary}: This follows from Theorem \ref{thm: blow up criterion found}. For the reference operator we can just take $A$ itself. Note that the maximal $L^p$-regularity of $A$ extends to arbitrary intervals and arbitrary power weights $(t-s)^{\nu}$ with $\nu\in [0,p-1)$ by \cite[\S17.2]{HNVWvolume3}. Assumption \ref{ass:nonlinear}\eqref{it1:nonlinear} holds because $A$ and $B$ are linear and because we assume $\|B(t)\|_{\calL(X_1, X_{\gamma})}\leq b(t)$. Assumption \ref{ass:nonlinear}\eqref{it3:nonlinear} holds because $f=0$.

\eqref{it2:semilinearsummary}: This follows from Theorem \ref{th:blow-up X1-kappap}. Note that $A$ satisfies Assumption \ref{ass:uniform constants} by the above, where the desired uniformity in \eqref{eq:MR loc unif} is clear by translation and restriction.
\end{proof}

\section{Instantaneous regularization in time}\label{sec:instantreg}

Although $B$ and $G$ are singular in time, the following regularization result holds. Similar results for stochastic equations appear in \cite[Cor.\ 6.5]{AV22nonlinear2} and \cite[Th.\ 5.6, Th.\ 5.7]{AVsurvey}.  In the deterministic setting with smooth nonlinearities, regularization is usually proved via implicit function theory (see \cite[\S5.2]{PSbook}). In our setting, since $B$ and $G$ are singular in time, one cannot in general expect more than one weak derivative in time. 
Higher spatial regularity may still hold, but proving it would require  further assumptions on the mapping properties of the nonlinearities.  
\begin{theorem}[Temporal regularization]\label{th:temp reg} 
Let Assumptions \ref{ass:refoperator} and \ref{ass:nonlinear} be satisfied with $f=0$. Suppose that for all $v\in \Opk$, $r\in [p, \infty)$ and $T<\infty$, $A(\cdot, v)$ has maximal $L^r(0,T,w_{\kappa};X_0)$-regularity. 
Suppose that $v_0\in\Opk$. Let $(u_*,T_*)$ be the maximal $E_{p,\kappa}$-solution to \eqref{eq:parabolic_nonlinear} given by Theorem \ref{thm: blow up criterion found}.  

Then for all $r\in [p, \infty)$ 
\[
u_* \in \Big(L^r_{\rm loc}(0,T_*;X_1) \cap W^{1,r}_{\rm loc}(0,T_*;X_0)\Big)+\Big( L^{\frac{r}{\gamma r+1}}_{\rm loc}(0,T_*;X_{1+\gamma})\cap W^{1,\frac{r}{\gamma r+1}}_{\rm loc}(0,T_*;X_{\gamma})\Big).
\]
In particular, for all $\theta\in (0,1-\gamma]$, and $\varepsilon\in (0,\theta)$ 
\[u_*\in C_{\text{loc}}^{\theta-\varepsilon}((0,T_*);X_{1-\theta}).
\]
\end{theorem} 

\begin{remark}\label{rem:HregularityUMD}
If $X_0$  is a UMD space (and thus $X_1$ as well), then in Theorem \ref{th:temp reg} one also has
$u_*\in H_{\text{loc}}^{\delta,r}((0,T_*);X_{1-\delta})$ for all $\delta\in [0,1-\gamma]$ (see \cite[Cor.\ 3.25, Rem.\ 3.26]{TV26}).  
\end{remark}

\subsection{Relative smallness lemma for $F$}
For the proof of Theorem \ref{th:temp reg}, we need the following lemma.
\begin{lemma}[Relative smallness of $F$]
\label{lem:compactinterpolation}
Let Assumption \ref{ass:nonlinear} be satisfied with $\alpha=0$. Let
$J\subset [0,T]$ be a compact interval. Suppose that
\[
 u\in C\bigl(J;\O\bigr)
       \cap L^p(J;X_1).
\]
Let $n = \sup_{t\in J}\|u(t)\|_{X_{1-\frac{1+\kappa}{p},p}}$. 
Then, for every $\eps>0$, there exists a constant $C_{\eps,n,T,u}$ such that 
\begin{align*}
\|F(t, u(t))\|_{X_0}\leq \eps \|u(t)\|_{X_1} + C_{\eps,n,T,u}  \qquad \text{for a.e.\ }  t\in J. 
\end{align*}
\end{lemma}

\begin{proof}
Let $\eps>0$. For $1-\frac{1+\kappa}{p}<\xi<1$, set
\[
 \theta_{\xi}=1-\frac{(1-\xi)p}{1+\kappa}\in(0,1).
\]
We claim that for every $\eps>0$, there exists a finite constant
$C_\eps$ such that
\begin{equation}\label{eq:compactinterpolation}
 \|u(t)\|_{X_{\xi,1}}
 \leq \eps\|u(t)\|_{X_1}^{\theta_{\xi}}+C_\eps
 \qquad\text{for a.e.\ }t\in J.
\end{equation}

Real interpolation gives a constant $C$, independent of $y\in X_1$,
such that
\begin{align}\label{eq:interphulptemp}
 \|y\|_{X_{\xi,1}}
 \leq C
 \|y\|_{X_{1-\frac{1+\kappa}{p},p}}^{1-\theta_{\xi}}
 \|y\|_{X_1}^{\theta_{\xi}}.
\end{align}

Continuity of $u$ and compactness of $J$ imply that $u(J)$ is
compact in $X_{1-\frac{1+\kappa}{p},p}$. Hence there exist $t_1,\ldots,t_N\in J$ such that $u(J)\subseteq\bigcup_{i=1}^N B_{\Xtr}(u(t_i),\eps/2)$.  
By density, we can further choose $x_1,\ldots,x_N\in X_1$ satisfying $\|u(t_i)-x_i\|_{X_{1-\frac{1+\kappa}{p},p}}<\eps/2$ for each $i$. 
Consequently, for every $t\in J$, there exists some $i\in\{1,\ldots,N\}$ such that  
\[
 \|u(t)-x_i\|_{X_{1-\frac{1+\kappa}{p},p}}<\eps.
\]

For almost every $t\in J$, we also have $u(t)\in X_1$.
Choosing the corresponding index $i$ as above and applying interpolation to
$u(t)-x_i$, we obtain
\[
\begin{aligned}
 \|u(t) - x_i\|_{X_{\xi,1}}& \leq C  \|u(t) - x_i\|_{X_{1-\frac{1+\kappa}{p},p}}^{1-\theta_{\xi}}
 \|u(t) - x_i\|_{X_1}^{\theta_{\xi}}
\\  &\leq C\eps^{1-\theta_{\xi}}\|u(t)-x_i\|_{X_1}^{\theta_{\xi}}\\
 &\leq C\eps^{1-\theta_{\xi}}
        \bigl(\|u(t)\|_{X_1}+\|x_i\|_{X_1}\bigr)^{\theta_{\xi}}\\
 &\leq C\eps^{1-\theta_{\xi}}\|u(t)\|_{X_1}^{\theta_{\xi}}
       +C\eps^{1-\theta_{\xi}}\|x_i\|_{X_1}^{\theta_{\xi}}.
\end{aligned}
\]
From the triangle inequality, we see that
\begin{align*}
\|u(t)\|_{X_{\xi,1}} \leq C\eps^{1-\theta_{\xi}}\|u(t)\|_{X_1}^{\theta_{\xi}} + C_{\eps,u},
\end{align*}
where $C_{\eps,u} :=\max_{1\leq i\leq N} \bigl(\|x_i\|_{X_{\xi,1}}         +C\eps^{1-\theta_{\xi}}\|x_i\|_{X_1}^{\theta_{\xi}}\bigr)$. This implies \eqref{eq:compactinterpolation} after redefining $\eps$.

To obtain the bound for $F$, we combine \eqref{eq: growth bnd FG} and \eqref{eq:compactinterpolation}  to obtain
\begin{align*}
\|F(t,u)\|_{X_{0}} & \leq  L_{n,T} + L_{n,T} \|u\|_{X_{\varphi,1}}^{\rho}\|u\|_{X_{\beta,1}} 
\\ & \leq L_{n,T} + L_{n,T} (\eps\|u(t)\|_{X_1}^{\theta_{\varphi}}+C_{\eps,u})^{\rho} (\eps\|u(t)\|_{X_1}^{\theta_{\beta}}+C_{\eps,u})
\\ & \leq C_{\eps,n,T,u}+  L_{n,T}'\eps^{\rho+1}\|u(t)\|_{X_1}^{\rho\theta_{\varphi} + \theta_{\beta}}
\end{align*}
Due to the criticality \eqref{eq: critical interpol est j v4} (recall that $\alpha=0$), we obtain \[\rho\theta_{\varphi} + \theta_{\beta}\leq \rho\Big(1-\frac{(1-\varphi)p}{1+\kappa}\Big) + 1-\frac{(1-\beta)p}{1+\kappa} \leq 1+\frac{p}{1+\kappa}
\Big[\rho\Big(\varphi-1+\frac{1+\kappa}{p}\Big)+\beta-1
\Big] \leq 1.\]
Therefore, the required bound follows by redefining $\eps$ and taking $C_{\eps,n,T,u}$ suitably. 
\end{proof}

\subsection{Proof of the instantaneous regularization result}

The proof of the regularization result consists of two parts.  First, in Steps 1--4, we show that  $u\in L^{r}_{\rm loc}((0,T_*);X_{1})$ for every $r\in(p,\infty)$.  The proof of this part is quite different from previous regularization results. It will be based on a fixed point argument for an associated equation. After that, in Step 5, we can apply maximal regularity techniques to obtain the desired space-time regularity.

\begin{proof}[Proof of Theorem \ref{th:temp reg}]
Write $u = u_*$ and fix an arbitrary $r\in (p,\infty)$. 

{\em Step 1:} To prove that $u\in L^{r}_{\rm loc}((0,T_*);X_{1})$, it suffices to show that $u\in L^{r}(J;X_{1})$ for any compact interval $J\subseteq (0,T_*)$. By compactness of $J$ it suffices to show that for every $\tau\in J$ there exists a neighborhood $I_{\tau}$ of $\tau$ such that $u\in L^{r}(I_{\tau};X_{1})$. 

Fix $\tau\in J$. We will find a neighborhood $I_\tau$ of $\tau$ as above by setting up a suitable fixed point map, of which the unique fixed point will coincide with $u$ on  $I_{\tau}$. 

Fix any   interval $[s_0, T_0]\subset (0,T_*)$ with $s_0<\tau<T_0$. 
Consider any interval $(s,T)$ with $s_0<s<\tau<T\leq T_0$. 
The fixed interval $[s_0,T_0]$ will be used for the maximal regularity constants, while we will later choose $(s,T)$ short enough to make certain constants   small and to make the fixed point map a contraction. Let   $n = \sup_{t\in [s_0,T_0]} \|u(t)\|_{X_{1-\frac{1+\kappa}{p},p}}$. 

Fix $\chi\in C^\infty_c(s,T)$ such that $0\leq \chi\leq 1$ and $\chi = 1$ on some neighborhood $I_{\tau}$ of $\tau$. Let $v\ceqq \chi u$. Note that $v\in L^p(s,T;X_1)$ is a strong solution to 
\begin{equation}\label{eq:cutoffequation}
 v'+A(t,u)v+B(t,u)v
   =\chi\bigl(F(t,u)+G(t,u)\bigr)+\chi'u,
 \qquad v(s)=0.
\end{equation}
We will show that $v= \chi u\in L^{r}(s,T;X_{1})$ by a fixed point argument, using the solution map for a linear equation with leading operator  $A(\cdot, u(\tau))$. 

Observe that $A(\cdot, u(\tau))$ has maximal $L^p(s_0,T_0)$ and $L^r(s_0,T_0)$-regularity by Lemma \ref{lem:kappa implies zero}. Therefore, we can apply Theorem \ref{th:maxreg} to $A(\cdot, u(\tau))$ on the interval $[s_0,T_0]$ (with integrability $p$ or $r$, no weight, and no perturbation). Consequently, it satisfies the same type of estimates on $(s,T)$, where one can use the same constant for all $s_0<s<T<T_0$ and for both $p$ and $r$. This follows by using zero-extensions for the inhomogeneity, and since the initial data will always be zero.  

Now fix $a\in \{p, r\}$ and $R\geq 1$. 
Define $\Phi_a$ on $L^a(s,T;X_1)$ by $\Phi_a(z) = y$, where $y\in L^a(s,T;X_1)$ is the strong solution to 
\begin{align*}
y'+A(\cdot, u(\tau)) y  = N_{A}z+N_{B}z + N_{F}(z) + N_G(z) + \chi'u, \qquad y(s) = 0,
\end{align*}
where 
\begin{align*}
N_{A}z &\ceqq (A(\cdot, u(\tau))-A(\cdot,u))z,  & N_B z &\ceqq -B(\cdot,u)z, \\  N_{F}(z) &\ceqq \frac{R\chi+\|z\|_{X_1}}{R+\|u\|_{X_1}}F(\cdot,u),  & N_G(z) &\ceqq \frac{\chi+\|z\|_{X_1}}{1+\|u\|_{X_1}} G(\cdot,u).
\end{align*}
Provided that the maps $\Phi_a$ are well-defined, one can check that $\Phi_p(v) = v$ and $\Phi_p|_{L^r(s,T;X_1)}=\Phi_r$ by uniqueness of solutions in $L^p(s,T;X_1)$. The goal is now to show that both $\Phi_p$ and $\Phi_r$ have unique fixed points, and to conclude that $v$ is also the unique fixed point in $L^r(s,T;X_1)$ of $\Phi_r$. In order to check well-definedness of $\Phi_a$, by Theorem \ref{th:maxreg} (with choices as in the observation above),  it suffices to show that 
\begin{align*}
N_{A}z, \chi'u&\in L^a(s,T;X_0), & N_{F}(z)&\in L^{\frac{a}{a\alpha +1}}(s,T;X_\alpha), \\ 
N_Bz&\in L^{\frac{a}{a\gamma+1}}(s,T;X_\gamma), & N_{G}(z)&\in L^{\frac{a}{a(\gamma+\tilde{\alpha})+1}}(s,T;X_{\gamma+\tilde{\alpha}}).
\end{align*}
Clearly, $\chi'u\in C([s,T];X_0)$.  
Let 
\[K_{s,T} = \sup_{t\in [s,T]}\|u(\tau) - u(t)\|_{X_{1-\frac{1+\kappa}{p},p}}.\]
By Assumption \ref{ass:nonlinear} and H\"older's inequality, we have 
\begin{align*}
  \|N_{A}z\|_{L^a(s,T;X_0)}& \leq  C_{n,T} K_{s,T} \|z\|_{L^a(s,T;X_1)},
  \\ \|N_{B}z\|_{L^{\frac{a}{a\gamma +1}}(s,T;X_\gamma)} &\leq C_{n,T} \|b z\|_{L^{\frac{a}{a\gamma +1}}(s,T;X_1)}\leq C_{n,T} \|b\|_{L^{1/\gamma}(s,T)}\|z\|_{L^a(s,T;X_1)}, 
\\ \|N_{F}(z)\|_{L^{\frac{a}{a\alpha +1}}(s,T;X_\alpha)} & \leq \Big\|\frac{F(\cdot,u)}{R+\|u\|_{X_1}}\Big\|_{L^{1/\alpha}(s,T;X_\alpha)} (R\|\chi\|_{L^a(s,T)}+\|z\|_{L^a(s,T;X_1)}),
\\ \|N_{G}(z)\|_{L^{\frac{a}{a(\gamma+\tilde{\alpha}) +1}}(s,T;X_{\gamma+\tilde{\alpha}})} & \leq \Big\|\frac{G(\cdot,u)}{1+\|u\|_{X_1}}\Big\|_{L^{1/{(\gamma+\tilde{\alpha})}}(s,T;X_{\gamma+\tilde{\alpha}})} (\|\chi\|_{L^a(s,T)}+\|z\|_{L^a(s,T;X_1)}),
\end{align*}
where   $L^{1/\alpha} = L^\infty$ if $\alpha=0$. 
It remains to check that the fractions involving $F$ and $G$ are finite. 
Note that by \eqref{eq:interphulptemp} and the criticality condition, 
\begin{align}\begin{split}
\label{eq:Finterpestregulari}\|F(u)\|_{X_{\alpha}} & \leq L_{n,T} \big(1+\|u\|_{X_{\varphi,1}}^\rho \|u\|_{X_{\beta,1}}\big) \leq L_{n,T}'\big(1+  \|u\|_{X_1}^{1+\frac{p\alpha}{1+\kappa}}\big),\\  
\|G(u)\|_{X_{\gamma+\tilde{\alpha}}} & \leq L_{n,T} b (1+\|u\|_{X_{\tilde{\varphi},1}}^{\tilde{\rho}} \|u\|_{X_{\tilde{\beta},1}}) \leq L_{n,T}' b\big(1+ \|u\|_{X_1}^{1+\frac{p\tilde{\alpha}}{1+\kappa}}\big).
\end{split}
\end{align}
Therefore, 
\begin{align*}
\Big\|\frac{F(\cdot,u)}{R+\|u\|_{X_1}}\Big\|_{L^{1/\alpha}(s,T;X_\alpha)} &\leq \Big\|\frac{L_{n,T}'}{R}+ L_{n,T}' \|u\|_{X_1}^{\frac{p\alpha}{1+\kappa}}\Big\|_{L^{1/\alpha}(s,T)}<\infty,\\ 
\Big\|\frac{G(\cdot,u)}{1+\|u\|_{X_1}}\Big\|_{L^{1/{(\gamma+\tilde{\alpha})}}(s,T;X_{\gamma+\tilde{\alpha}})}& \leq L_{n,T}' \Big\|b(1+ \|u\|_{X_1}^{\frac{p\tilde{\alpha}}{1+\kappa}})\Big\|_{L^{1/{(\gamma+\tilde{\alpha})}}(s,T)} \\ & \leq L_{n,T}' \|b\|_{L^{1/\gamma}(0,T)} \Big\| 1+ \|u\|_{X_1}^{\frac{p\tilde{\alpha}}{1+\kappa}}\Big\|_{L^{1/{\tilde{\alpha}}}(s,T)}<\infty.
\end{align*}
We conclude that $\Phi_a$ is well-defined. 
In Steps 2--3, we prove that $\Phi_a$ is a strict contraction. 

{\em Step 2 (The case $\alpha>0$):}  
Let $R = 1$. Let $z_1, z_2\in L^a(s,T;X_1)$ and set $z\ceqq z_1-z_2$. Then $y\ceqq \Phi_a(z_1) - \Phi_a(z_2)$ belongs to $L^a(s,T;X_1)$ and is the unique strong solution to 
\begin{align*}
y'+A(\cdot, u(\tau)) y  = N_{A}z+N_{B}z + N_{F}(z_1)-N_{F}(z_2) + N_G(z_1) - N_{G}(z_2), \qquad y(s) = 0,
\end{align*}
By Theorem \ref{th:maxreg} (with integrability $a$, no weight, and no perturbation), we see that 
\begin{align*}
\|y\|_{L^a(s,T;X_1)} & \leq C_{a,s_0,T_0} \Big[\|N_{A}z\|_{L^a(s,T;X_0)}+\|N_{B}z\|_{L^{\frac{a}{a\gamma +1}}(s,T;X_\gamma)} \\ & \qquad + \|N_{F}(z_1)-N_{F}(z_2)\|_{L^{\frac{a}{a\alpha +1}}(s,T;X_\alpha)} + \|N_G(z_1) - N_{G}(z_2)\|_{L^{\frac{a}{a(\gamma+\tilde{\alpha}) +1}}(s,T;X_{\gamma+\tilde \alpha})}\Big]\\
&\leq C_{a,s_0,T_0}\Big[
C_{n,T_0}\big(K_{s,T}+\|b\|_{L^{1/\gamma}(s,T)}\big)\|z\|_{L^a(s,T;X_1)}\\
& \qquad
+\big(K_{s,T}(F)+K_{s,T}(G)\big)
\big\|\,\|z_1(\cdot)\|_{X_1}-\|z_2(\cdot)\|_{X_1}\,\big\|_{L^a(s,T)}\Big]
\\ & \leq C_{n,a,s_0,T_0}\Big[ K_{s,T} +\|b\|_{L^{1/\gamma}(s,T)} + K_{s,T}(F)+ K_{s,T}(G)\Big]\|z\|_{L^a(s,T;X_1)}, 
\end{align*}
where we  applied the bounds from Step 1 and set 
\begin{align*}
K_{s,T}(F)  &\ceqq  \Big\|\frac{F(\cdot,u)}{R+\|u\|_{X_1}}\Big\|_{L^{1/\alpha}(s,T;X_\alpha)}, \quad   K_{s,T}(G)  \ceqq  \Big\|\frac{G(\cdot,u)}{1+\|u\|_{X_1}}\Big\|_{L^{1/{(\gamma+\tilde{\alpha})}}(s,T;X_{\gamma+\tilde{\alpha}})}. 
\end{align*}
 Now choose $s<\tau<T$ with $T-s$ so small (and $\chi\in C^\infty_c(s,T)$ as above) such that for $a\in \{p,r\}$, 
 \begin{align}\label{eq:tobeuniformonehalf}
 C_{n,a,s_0,T_0}\Big[ K_{s,T} +\|b\|_{L^{1/\gamma}(s,T)} + K_{s,T}(F)+ K_{s,T}(G)\Big] \leq \tfrac12. 
 \end{align}
Then the above estimate for $y$ becomes $\|\Phi_a(z_1) - \Phi_a(z_2)\|_{L^a(s,T;X_1)}\leq \frac12 \|z_1-z_2\|_{L^a(s,T;X_1)}$, and thus $\Phi_a$ is a strict contraction.

{\em Step 3 (The case $\alpha=0$):} The same argument as in the previous step applies to all terms except for the $K_{s,T}(F)$ term. To bound the latter let $\eps>0$ and use Lemma \ref{lem:compactinterpolation} on $[s_0,T_0]$ to find a constant $C_{\eps,n,s_0,T_0,u}$ such that $\|F(u(t))\|_{X_0}\leq  \eps\|u(t)\|_{X_{1}} + C_{\eps,n,s_0,T_0,u}$ for a.e.\ $t\in [s_0,T_0]$. Therefore, 
\begin{align*}
K_{s,T}(F) \leq \eps + \frac{C_{\eps,n,s_0,T_0,u}}{R}.
\end{align*}
Taking $\eps = \frac{1}{8\max\{C_{n,p,s_0,T_0},C_{n,r,s_0,T_0}\}}$, $R = 1+8C_{\eps,n,s_0,T_0,u} \max\{C_{n,p,s_0,T_0}, C_{n,r,s_0,T_0}\}$, and $T-s$ small enough and $\chi\in C^\infty_c(s,T)$ as above, we again obtain \eqref{eq:tobeuniformonehalf} for $a\in \{p,r\}$. 

{\em Step 4 (Fixed point argument):}
Since $\Phi_a$ is a strict contraction on $L^a(s,T;X_1)$ for $a\in \{p,r\}$, it has a unique fixed point $v_a\in L^a(s,T;X_1)$ for $a\in \{p,r\}$. Since $p<r$, $v_p, v_r, v\in L^p(s,T;X_1)$ are all fixed points of $\Phi_p$. Therefore, by uniqueness, $v_p = v_r = v$. In particular, this implies that $v\in L^r(s,T;X_1)$ and thus $u\in L^r(I_{\tau};X_1)$ for some neighborhood $I_{\tau}$ of $\tau$.  

\medskip
{\em Step 5:} 
Let $0<s<T<T_*$ be arbitrary. Choose a cutoff $\chi\in C_c^\infty(0,T_*)$ such that $\chi = 1$ on $[s,T]$ and set $z\ceqq \chi u$.
Then, $z(0) = 0$ and $z$ satisfies
\begin{equation}\label{eq:referenceequation}
 z'+\hat{A}z
 =\chi\Big[\big(\hat{A}-A(t,u)\big)u-B(t,u)u
                +F(t,u)+G(t,u)\Bigr]+\chi'u \ \ \text{on} \ [0,T].
\end{equation}
The right-hand side of \eqref{eq:referenceequation} lies in $L^r(0,T;X_0)+L^{\frac{r}{\gamma r+1}}(0,T;X_\gamma)$ for all $r\in(p,\infty)$. Indeed, by Steps~1--4 (since $r$ therein was arbitrary),  $u\in L^a(J;X_1)$ for $a\in\{r,r(1+\frac{p\alpha}{1+\kappa}),r(1+\frac{p\tilde\alpha}{1+\kappa})\}$ on any compact interval $J\subset(0,T_*)$ containing $\supp\chi$, and the claim follows using \eqref{eq:Finterpestregulari}, trivial embeddings $X_\alpha\into X_0$, $X_{\gamma+\tilde\alpha}\into X_\gamma$, and H\"older's inequality. 

Now, by Theorem \ref{th:maxreg} (with integrability $r$, no weight, zero spatial shift parameters $\alpha,\tilde\alpha$, and no perturbation), we obtain  
\[z\in \Big(L^r(0,T;X_1) \cap W^{1,r}(0,T;X_0)\Big)+ \Big(L^{\frac{r}{\gamma r+1}}(0,T;X_{1+\gamma}) \cap W^{1,\frac{r}{\gamma r+1}}(0,T;X_{\gamma})\Big).\]
Since $u = z$ on $[s,T]$, the desired result follows. 

The final assertion on fractional smoothness in Theorem \ref{th:temp reg} follows from Sobolev embedding. Indeed, by \cite[Prop.\ 14.4.18, Cor.\ 14.4.27]{HNVWvolume3}, \cite[Th.\ 3.1]{MV14traces} and an extension argument, we have for all $\theta\in (1/r,1-\gamma]$,  
\begin{align*}
L^r(s,T;X_1) \cap W^{1,r}(s,T;X_{0})& \hookrightarrow B^0_{r,\infty}(s,T;X_1) \cap B^{1}_{r,\infty}(s,T;X_{0}) 
\\ & \hookrightarrow B^{\theta}_{r,\infty}(s,T;X_{1-\theta})\\ & \hookrightarrow C^{\theta-1/r}([s,T];X_{1-\theta}).
\end{align*}
Let $\tilde{r} = {\frac{r}{\gamma r+1}}$. Similarly, for all
$\theta\in(1/r,1-\gamma]$, we have  
\begin{align*}
L^{\tilde r}(s,T;X_{1+\gamma}) \cap W^{1,\tilde r}(s,T;X_\gamma)
&\hookrightarrow
B^0_{\tilde r,\infty}(s,T;X_{1+\gamma})
 \cap B^1_{\tilde r,\infty}(s,T;X_\gamma)
\\
&\hookrightarrow
B^{\gamma+\theta}_{\tilde r,\infty}(s,T;X_{1-\theta})
\\
&\hookrightarrow
B^\theta_{r,\infty}(s,T;X_{1-\theta})
\\
&\hookrightarrow
C^{\theta-1/r}([s,T];X_{1-\theta}).
\end{align*}
In the latter case the endpoint $\theta = 1-\gamma$ is also included, and this is immediate from the embedding $W^{1,\tilde r}(s,T;X_\gamma)\hookrightarrow C^{1-\gamma-\frac{1}{r}}([s,T];X_{\gamma})$. 
Taking  $r>(1/\varepsilon)\vee p$ gives $u_*\in C^{\theta-\varepsilon}([s,T];X_{1-\theta})$. 
\end{proof}

\begin{proof}[Proof of Theorem \ref{thm:semilinearsummary}\eqref{it3:semilinearsummary}]
This is immediate from Theorem \ref{thm: blow up criterion found} and \ref{th:temp reg}. The maximal $L^r(0,T,w_{\kappa})$-regularity condition holds due to extrapolation theory (see \cite[\S17.2]{HNVWvolume3}). 
\end{proof}

\medskip

\noindent \textbf{AI disclosure.} 
A first version of this project was finished without assistance from AI models. In later stages of the writing process the authors used ChatGPT 6 to check the manuscript for mistakes and typographical errors. Moreover, it was used to simplify the proofs of Theorems \ref{th: blow up criterion}, \ref{th: blow up criterion sub}, \ref{th:blow-up X1-kappap}, and to weaken some of the assumptions in Theorem \ref{th:temp reg}. The authors are fully responsible for the content and correctness of the manuscript.

\bibliographystyle{plain}
\bibliography{literature}

\end{document}